%% file: arxiv_p1.tex
\documentclass[11pt]{article}
\def\ARXIV{}

\RequirePackage{amsmath,amsthm}
\RequirePackage{tgtermes}
\RequirePackage{newtxtext}
\RequirePackage{newtxmath}
\RequirePackage{bm}
\usepackage{amsmath,mathtools}
\input{arxiv_shim}

\usepackage{graphicx,placeins,booktabs,enumitem,array,multirow,xcolor}
\usepackage{algorithm,algpseudocode}
\usepackage[hidelinks]{hyperref}
\renewenvironment{proof}[1][Proof]{\par\noindent{\itshape #1.}\ }{\hfill\Halmos\par\smallskip}

\input{macros_or}
\allowdisplaybreaks

\title{Allocating Restarts Across Instances:\\ The No-Information Ceiling and the Value of Knowing the Optimum}
\author{Jinhyung Bae\\[2pt]
{\small Department of Industrial and Management Engineering, Hankuk University of Foreign Studies, Yongin, Republic of Korea}\\
{\small\texttt{kevinbae2006@hufs.ac.kr}}}
\date{December 2026}

\begin{document}
\input{or_abstract}
\maketitle
\thispagestyle{plain}
\begin{abstract}
\pubAbstract

\medskip\noindent\textbf{Keywords:} \pubKeywords.
\end{abstract}

\noindent\emph{About this version.} Version~2 splits version~1 into two papers: this one keeps the no-information ceiling, the value of knowing the optimum, the guarded rule and the experiments, and the results on learning the floor (Hellinger index, exponent-two threshold) now appear in a companion paper (Bae, 2026c). This file contains the paper (Sections~1--8 and Appendix~A), its e-companion
(Sections EC.1--EC.\ref{arx:lastec}) and its supplementary notes (Sections S1--S\ref{arx:lastsupp}). References in the
text to the e-companion and to the supplementary notes are to these parts of this file.
\bigskip

\input{sections/sec_intro}
\input{sections/sec_setting}
\input{sections/sec_results}
\input{sections/sec_floor}
\input{sections/sec_experiments}
\input{sections/sec_related}
\input{sections/sec_limits}
\input{sections/sec_datacode}

\begin{APPENDIX}{}
\input{appendix/s_app_ceiling}
\end{APPENDIX}

\FloatBarrier
\section*{References}
\input{references_short}

\PartHead{E-Companion}{Proofs of the floor-information results}
\renewcommand\thesection{EC.\arabic{section}}
\renewcommand\thetable{EC.\arabic{table}}
\renewcommand\thefigure{EC.\arabic{figure}}
\renewcommand\theequation{\thesection.\arabic{equation}}
\noindent\emph{Overview.} Section~\ref{app:floor} proves the floor-information results of Section~\ref{sec:floor}; the
no-information ceiling is proved in Appendix~\ref{af:sec:ceiling} of the main text. Section~\ref{app:unif} treats
uniform outcomes, Section~\ref{app:chord} exponential outcomes, and Section~\ref{app:scale} records what a policy
needs to know.
\input{appendix/s_app_fl}
\input{appendix/s_app_unif}
\input{appendix/s_app_chord}
\input{appendix/s_app_scale}
\makeatletter\edef\@currentlabel{\arabic{section}}\makeatother\label{arx:lastec}

\PartHead{Supplementary Notes}{Data, experimental details, numerical checks, and results that the paper does not use}
\renewcommand\thesection{S\arabic{section}}
\renewcommand\thetable{S.\arabic{table}}
\renewcommand\thefigure{S.\arabic{figure}}
\noindent These notes give the data and baselines (Section~\ref{app:data}), the experimental details and further
tables (Section~\ref{app:experiments}), the sealed split with the further operations-research data
(Section~\ref{app:s3}) and the pre-registered test on hard job shops (Section~\ref{app:jsp}) for
Section~\ref{sec:experiments}, the synthetic numerical checks (Section~\ref{af:sec:numerics}), and results that the
paper does not use: the two propositions on success/failure outcomes referred to in Section~\ref{sec:results}
(Section~\ref{app:classification}) and the safety/gain frontier of the guarded rule, a fluid-model statement with a
proof sketch (Section~\ref{supp:further}). No result of the paper or its e-companion depends on them.
\input{appendix/s_app_databaselines}
\input{appendix/s_app_exp}

\input{appendix/s_app_s3}
\input{appendix/s_app_jsp}
\input{appendix/s_app_numerics}

\input{appendix/s_app_cl}

\input{appendix/s_supp_further}

\makeatletter\edef\@currentlabel{\arabic{section}}\makeatother\label{arx:lastsupp}
\end{document}

%% file: arxiv_shim.tex
\usepackage[margin=1in]{geometry}
\usepackage{amsthm}
\usepackage{setspace}
\usepackage{fancyhdr}
\newcommand\Halmos{\ensuremath{\square}}

\newcommand\ABSTRACT[1]{\gdef\pubAbstract{#1}}
\newcommand\KEYWORDS[1]{\gdef\pubKeywords{#1}}
\newcommand\SUBJECTCLASS[1]{}
\newcommand\AREAOFREVIEW[1]{}
\theoremstyle{plain}
\newtheorem{theorem}{Theorem}[section]
\newtheorem{proposition}[theorem]{Proposition}
\newtheorem{lemma}[theorem]{Lemma}
\newtheorem{corollary}[theorem]{Corollary}
\newtheorem{assumption}[theorem]{Assumption}
\theoremstyle{definition}
\newtheorem{definition}[theorem]{Definition}
\newtheorem{remark}[theorem]{Remark}
\theoremstyle{plain}
\numberwithin{equation}{section}
\newenvironment{APPENDIX}[1]{\appendix}{}
\newcommand\PartHead[2]{\clearpage\setcounter{section}{0}\setcounter{table}{0}\setcounter{figure}{0}%
  \begin{center}{\Large\bfseries #1}\par\medskip{\normalsize #2}\end{center}\bigskip}

%% file: macros_or.tex
\newcommand{\E}{\mathbb{E}}
\renewcommand{\P}{\mathbb{P}}
\newcommand{\Var}{\operatorname{Var}}

\newcommand{\ind}[1]{\mathbf{1}\{#1\}}
\newcommand{\R}{\mathbb{R}}

\newcommand{\cF}{\mathcal{F}}

\newcommand{\KL}{\operatorname{KL}}
\newcommand{\TV}{\operatorname{TV}}
\newcommand{\eps}{\varepsilon}
\newcommand{\pos}[1]{\left(#1\right)^{+}}

\newcommand{\Nin}{N}                      
\newcommand{\bud}{u}                      
\newcommand{\Btot}{B}                     
\newcommand{\floor}{L}                    
\newcommand{\gap}{g}                      
\newcommand{\tail}{\beta}                 
\newcommand{\OPT}{\mathrm{OPT}}
\newcommand{\VK}{V_{\mathrm K}}           
\newcommand{\VU}{V_{\mathrm U}}           
\newcommand{\Vunif}{V_{\mathrm{unif}}}    
\newcommand{\vratio}{\mathrm{VR}}         
\newcommand{\capt}{\mathrm{CS}}           
\newcommand{\tstar}{t^{*}}                

\newcommand{\status}[1]{}

\ifdefined\ARXIV\newcommand{\CompanionCite}{Bae, 2026c}\else\newcommand{\CompanionCite}{Anonymous, 2026}\fi

%% file: or_abstract.tex
\ABSTRACT{%
Randomised heuristics are restarted on many instances, each keeping its best solution. How should a shared
restart budget be split, and when does adaptivity beat equal allocation? For independent restarts whose
laws are known up to location, the best any policy can do without knowing the optimal values,
however adaptive, is approached by a static budget split with per-instance stopping.
This no-information ceiling needs only a finite mean; in a Weibull scale model it is bracketed by a
heterogeneity part (scales differ) and a realisation part (draws reveal closeness to the
optimum). For exponential outcomes of equal scale, equal allocation is exactly optimal at every integer budget, whereas
knowing the optimal values halves the cost asymptotically; for uniform outcomes the unknown optimum costs exactly a
factor $4/3$ once $u\ge2$. We price imperfect estimates of the optimum exactly; our guarded rule, by default,
is never worse than equal allocation of half the budget, whatever the estimate. Replays of stored runs
(routing, job shops, black-box optimisation, 33 language-model pools; then TSP, assignment, MIPLIB, 104 hard job
shops) place most adaptive gains where the theory predicts.
For practice: invest in guarded estimates of the best value restarts reach, not in schedulers.
}%
\KEYWORDS{computing budget allocation; restarts; optimal stopping; minimax; extreme values}
\SUBJECTCLASS{Probability: stochastic model applications: restarts of randomised heuristics. Decision analysis: value of information: knowing the optimum. Dynamic programming/optimal control: allocating a shared budget of attempts.}
\AREAOFREVIEW{Stochastic Models}

%% file: sections/sec_intro.tex
\section{Introduction}\label{sec:intro}

A routing heuristic is restarted from many random seeds on each of many delivery instances, and the shortest tour of
each instance is kept. A mixed-integer solver is run on each instance with several seeds, whose performance varies
strongly (Lodi and Tramontani, 2013), and the best run is kept. Overnight factory planning solves each line's
scheduling instance by independent randomised restarts. In each case a shared budget of restarts is split across many
instances, each keeping its best solution. The usual practice gives every instance the same number of restarts; the
alternative is an adaptive scheduler that moves restarts during the run away from instances that look finished and
towards instances whose best value is still poor, as an operator does by hand (adaptive best-of-$N$ sampling for
language models, Damani et al., 2025; Raman, Asi and Kale, 2025, is a recent example). When is building such a scheduler worth it, and what is it worth to know each
instance's optimal value, or a bound on it?

We model the cost of a restart as the \emph{floor} of its instance, the lowest value that restarts of the instance can
approach, plus a random excess whose law is known up to this location. We take the floor to be the instance's optimal
value, as when restarts can come arbitrarily close to the optimum, and use ``floor'' as short for it throughout;
knowing the optimum, in the title, means knowing the floor. Below we call the instances \emph{inputs}, since the same
problem arises for questions sampled by a language model and for functions in black-box optimisation.

\paragraph{The answer: an information contrast.}
Without information on the floors, everything any scheduler can achieve, however adaptive, randomised or coupled
across inputs, is achieved, to within any $\varepsilon$, by a static split of the budget, fixed in advance from the inputs' laws, with each input
stopping on its own draws alone (Theorem~\ref{fl:thm:ceiling}). We call this value the \emph{no-information ceiling}.
It needs only a finite mean, and in a Weibull scale model it is bounded above and below through two parts
(Corollary~\ref{fl:cor:channels}): a \emph{heterogeneity} part, the gain from giving more restarts to inputs whose
outcomes are more spread out (inputs differ in scale), and a \emph{realisation} part, the gain from stopping an input
early when its own draws show that it is already close to its floor. For exponential outcomes of equal scale the
realisation part is zero, because the minimum of exponential draws is independent of their spacings, and no scheduler
without floor information beats equal allocation, exactly, at every integer budget and for every number of inputs;
given the floors, a scheduler halves the cost as the budget grows (Corollary~\ref{fl:prop:exp}). The same model thus
gives nothing to adaptivity and half the cost to knowing the optimum. For uniform outcomes of equal scale, which have the same tail
exponent at the floor, the range of the draws locates the floor: a floor-free rule saves $27\%$ of the cost of equal
allocation at ten restarts per input, and the unknown floor costs exactly a factor $4/3$ against the known-floor
optimum at every budget of at least two restarts per input (Corollary~\ref{fl:cor:unif}). The practical message is to
invest in estimates of the best value the restarts can reach, used through a guarded rule, not in schedulers: the value of floor information is the gap between the ceiling and the known-floor
optimum, priced exactly for exponential and uniform outcomes and bracketed in the Weibull scale model.

\paragraph{What is new beyond Kiefer (1957).}
For a single input at a fixed price per draw, the identity between the minimax risk and the best equivariant stopping
rule is an instance of Kiefer's (1957) sequential form of the Hunt--Stein theorem (for the invariance principle, see
Berger, 1985, Chapter~6). Three things are new. First, the loss here is the best value so far plus a sampling price,
an unbounded loss with recall, for which we verify Kiefer's condition under a first moment only
(Lemmas~\ref{af:lem:trunc} and~\ref{af:lem:window}). Second, the budget is shared across inputs and its realised use
is random; we reduce it exactly to a static split by strong duality, including the case of a zero price
(Lemma~\ref{af:lem:duality} and Remark~\ref{af:rem:zeroprice}). Third, a scheduler that couples the inputs is no
better than that split (Lemma~\ref{af:lem:product}). This is not a formality: when the floors are known to cluster, an
empirical-Bayes policy that pools the inputs costs $0.63$--$0.69$ times as much as equal allocation in our simulations
with exponential outcomes and equal floors, at $5$ to $80$ restarts per input (``Clustered floors'' in Section~\ref{fl:sec:ceiling}), and the theorem
shows that this gain is bought by the information in the clustering, not by adaptivity.

\paragraph{Two deliberate modelling choices.}
The policy is allowed to know each input's outcome law up to location; this only strengthens the
lower bound, which therefore holds for policies that must learn the laws (Remark~\ref{fl:rem:knowless}); only the
attainment of the ceiling uses the laws. And ``no information about the optimal values'' is formalised as a worst case
over them, which by Theorem~\ref{fl:thm:ceiling}(i) has the same value as the limit of the least Bayes risk when the
floors are drawn independently and uniformly from boxes of growing width. Floors known to cluster around a known
centre are information: they amount to a floor estimate for every input, which Proposition~\ref{fl:prop:imperfect}
prices.

\paragraph{Related lines.}
The problem sits between three classical lines of operations research. Like search theory (Koopman, 1957; Stone,
1975) it divides effort among cells, but the value of an extra attempt depends on an unknown distribution near an
unknown optimum. Like optimal computing budget allocation and value-of-information sampling (Chen et al., 2000;
Frazier, Powell and Dayanik, 2008; Chick and Frazier, 2012) it divides replications under a budget, but every instance
is kept and the objective is the sum of per-instance minima. Like optimal stopping with an unknown distribution
(Petruccelli, 1978; Samuels, 1981; Goldenshluger and Zeevi, 2022) it asks when further attempts are worthless, but the
budget is shared and recall is allowed. The same problem appears in language-model sampling, where the best of several
answers per question is kept (Brown et al., 2024; Snell et al., 2024); we include such data as one instance among the
systems above. Learning the floor during the run, when the shape of the law is known, is the subject of a companion
paper (\CompanionCite), whose results are not used here.

\paragraph{Why adaptive schemes sometimes pay and sometimes do not.}
Reported experience is mixed. Racing solver seeds pays on some instances and not on others (Adegbindin, Dietrich and
Pender, 2026). With verified success, adaptive index policies barely beat round robin unless a difficulty prior is
supplied (Bae, 2026a), while on unbounded reward-model scores a two-stage density estimate gains modestly (Raman, Asi
and Kale, 2025). What a policy can learn during the run is decided by whether an input's best value is an \emph{atom}
(a success reached or not) or approached through a \emph{density}, and whether the \emph{floor} is known; whatever the
run cannot reveal must be supplied as information. Throughout, the shape of each input's law is known; only its
location (the floor) may be unknown. Reported gains of adaptive best-of-$N$ methods are consistent with the ceiling: each uses floor information (a
verifier or a trained predictor), heterogeneity across inputs, or a different objective (Section~\ref{sec:related}).

\paragraph{Contributions.}
\begin{enumerate}[leftmargin=*]
\item \textbf{The no-information ceiling} (Section~\ref{fl:sec:ceiling}; Appendix~\ref{af:sec:ceiling}): for
independent attempts with known, possibly different laws per input, the exact minimax value of floor-free allocation,
approached to within any $\varepsilon$ by a static split with per-input equivariant stopping and needing only a finite mean, under an expected
budget, and asymptotically in the number of inputs under a realised one (Corollary~\ref{af:cor:realised}). In the
Weibull scale model it is bounded above and below through a heterogeneity and a realisation part
(Corollary~\ref{fl:cor:channels}).
\item \textbf{Closed forms.} For exponential outcomes the ceiling is the static optimum; with equal scales no
floor-free policy beats equal allocation, exactly, while knowing the floors halves the cost asymptotically
(Corollary~\ref{fl:prop:exp}; new for many instances sharing one budget, classical for one, Kiefer, 1957). For uniform outcomes the unknown floor
costs exactly one third more (Corollary~\ref{fl:cor:unif}).
\item \textbf{Using floor information} (Sections~\ref{fl:sec:known} and~\ref{fl:sec:imperfect}): the known-floor
benchmark, the exact cost of an imperfect floor estimate (Proposition~\ref{fl:prop:imperfect}), a guarded rule that is
never worse than uniform allocation of part of the budget (Proposition~\ref{fl:prop:guarded}), and the tolerance of
the static split to a wrong tail exponent (Corollary~\ref{af:cor:misspec}). The guarded rule's constants were fixed
before any test.
\item \textbf{Rules motivated by the theory, and prediction checks} (Sections~\ref{sec:experiments}
and~\ref{sec:limits}). We give one rule per information situation, each run with the information it uses declared (for
mixed scores the choice is empirical), and a diagnostic replay of stored attempts that checks
where the theory says information pays and where it says adaptation cannot pay: restarts on vehicle routing, job-shop
and black-box optimisation instances and $33$ language-model sample pools, then TSP, generalised assignment and MIPLIB
instances, and a pre-registered test on $104$ hard job shops.
\end{enumerate}

\paragraph{What this means for practice.}
The practical consequence is a rule of design (Section~\ref{sec:limits}): first measure what further restarts can
still remove (at most the remaining optimality gap, often much less), since allocation can only act on that. Without a floor, a bound or a prior, no adaptive scheduler beats a static split,
so effort is better spent on obtaining information (an optimum, a relaxation bound, a record of past runs); with it an
index rule, guarded when the information may be wrong, recovers much of the attainable gain. The static split is close
to equal allocation only for inputs of similar scale (not for TSP instances whose optima differ by a factor of about
300). The stakes scale with the gap that equal allocation leaves: at ten attempts per input even the reference, which
knows every input's law, lowers cost by less than one per cent on every routing, scheduling and assignment dataset
whose cost we report, but by $2.6\%$ (point estimate) on MIPLIB, whose median gap is $24\%$ (Table~\ref{tab:cost}).

\paragraph{Organisation.}
Sections~\ref{sec:setting}--\ref{sec:limits} give the model, the two cases in which the floor is not the issue, the
ceiling and the value of floor information, the evidence, the literature, and practical rules and limitations. The
proof of the ceiling is in the appendix, the other proofs in the e-companion, data and experimental details in the
supplementary notes.

%% file: sections/sec_setting.tex
\section{Setting and metrics}\label{sec:setting}

\paragraph{Inputs, attempts, budget.}
There are $\Nin$ inputs. An attempt on input $i$ returns a cost $Y_{i,j}$ (lower is better); attempts on the same input
are independent and identically distributed with distribution function $F_i$, and inputs are independent. A reward is
turned into a cost by changing its sign, and a success/failure outcome is coded as $0$ for success and $1$ for failure.
The total budget is $\Btot=\bud\Nin$ attempts, so $\bud$ is the average budget per input. After $n$ attempts on input
$i$ its value is the best so far, $\min_{j\le n}Y_{i,j}$, and the objective is the sum of these values over inputs.

A \emph{policy} chooses, before each attempt, the input that receives it, using all values observed so far and possibly
independent randomisation; a \emph{static} policy fixes the numbers of attempts in advance. A policy meets an
\emph{almost-sure budget} if it never makes more than $\Btot$ attempts, and an \emph{expected budget} if the expected
number of attempts is at most $\Btot$; the floor-information theorems use the expected budget unless stated otherwise.

\paragraph{The allocation problem as a Markov decision process.}
When the distributions $F_1,\dots,F_\Nin$ are known, the problem is a finite-horizon Markov decision process. The state
after $t$ attempts is $s_t=(n_{i,t},m_{i,t})_{i\le\Nin}$, where $n_{i,t}$ is the number of attempts on input $i$ and
$m_{i,t}=\min_{j\le n_{i,t}}Y_{i,j}$ its best value; the action is the input $a_t$ that receives the next attempt; the
transition draws $Y\sim F_{a_t}$ and replaces $m_{a_t,t}$ by $\min(m_{a_t,t},Y)$; the horizon is $\Btot$ (or a stopping
time with $\E\tau\le\Btot$ under the expected budget); and the objective is to minimise $\E\sum_i m_{i,\tau}$. Because
inputs are independent and the objective is a sum, the expected one-step improvement of input $i$ depends only on $m_{i,t}$ and
$F_i$; the greedy policy that takes the largest expected one-step improvement $\E(m_{i,t}-Y)^+$, $Y\sim F_i$, an
expected-improvement rule in the sense of Jones, Schonlau and Welch (1998) with known laws, is the reference of the
experiments below.
When the $F_i$ are unknown, the state must carry all observed values and the process becomes a Bayesian (partially
observed) one. Our results compare its optimal value under different information: the floor, a bound, or nothing
(Sections~\ref{sec:results} and \ref{sec:floor}).

\paragraph{Floor and near-floor tail.}
The \emph{floor} $\floor_i$ of input $i$ is the lower end point of the support of $F_i$, the best value the restarts
can reach; it is the input's optimal value when the restarts can reach the optimum (Section~\ref{sec:intro}). For a
heuristic whose restarts cannot reach the optimum, the model applies unchanged with $\floor_i$ above the optimal value,
and a known optimum is then a valid lower bound on $\floor_i$, not the floor itself (Section~\ref{sec:jsp}); if the
optimum is reached only with negligible probability, this reading holds approximately. The \emph{gap} after $n$ attempts
is $\gap_{i,n}=\min_{j\le n}Y_{i,j}-\floor_i\ge0$. We distinguish:
\begin{itemize}[leftmargin=*]
\item \emph{atom}: $F_i$ has mass $p_i>0$ at the floor and the rest of the mass is irrelevant (success/failure);
\item \emph{density}: $F_i(\floor_i+x)\sim c_i x^{\tail}$ as $x\downarrow0$, with exponent $\tail>0$; a small $\tail$ means
that values near the floor are common, a large $\tail$ that they are rare;
\item \emph{mixed}: an atom at the floor and a density above it;
\item \emph{lattice}: outcomes on a grid of step $h$.
\end{itemize}
The floor is \emph{known} when the policy can compute the gap (a known optimum that the restarts can reach, a score with a
known attainable ceiling) and \emph{unknown} otherwise. In the atom regime a \emph{verifier} reports whether an attempt succeeded; this
plays the role of a known floor.

\paragraph{Metrics.}
Experiments report the \emph{captured share}
\[
\capt=\frac{\text{value of uniform}-\text{value of the method}}{\text{value of uniform}-\text{value of the reference}},
\]
which is $0$ for uniform allocation and $1$ for the reference policy; the reference is the greedy policy that knows each
input's distribution (not a hindsight oracle). Section~\ref{sec:floor} measures costs
as average gaps against $\VK$ (the least cost of policies that know the floors), $\VU$ (the minimax cost of policies
that do not) and $\Vunif$ (the cost of uniform allocation); see Definition~\ref{fl:def:values}.

\paragraph{Which metric where.} The captured share $\capt$ is used in all experiments
(Section~\ref{sec:experiments}); cost ratios against the known-floor optimum, such as $\VU/\VK$ and
$\Vunif/\VK$ (lower is better, $1$ means as good as knowing the floors), in the floor-information results
(Section~\ref{sec:floor}). The factor $\rho_F(\nu)$ of Proposition~\ref{fl:prop:imperfect} is a cost ratio of this
kind. The value ratio used by the success/failure statements of the supplementary notes
(Section~\ref{app:classification}) is defined there.

\paragraph{Information.}
Throughout we state what each method is given: nothing; an exact floor; a valid lower bound that need not be attained
(a score ceiling); an estimate of the floor that may be wrong in either direction; or, in the atom regime, a prior on
each input's success probability. The phrase ``no side information'' is avoided because whether a method has been told
the floor turns out to decide most of the outcome.

%% file: sections/sec_results.tex
\section{Two cases in which the floor is not the issue}\label{sec:results}

Two cases are background for the rest of the paper: success/failure outcomes with a verifier, and densities with a
known floor. They differ in what a few attempts reveal.

\emph{Success/failure with a verifier.} With exchangeable success probabilities $p_i$ and no input-specific
information, round robin with stopping (attempt the unsolved input with the fewest failures) maximises the expected
number of inputs solved (Righter and Shanthikumar, 1989). Failures say little about difficulty: by Le Cam's
two-point method (Le Cam, 1973), telling a success probability $p$ from $p/2$ reliably takes a number of attempts of
the order of $1/p$, about as many as solving the input, so an oracle that knows the $p_i$ can be far ahead of any
policy that does not. We do not claim these observations as results of this paper; the supplementary notes
(Section~\ref{app:classification}) give precise statements with proofs, and no other result here uses them.

\emph{Density with a known floor.} If $F(y)=cy^{\tail}(1+o(1))$ near the floor and the floor is known, the gaps
themselves are on the scale of the input, and the near-floor constant can be estimated by the count estimator
$\hat c=(k/n)/y_{(k)}^{\tail}$ from the $k$-th smallest gap. The count index of Section~\ref{sec:experiments} uses this
estimate; we state no guarantee for it or for the resulting allocation.
The case of a density with an unknown floor is the subject of Section~\ref{sec:floor}; mixed and lattice laws are
discussed in Section~\ref{sec:limitations}.

%% file: sections/sec_floor.tex
\section{Floor information}\label{sec:floor}

This section asks what it is worth to know the \emph{floor} of an input, the best value that repeated sampling of
that input can approach, when the shape of the law is known. After the model and two tools we state the known-floor
benchmark $\VK$ (Proposition~\ref{fl:prop:known}) and the exact value of floor-free allocation, the no-information
ceiling (Theorem~\ref{fl:thm:ceiling}), with its closed form for exponential outcomes (Corollary~\ref{fl:prop:exp}).
Last come supplied floor estimates of limited quality and a guarded rule (Propositions~\ref{fl:prop:imperfect}
and~\ref{fl:prop:guarded}). Proofs: the ceiling in Appendix~\ref{af:sec:ceiling}, the rest in
Section~\ref{app:floor} and the e-companion sections after it; what is not covered is listed in
Section~\ref{sec:limits}. The short route: Corollary~\ref{fl:prop:exp}, Theorem~\ref{fl:thm:ceiling}, and the
paragraphs ``Two channels'' and ``Clustered floors'' of Section~\ref{fl:sec:ceiling}.

\subsection{Model, the three values, and assumptions}\label{fl:sec:model}

We use the setting of Section~\ref{sec:setting} in the following specialised form. There are $N$ inputs. Input $i$
has an unknown floor $L_i\in\R$ and an infinite tape of i.i.d.\ draws
\[
  Y_{i,j}=L_i+a\,W_{i,j},\qquad j=1,2,\dots,
\]
where $a>0$ is a known scale and the $W_{i,j}$ have a known distribution function $F$ on $(0,\infty)$ with density $f$.
Tapes of different inputs are independent. The \emph{gap} of input $i$ after $n$ draws is
\[
  g_{i,n}=\min_{j\le n}Y_{i,j}-L_i=a\min_{j\le n}W_{i,j}.
\]

\paragraph{Policies, budget and cost.}
A policy draws sequentially. Before each draw it chooses an input, using everything observed so far and an
independent randomisation $\Xi$. We write $T_i\ge 1$ for the number of draws that the policy finally makes on
input $i$, and we require $\sum_i T_i<\infty$ almost surely. The budget constraint holds in expectation:
\begin{equation}\label{fl:eq:budget}
  \frac1N\sum_{i=1}^N \E\,T_i \;\le\; u ,\qquad u\ge 1 .
\end{equation}
For a floor-free policy (defined below) the constraint~\eqref{fl:eq:budget} must hold \emph{for every} floor
vector $L=(L_1,\dots,L_N)$; it then also holds on average under any prior on $L$, which is all that the lower
bounds below use. The cost of a policy is
\[
  C=\frac1N\sum_{i}\E\,g_{i,T_i}.
\]
Throughout the section we assume $\E\,W<\infty$, which gives $\E\,g_{i,1}<\infty$.

\begin{definition}[Three values]\label{fl:def:values}
\leavevmode
\begin{enumerate}[label=\textup{(\roman*)}]
  \item A \emph{known-floor} policy observes the floors $L_i$ (equivalently, the gaps). $\VK(u)$ is the infimum
        of $C$ over known-floor policies satisfying~\eqref{fl:eq:budget}.
  \item A \emph{floor-free} policy observes only the raw values $Y_{i,j}$. Its cost may depend on the floor
        vector, and we write $C(\pi;L)$. We set $\VU(u)=\inf_{\pi\ \text{floor-free}}\sup_{L\in\R^N}C(\pi;L)$.
  \item The \emph{uniform} allocation takes $T_i=u$ for every $i$ (for integer $u$), and
        $\Vunif(u)=\E\,g_{1,u}$.
\end{enumerate}
\end{definition}

Clearly $\VK(u)\le\VU(u)\le\Vunif(u)$. We shall use the one-draw gain function
\begin{equation}\label{fl:eq:r}
  r(g) \;=\; \E\pos{g-aW} \;=\; \int_0^g F(x/a)\,dx ,
\end{equation}
which is continuous, and strictly increasing where $F>0$, together with
\[
  q(t)=\P(aW\le t)=F(t/a),\qquad m(t)=\E[aW\mid aW\le t].
\]
Since $r(t)=q(t)\,(t-m(t))$,
\begin{equation}\label{fl:eq:m}
  m(t)\;=\;t-\frac{r(t)}{q(t)}\qquad\text{whenever } q(t)>0 .
\end{equation}

\begin{assumption}[Conditions on the shape]\label{fl:ass:A}
Each result below states which of the following conditions it uses.
\begin{enumerate}[label=\textup{(A\arabic*)},ref=\textup{(A\arabic*)}]
  \item\label{fl:A1} \emph{Power law at the floor.} There are $c>0$ and $\beta>0$ with $F(x)\sim c\,x^{\beta}$
        as $x\to0$.
\end{enumerate}
\end{assumption}

Under~\ref{fl:A1}, integrating the asymptotic relation in~\eqref{fl:eq:r} and
using~\eqref{fl:eq:m} (Karamata's theorem) gives, as $t\to0$,
\begin{equation}\label{fl:eq:A1cons}
  r(t)\;\sim\;\frac{c\,t^{\beta+1}}{(\beta+1)\,a^{\beta}},\qquad
  q(t)\;\sim\; c\,(t/a)^{\beta},\qquad
  m(t)\;=\;t-\frac{r(t)}{q(t)}\;\sim\;\frac{\beta}{\beta+1}\,t .
\end{equation}
We write
\begin{equation}\label{fl:eq:tstar}
  \tstar \;=\; a\,(c\,u)^{-1/\beta}
\end{equation}
for the natural threshold scale at budget $u$. The shapes $\mathrm{Gamma}(\beta,1)$ and $\mathrm{Weibull}(\beta)$
satisfy \ref{fl:A1}, with $c=1/\Gamma(\beta+1)$ and $c=1$, for every $\beta>0$.

\subsection{Two tools: decoupling and the loss identity}\label{fl:sec:tools}

Two tools, stated and proved in Section~\ref{af:sec:tools}, drive every bound. \emph{Decoupling}
(Lemma~\ref{fl:lem:decoupling}): for every policy of either kind that satisfies~\eqref{fl:eq:budget} and every
$\lambda\ge0$, $C\ge\frac1N\sum_i\E[g_{i,T_i}+\lambda T_i]-\lambda u$, so the problem splits into per-input stopping
problems at a common price $\lambda$. \emph{Loss identity} (Lemma~\ref{fl:lem:loss}): for one input the threshold rule
$\tau_{\mathrm K}=\inf\{n\ge1:r(g_n)\le\lambda\}$ minimises $J(\tau)=\E[g_\tau+\lambda\tau]$ over stopping times that
see the floor, with value $v_{\mathrm K}(\lambda)$, and the excess of any other stopping time is an exact sum of
one-step regrets. Hence (Corollary~\ref{fl:cor:lower}) $\VK(u)\ge\sup_{\lambda>0}\{v_{\mathrm K}(\lambda)-\lambda u\}$.

\subsection{Known floor: the benchmark}\label{fl:sec:known}

The benchmark is not new: it is the reservation-value computation of search theory (McCall, 1970; Weitzman, 1979).

\begin{proposition}[Known floor]\label{fl:prop:known}
Assume~\ref{fl:A1} and $\E\,W<\infty$. As $u\to\infty$,
\[
  \VK(u)\;\sim\;\frac{\beta}{\beta+1}\,a\,(c\,u)^{-1/\beta}\;=\;\frac{\beta}{\beta+1}\,\tstar,
  \qquad
  \Vunif(u)\;\sim\;\Gamma\!\Bigl(1+\frac1\beta\Bigr)\,a\,(c\,u)^{-1/\beta}
  \quad(u\ \text{integer}).
\]
\end{proposition}

Exactly (Remark~\ref{fl:rem:known-exact} in Section~\ref{af:sec:known}),
\[
  \VK(u)=m(t_u)\ \text{ with } q(t_u)=1/u,
  \qquad
  v_{\mathrm K}(\lambda)=t_\lambda\ \text{ where } r(t_\lambda)=\lambda .
\]

\subsection{The no-information ceiling}\label{fl:sec:ceiling}

We now state exactly how much a floor-free policy can gain over uniform allocation, in a model in which every input
may have its own law. Only this subsection allows different laws, since the heterogeneity part of the ceiling needs
them; Section~\ref{fl:sec:imperfect} returns to the common scale and shape of Section~\ref{fl:sec:model}. Let
\[
  Y_{i,j}=L_i+W_{i,j},\qquad W_{i,j}\ge0\ \text{i.i.d.\ in }j\ \text{with a known law }F_i,\qquad \mu_i=\E\,W_{i,1}<\infty,
\]
with independent tapes and unknown floors $L\in\R^N$; the model of Section~\ref{fl:sec:model} is the case
$F_i=\mathrm{law}(aW)$. A stopping rule $\sigma\ge1$ for one input is \emph{translation-equivariant} if the event
$\{\sigma\le n\}$ depends only on the differences $Y_j-Y_1$, $j\le n$, and an independent randomisation; its expected gap
and $\E\,\sigma$ then do not depend on the floor. Define the per-input equivariant frontier and its budgeted sum
\begin{gather*}
  \varphi_i(v)=\inf\Bigl\{\E\min_{j\le\sigma}W_{i,j}:\ \sigma\ \text{equivariant},\ \E\,\sigma\le v\Bigr\}\quad(v\ge1),\\
  \Phi(u)=\inf\Bigl\{\tfrac1N\textstyle\sum_i\varphi_i(u_i):\ u_i\ge1,\ \tfrac1N\sum_iu_i\le u\Bigr\}.
\end{gather*}
Each $\varphi_i$ is convex, nonincreasing and continuous, with $\varphi_i(1)=\mu_i$.

\begin{theorem}[No-information ceiling]\label{fl:thm:ceiling}
Assume $W_{i,j}\ge0$ and $\mu_i<\infty$ for every $i$, and let $u>1$ be real.
\begin{enumerate}[label=\textup{(\roman*)}]
\item Every floor-free policy (adaptive, randomised, coupled across inputs, and knowing every $F_i$) that
satisfies~\eqref{fl:eq:budget} for every $L$ has $\sup_{L}C(\pi;L)\ge\Phi(u)$. The bound needs the budget only on average
under a diffuse prior on the floors, so it also holds under an almost-sure budget, and the least Bayes risk under floors
drawn uniformly from $[-R,R]^N$ tends to $\Phi(u)$ as $R\to\infty$.
\item For every $\eps>0$ a \emph{static split} $u_i$ that depends only on $(F_i)$, with on each input an equivariant
stopping rule that uses only that input's draws and has $\E\,T_i\le u_i$, costs at most $\Phi(u)+\eps$ for every $L$.
\end{enumerate}
Hence the minimax value of floor-free allocation is $\Phi(u)$, and for integer $u$ the largest minimax gain over uniform allocation without floor
information is $G^*=1-\Phi(u)/\bigl(\frac1N\sum_i\E\min_{j\le u}W_{i,j}\bigr)$ (when the denominator is positive).
\end{theorem}

The proof (Appendix~\ref{af:sec:ceiling}) decouples the inputs (Lemma~\ref{fl:lem:decoupling}); shows that under
a product prior on the floors the other inputs' draws carry no information about input~$i$'s floor, so coupling is
useless; bounds the Bayes risk of any stopping rule on one input under a uniform prior on $[-R,R]$ by the equivariant
value, uniformly in the rule; and couples the inputs through the budget by Lagrangian duality. It uses only
$\E\,W_{i,1}<\infty$: no density, no tail exponent and no second moment.

\paragraph{Two channels.}
In the scale model $F_i=\mathrm{law}(a_iW)$ with Weibull $W$ of exponent $\beta$, the gain is bounded above and below
in terms of a \emph{heterogeneity} part, the gain of the best static split of the continuous relaxation, attained at
$n_i^*=uN\,a_i^p/\sum_ja_j^p$, which is $G_{\mathrm{het}}=1-M_p(a)/M_1(a)$ with $p=\beta/(\beta+1)$ and $M_p$ the power mean, and a \emph{realisation} part
$E(v)=1-\varphi(v)/\bigl(\Gamma(1+1/\beta)\,v^{-1/\beta}\bigr)$, which at integer $v$ is the share of one input's
cost that equivariant stopping saves at budget $v$.
With $\bar E=\sup_{v\ge1}E(v)\in[0,1]$, and when the static optimum gives every input at least one draw,
\[
  (1-G_{\mathrm{het}})(1-\bar E)\;\le\;1-G^*\;\le\;(1-G_{\mathrm{het}})(1-E_{\mathrm{lo}}),\qquad E_{\mathrm{lo}}=\min_iE(n_i^*)
\]
(Corollary~\ref{fl:cor:channels}). For exponential outcomes $\varphi(v)$ is exactly the chord of $1/k$ through
the integers (Proposition~\ref{af:prop:chord}), so $\bar E=0$ and $G^*\le G_{\mathrm{het}}$, with equality exactly when the static
optimum is integer. For $\beta\ne1$ the realisation part has no closed form; it is at most the known-floor gain
(Section~\ref{sec:limits} records what is known of its size). The theorem is the exact form of the statement in the
introduction that, beyond differences in scale, the gain must come from information supplied from outside the run.

The chord result gives the exponential case in closed form.

\begin{corollary}[Exponential outcomes]\label{fl:prop:exp}
Let $W\sim\mathrm{Exp}(1)$, so that $\beta=1$ and $c=1$.

\emph{Heterogeneous scales.} Let $F_i=\mathrm{law}(a_iW)$ with $a_i>0$, let $u\ge1$ and
$K_u=\{(u_i)\in[1,\infty)^N:\ \frac1N\sum_iu_i\le u\}$. Every floor-free policy $\pi$ (adaptive, randomised, coupled
across inputs) that satisfies the expected-budget constraint~\eqref{fl:eq:budget} has
\[
  \sup_{L\in\R^N}C(\pi;L)\;\ge\;S(u):=\min_{K_u}\frac1N\sum_i\frac{a_i}{u_i}.
\]
If a minimiser $n$ of $S(u)$ is integer, then $\VU(u)=S(u)$, attained by the static allocation $T_i=n_i$; when no
constraint $n_i\ge1$ binds, the minimiser is $n_i\propto\sqrt{a_i}$.

\emph{Equal scales.} Let $a_i=a$. For every $N\ge1$, every integer $u\ge1$ and every
floor-free policy $\pi$ (adaptive, randomised, coupled across inputs) that satisfies the expected-budget
constraint~\eqref{fl:eq:budget},
\[
  \sup_{L\in\R^N}C(\pi;L)\;\ge\;\frac{a}{u}\;=\;\Vunif(u).
\]
Hence $\VU(u)=\Vunif(u)=a/u$ exactly, whereas $\VK(u)\sim a/(2u)$ by Proposition~\ref{fl:prop:known}.

\end{corollary}

\begin{remark}[Scope and meaning]\label{fl:rem:exp-scope}
For exponential outcomes no rule, however adaptive, improves on drawing every input equally often, uniformly in $L$ and
at any integer budget, whereas knowing the floors halves the cost asymptotically: the minimum of exponential samples is
independent of the spacings (Basu's theorem, Basu, 1955; Remark~\ref{fl:rem:exp-credit}). The statement is minimax over \emph{all}
floor vectors; floors that are known to cluster are information, and pooling then pays (``Clustered floors''
below).\label{fl:rem:exp-meaning}
The exponent alone does not fix the loss. For $W\sim\mathrm{Uniform}(0,1)$, also with $\beta=1$, and identical inputs
with scale $a$, $\VU(u)=2a/(3u)$ and $\VK(u)=a/(2u)$ exactly for every real $u\ge2$, so $\VU/\VK=4/3$, against $2$ for
exponential outcomes; $\Vunif(u)=a/(u+1)$. The ceiling is attained by stopping an input once the width
$a-(\max-\min)$ of the floors consistent with its draws falls to $2a/u$ (Corollary~\ref{fl:cor:unif} in
Section~\ref{app:unif}). The upper end of the uniform law also locates the floor.
\end{remark}

Two extensions are proved in the e-companion. Knowing less cannot help: a policy that does not know the
laws is, at each true law, a floor-free policy, so the ceiling bounds it too (Remark~\ref{fl:rem:knowless}). And the
ceiling, stated under the expected budget~\eqref{fl:eq:budget}, is also attained under a realised budget
$\sum_iT_i\le N\bud$ asymptotically as $N\to\infty$ (Corollary~\ref{af:cor:realised}).

\paragraph{Why the worst case over floors.}
The ceiling is a supremum over all floor vectors, and the policy is allowed to know every law and scale. Both choices
are deliberate. Knowing the laws only helps the policy, so the bound also holds, a fortiori, for rules that must learn
them; only its attainment uses them. The worst case over floors is what \emph{no information about the floors}
means: by part~(i) the same value is the limit of the least Bayes risk when the floors are drawn independently and
uniformly from intervals of growing width.

\paragraph{Clustered floors.}
What if the floors are not anywhere, but clustered? The ceiling is a worst case over floor vectors, so it says
nothing against a policy that is told, or may assume, that the floors are exchangeable and concentrated. Such a
policy has information about the floors, and pooling the inputs can then beat uniform allocation. For exponential
outcomes ($N=20000$; supplementary notes, Section~\ref{af:sec:numerics}) an empirical-Bayes policy that
pools the inputs costs $0.690$, $0.642$ and $0.631$ times the cost of uniform allocation at $u=5,20,80$ when all
floors are equal, and $0.696$, $0.669$ and $0.830$ when the floors are drawn from $\mathcal N(0,0.02^2)$; with wide random
floors, ten adaptive floor-free policies all cost at least as much as uniform allocation, as
Corollary~\ref{fl:prop:exp} requires. The theorem thus locates the gain: it is bought by the concentration of the
floor distribution, not by adaptivity, and it shrinks as that distribution spreads.

The two ends are covered by results of this paper. Widely spread floors are the setting of
Theorem~\ref{fl:thm:ceiling}: adaptivity cannot pass the ceiling. Floors that cluster around a known centre are the
same thing as a floor estimate for every input, with the spread as its error; this is the model of
Proposition~\ref{fl:prop:imperfect} (Section~\ref{fl:sec:imperfect}), which prices the error exactly and says when
the estimate beats uniform allocation. When the quality of the estimate is not known, the guarded rule
(Proposition~\ref{fl:prop:guarded}) bounds the damage. A broken worst-case assumption therefore moves the problem
into Proposition~\ref{fl:prop:imperfect}, not outside the paper. How concentrated the floors must be is quantitative:
to second order (Proposition~\ref{fl:prop:imperfect}\ref{fl:F:b},\ref{fl:F:c}) the plug-in rule beats uniform
allocation while the standard deviation of the error, in stopping thresholds, is below
$\{2[(\tail+1)\Gamma(1+1/\tail)/\tail-1]/(\tail+1)\}^{1/2}$, which is about $0.3$ at $\tail=3$, $0.6$ at $\tail=1.5$ and
$1.0$ at $\tail=1$; floors estimated from the run itself in our experiments err by $0.8$--$1.5$ thresholds
(Section~\ref{sec:experiments}). The exact minimax value
for intermediate spreads is open (Section~\ref{sec:limits}). Pooling the inputs to estimate the
tail exponent is of a different kind: it pools shapes, not floors, and its estimate does not depend on the scales
(Proposition~\ref{af:prop:pooled}).

\paragraph{A wrong exponent.}
The rules that exploit heterogeneity use $\beta$. A policy that believes the exponent is $\beta'$ splits in proportion
to $a_i^{p'}$ with $p'=\beta'/(\beta'+1)$. For every scale law the logarithm of its cost relative to uniform is convex
in the exponent weight and minimal at $p$, so the loss is of second order in $p'-p$; underestimating the exponent
($\beta'\le\beta$) keeps at least the share $p'/p$ of the heterogeneity gain and is never worse than uniform; and for
lognormal scales the share of the log-gain kept is exactly $1-\bigl((\beta'-\beta)/(\beta(\beta'+1))\bigr)^2$, e.g.\
at least $0.92$ for $\beta=1.5$ and $\beta'\in[0.75,3]$ (Corollary~\ref{af:cor:misspec}).
The rules of Section~\ref{sec:experiments} do not know $\beta$: they estimate a common exponent from two held-out
probes per input, $\hat\beta=N/\sum_i\log(Y_{i,\max}/Y_{i,\min})$, a pooled form of Hill's (1975) estimator that
does not depend on the scales. It is exact in law for power-law outcomes, and in the Weibull scale model it converges
to $\beta/(2\log2)\approx0.72\,\beta$, an underestimate, the side on which the corollary keeps a guaranteed share
of the gain (Proposition~\ref{af:prop:pooled}); the corollary is thus the error tolerance of that estimate.

\paragraph{What is taken from Kiefer (1957) and what is added.}
For a single input at a fixed price per draw, the identity between the minimax risk and the best equivariant stopping
rule is an instance of Kiefer's (1957) sequential form of the Hunt--Stein theorem: our translated rules and the
averaging over growing windows follow his scheme, and the per-price splitting is the decoupling lemma
(Lemma~\ref{fl:lem:decoupling}). Three steps are not covered by these two ingredients. (i) \emph{One input, stopping
with recall.} The diffuse-prior bound on the Bayes risk (Lemma~\ref{af:lem:window}) holds uniformly over all stopping
rules and needs only a finite mean; this is the verification of Kiefer's condition for unbounded losses in the case of
stopping with recall, where the loss is the best value so far plus the price of the draws, under a first moment only
(Lemma~\ref{af:lem:trunc}). (ii) \emph{Many inputs and a shared random budget.} A policy that chooses which input to
draw, and couples the inputs through a shared budget whose realised use is random, reduces exactly to a static split
with independent equivariant stopping on each input. The other inputs carry no information on an input's floor under
a product prior (Lemma~\ref{af:lem:product}), and the budget constraint, which is on expectations rather than a fixed
price per draw, is handled by a subgradient of the value function of the budget, that is, by strong duality
(Lemma~\ref{af:lem:duality}), including the case of a zero price (Remark~\ref{af:rem:zeroprice}). (iii)
\emph{Other budgets and Bayes risks.} Because the lower bound needs the budget only on average under the diffuse
prior, it transfers to almost-sure budgets and to the least Bayes risk under floors drawn uniformly from growing boxes,
whose limit is the same value $\Phi(u)$ (Theorem~\ref{af:thm:ceilfull}\ref{af:ceil:d}).

\paragraph{Beyond exponential and uniform outcomes.}
For other shapes the ceiling has no closed form, and how it compares with $\VK$ for a common known shape and scale,
in particular whether and how fast the floor is learned during the run as the budget grows, is the subject of a
companion paper (\CompanionCite). In words: for smooth shapes such as Weibull and Gamma the relative loss against $\VK$
stays bounded away from zero as the budget grows when the tail exponent is below two, and vanishes, slowly, from
exponent two on. The present paper uses none of these results. Information supplied from outside the run is what the
rest of this section prices.

\subsection{Imperfect floor estimates and a guarded rule}\label{fl:sec:imperfect}

So far the floor was either known exactly or not known at all. In practice the information lies in between: a
relaxation bound, a predictor or a pooled estimate gives each input a floor estimate of limited quality. This
subsection prices such an estimate and gives a rule that cannot do much worse than uniform allocation when the estimate
is bad.

As in Sections~\ref{fl:sec:model}--\ref{fl:sec:known}, all inputs here share one scale and one shape, so that the
price of an error in the floor is not mixed with the estimation of scales. We now suppose that the policy is given a
floor estimate $\hat L_i$ for every input. For $s\in\R$ the plug-in rule
$\mathrm{PLUG}(s)$ draws input $i$ until a value $\le\hat L_i+s$ appears (Figure~\ref{fig:floorerror} below;
Section~\ref{af:sec:imperfect}).

\begin{proposition}[Imperfect floor estimate]\label{fl:prop:imperfect}
Consider the model of Section~\ref{fl:sec:model} with the exact power law $F(x)=c\,x^{\beta}$ for $0\le x\le x_0$.
Let $\hat L_i=L_i+\tstar Z_i$ with $\tstar=a\,(c\,u)^{-1/\beta}$, where $Z_i$ has a law $\nu$ with bounded
support and $Z_i$ is independent of the tape of input $i$. Let
\begin{align*}
  b&=\E\,Z, && \zeta=-\operatorname*{ess\,inf}Z\quad\text{(of any sign)},\\
  \Omega(R)&=\E\,(R+Z)^{-\beta}\ \text{ for } R>\zeta, && \Omega(\zeta):=\Omega(\zeta+)\in(0,\infty],
\end{align*}
and let
\[
  R^{*}=\begin{cases}
    \text{the unique root of $\Omega=1$ in $(\zeta,\infty)$} & \text{if } \Omega(\zeta)>1,\\
    \zeta & \text{if } \Omega(\zeta)\le1.
  \end{cases}
\]
Let $u$ be so large that
\[
  \bigl(R^{*}+\operatorname*{ess\,sup}Z\bigr)\,\tstar\le a\,x_0 .
\]
Then $\mathrm{PLUG}(R^{*}\tstar)$ satisfies $T_i\ge1$, $T_i<\infty$ almost surely,
\[
  \E\,T_i=u\,\min(1,\Omega(\zeta))\le u\qquad\text{(with equality if and only if $\Omega(\zeta)\ge1$)},
\]
and
\[
  C\;=\;\frac{\beta}{\beta+1}\,(R^{*}+b)\,\tstar\;=\;\rho_F(\nu)\,\VK(u)\quad\text{exactly},
  \qquad\rho_F(\nu):=R^{*}+b\;\ge\;1,
\]
with $\rho_F(\nu)=1$ if and only if $Z$ is almost surely constant. Among the rules $\mathrm{PLUG}(s)$ with
$\E\,T_i\le u$, this value of $s$ is the best one. A sufficient condition for $\Omega(\zeta)>1$ is
$\P(Z=-\zeta)>0$, or $\zeta+b\le1$. Moreover:
\begin{enumerate}[label=\textup{(\alph*)}]
  \item\label{fl:F:a} $\rho_F(\nu)$ depends on $\nu$ only through the law of $Z-b$. (A bias that is known to the
        designer, or that is absorbed by calibrating $s$ to the budget, costs nothing.)
  \item\label{fl:F:b} If $|Z-b|\le\delta_Z<1$ almost surely, then
        $\bigl|\rho_F(\nu)-1-\frac{\beta+1}{2}\Var Z\bigr|\le K(\beta,\delta_Z)\,\E\,|Z-b|^{3}$.
  \item\label{fl:F:c} If $\rho_F(\nu)<(\beta+1)\,\Gamma(1+1/\beta)/\beta$, then
        \[
          \frac{C}{\Vunif(u)}\;\longrightarrow\;\frac{\rho_F(\nu)\,\beta}{(\beta+1)\,\Gamma(1+1/\beta)}\;<\;1
          \qquad\text{as }u\to\infty\ (u\text{ integer}),
        \]
        and if $\rho_F(\nu)$ is larger than this bound then $\mathrm{PLUG}$ is asymptotically worse than the
        uniform allocation.
\end{enumerate}
\end{proposition}

The error in Proposition~\ref{fl:prop:imperfect} shrinks with the budget, like $\tstar\sim u^{-1/\beta}$. An estimate
of fixed accuracy, such as a relaxation bound or the minimum of a fixed record of past runs, does not: measured in
stopping thresholds its error grows with $u$, so $\rho_F\to\infty$ (Remark~\ref{fl:rem:imperfect}), and by
part~\ref{fl:F:c} the plug-in rule becomes worse than uniform allocation once the budget is large enough.

\paragraph{The guarded rule.}
The plug-in rule therefore has no protection against a bad estimate, and for a fixed estimate the budget itself
eventually makes the estimate bad. For $\gamma\in(0,1)$, integer $u\ge1$ and a threshold
$s>0$, the \emph{guarded rule} $\mathsf P_\gamma$, given floor estimates $\hat L_i$ of arbitrary quality,
proceeds as follows.
\begin{enumerate}[label=\textup{\arabic*.}]
  \item \emph{Uniform phase.} Draw $n_1=\lceil(1-\gamma)u\rceil$ values from every input.
  \item \emph{Guided phase.} Spend at most the remaining $Nu-Nn_1$ draws: take the inputs in any order, and draw
        from input $i$ while its current minimum is above $\hat L_i+s$; stop when the remaining draws are used up.
\end{enumerate}
Let $x(\gamma)$ be the unique positive root of
\begin{equation}\label{fl:eq:xgamma}
  \exp\bigl(-(1-\gamma)\,x\bigr)\;=\;\gamma\,x ,
\end{equation}
and define, with $x=x(\gamma)$,
\begin{equation}\label{fl:eq:kgamma}
  k(\gamma)\;=\;\int_0^{x^{1/\beta}}z\;d\Bigl(1-e^{-(1-\gamma)z^{\beta}}\Bigr)
     \;+\;e^{-(1-\gamma)x}\,\frac{\beta}{\beta+1}\,x^{1/\beta}.
\end{equation}

\begin{proposition}[Guarded rule]\label{fl:prop:guarded}
Let $u\ge1$ be an integer, $\gamma\in(0,1)$ and $n_1=\lceil(1-\gamma)u\rceil$.
\begin{enumerate}[label=\textup{(\roman*)}]
  \item\label{fl:G:rob} \emph{Robustness} (needs only $\E\,W<\infty$). For every $N$, every $s$ and every family
        $(\hat L_i)$, which may be arbitrary random variables depending on the floors, on all tapes and on extra
        randomness, and for every order rule in step~2: $\mathsf P_\gamma$ makes at most $Nu$ draws surely,
        $T_i\ge n_1$, and $g_{i,T_i}\le g_{i,n_1}$ surely. Hence $C\le\Vunif(n_1)$.
        Under \ref{fl:A1}, $\Vunif(n_1)/\Vunif(u)\to(1-\gamma)^{-1/\beta}$ as $u\to\infty$.
  \item\label{fl:G:con} \emph{Consistency.} Assume $\E\,W<\infty$, $F(x)=c\,x^{\beta}$ on $[0,x_0]$,
        $\hat L_i=L_i$, and $s=\bigl(x(\gamma)\,(1+\xi)^{\beta}\bigr)^{1/\beta}\,\tstar$ with $\xi>0$. Then
        \[
          \lim_{\xi\to0}\ \lim_{u\to\infty}\ \lim_{N\to\infty}\ \frac{C}{\tstar}\;=\;k(\gamma),
        \]
        with $k(\gamma)$ given by~\eqref{fl:eq:kgamma}. The function $k$ is continuous, with
        $k(1-)=\beta/(\beta+1)$ and $k(0+)=\Gamma(1+1/\beta)$.
\end{enumerate}
\end{proposition}

\begin{remark}[Meaning and numerical check]\label{fl:rem:guarded}
$\gamma$ is a dial between safety and gain, in the consistency--robustness format of algorithms with predictions; at
finite $u$ the robustness bound is $\Vunif(n_1)$. A synthetic check agreed with
Propositions~\ref{fl:prop:imperfect} and~\ref{fl:prop:guarded} to within $1.2\%$ (supplementary notes, Section~\ref{af:sec:numerics}).
The constants of the rule in our replays, $\gamma=1/2$ and a cap of $3\bud$ draws per input, were fixed before any test.
The cap is not only a practical choice: in a fluid model, every point of the safety/gain frontier is attained by a
rule with a finite cap and no uncapped rule lies on it (supplementary notes, Proposition~\ref{fl:thm:frontier}, a
fluid-model statement with a proof sketch, not used elsewhere in the paper); the replay constants lie near that frontier
(Figure~\ref{fig:floorerror}, right).
\end{remark}

\begin{figure}[t]\centering
\includegraphics[width=0.44\linewidth]{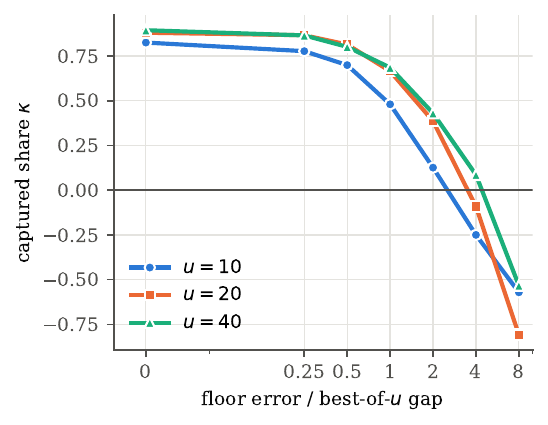}\hfill
\includegraphics[width=0.44\linewidth]{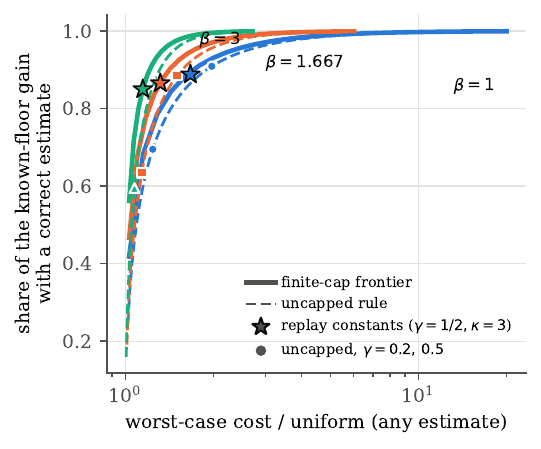}
\caption{Left: captured share of the known-floor rule when every input's floor is under-estimated by an independent error, in units of the best-of-$\bud$ gap (synthetic, $\tail=1.667$, scale spread $1$). Small errors cost little; errors of a few gaps make the rule worse than uniform. Right: the guarded rule of Proposition~\ref{fl:prop:guarded}: worst-case cost for any estimate against the share of the gain kept when the estimate is correct. Dashed: the uncapped rule of the proposition as $\gamma$ varies (markers at $\gamma=0.2,0.5$). Solid: rules with a cap of $\kappa\bud$ draws per input, evaluated numerically in a fluid model (not simulated). Stars: the constants used in our replays, $\gamma=1/2$, $\kappa=3$.}\label{fig:floorerror}
\end{figure}

%% file: sections/sec_experiments.tex
\section{Evidence from stored restarts}\label{sec:experiments}

This diagnostic section asks whether, on stored restarts of standard benchmarks, the gains of adaptive allocation fall
where the theory puts them: little without floor information, much with an exact floor, something in between with a
bound that is often attained, safely with a guarded floor estimate, and, for success/failure outcomes, only with a
difficulty prior. Each information situation gets a rule motivated by the theory, with the information and the regime
declared. The checks are directional, not tests of the theorems' constants; failed predictions are reported where they
occur.

\subsection{Protocol}
\paragraph{Data and replay.} Thirty-six datasets of stored attempts (three of optimisation restarts and $33$
language-model pools): costs of restarted heuristics on vehicle routing
(CVRP, PyVRP runs; Wouda, Lan and Kool, 2024) and job-shop scheduling (JSSP) instances; black-box optimisation (BBOB
functions of COCO, Hansen et al., 2021, with CMA-ES runs, Hansen and Ostermeier, 2001; optimum known); and, as a further
instance of the problem, language-model pools: success/failure on mathematics, code and proof benchmarks,
CodeContests partial scores, and reward-model scores of answers (the Weaver pools of Saad-Falcon et al., 2025). After
the predictions were frozen we added restarted 2-opt and iterated local search on TSPLIB instances (Reinelt, 1991),
generalised assignment instances (GAP, generated as by Chu and Beasley, 1997, with the LP bound) and MIPLIB 2017
instances (Gleixner et al., 2021) solved by HiGHS (Huangfu and Hall, 2018) under random seeds (supplementary notes,
Section~\ref{app:s3}). Each input's pool is replayed in a random order at $\bud=10,20,40$ attempts per input, and
results are averaged over ten orders. Every rule spends at most $\Nin\bud$ attempts on every replay (a realised budget,
Algorithm~\ref{alg:guarded}), which implies the expected budget of Theorem~\ref{fl:thm:ceiling}: the ceiling bounds
every rule here at every number of inputs, and only its attainment under a realised budget is asymptotic in $\Nin$
(Corollary~\ref{af:cor:realised}). We report the captured share $\capt$ of the gain of an adaptive reference over
uniform allocation (Section~\ref{sec:setting}). Rules and constants were fixed on two thirds of each dataset's inputs
(splits S1 and S2, assigned by a hash), from which the numbers below come; the sealed last third (S3) and the further
TSP, GAP and MIPLIB data were used once, after the predictions had been fixed (supplementary notes,
Section~\ref{app:s3}).

\paragraph{Baselines and information.} Round robin with stopping (ReD; Meir et al., 2026), the elimination rule of Zuo
and Zhu (2026) and a predictor-greedy rule for success/failure outcomes; AdaBoN (Raman, Asi and Kale, 2025; our audited
re-implementation, settings chosen on development data), successive halving (after Karnin, Koren and Somekh, 2013, and
Jamieson and Talwalkar, 2016; variant in the supplementary notes) and the probe rule of Bae (2026b) for scores. Every
table states what the methods are given; a floor or bound, when supplied, is supplied to every method that can use it;
for AdaBoN we report the published method and a bound-aware variant that clips samples from the estimated density at
the bound. Code and logs: supplementary notes, Section~\ref{supp:experiments}.

\subsection{The rules as run}\label{sec:rules}
Each rule makes five probes per input (or the forced phase below), then gives the remaining budget one attempt at a
time to the input with the largest index. The theory assumes the exponent $\tail$ known; the rules estimate it.
\begin{itemize}[leftmargin=*]
\item \emph{Success/failure with a verifier, and lattice scores}: round robin over unsolved inputs
(\emph{theorem-backed} for success/failure, Righter and Shanthikumar, 1989; an empirical choice for lattice scores).
With a difficulty prior $\hat p_i$ (\emph{heuristic}): the tempered rule of Bae (2026a), Thompson sampling from a Beta
posterior whose prior carries four pseudo-observations centred at $\hat p_i$.
\item \emph{Density or mixed, exact floor} (\emph{heuristic}): the count index
$J_i=(k/n)\,\tau^{-\tail}\,b^{\tail+1}/(\tail+1)$, where $b$ is the current gap, $\tau$ the $k$-th
smallest gap ($k\approx0.2n$, at least three; $k\le3$ when the spread of the probe log-gaps exceeds $0.35$), so that
$(k/n)/\tau^{\tail}$ is the count estimate of the scale, and $\tail$ a heuristic pooled estimate from two held-out
probes per input (its limit and error tolerance: Proposition~\ref{af:prop:pooled}, Corollary~\ref{af:cor:misspec}). It
estimates the threshold rule of Lemma~\ref{fl:lem:loss}; an input at the floor is finished. For mixed scores, for which no theorem
here prescribes a rule, it is an empirical choice (Section~\ref{sec:limitations}).
\item \emph{A bound or a floor estimate} (\emph{theorem-backed} for its safety part,
Proposition~\ref{fl:prop:guarded}\ref{fl:G:rob}): the guarded rule of Proposition~\ref{fl:prop:guarded} around the
count index, Algorithm~\ref{alg:guarded} ($\gamma=1/2$, cap $3\bud$, exponent estimated without the floor); with a
bound, an attempt at the bound ends its input. The constants were set before any test.
\item \emph{No floor information} (\emph{heuristic}, a shrinkage rule): the index is (estimated scale)$/n$, with the
log-scales shrunk towards the pooled median by the weight $w=s_b^2/(s_b^2+s_n^2)$, $s_b^2$ being their between-input
variance and $s_n^2$ the estimation noise (James and Stein, 1961; Efron and Morris, 1973), so that the rule is uniform
when inputs look alike. For continuous outcomes a repeated best value discounts the index; on an integer grid this is
switched off.
\end{itemize}

\begin{algorithm}[t]
\caption{Guarded count-index rule (a bound or a floor estimate $\hat L_i$; $\gamma=1/2$, cap $3\bud$)}\label{alg:guarded}
\small
\begin{algorithmic}[1]
\State draw $\lceil(1-\gamma)\bud\rceil$ attempts from every input; let $m_i$ be the best value and $n_i$ the count of input $i$
\State estimate $\tail$ from the pooled forced draws, without using $\hat L_i$
\While{attempts remain and some input has $n_i<3\bud$ and gap $b_i=m_i-\hat L_i>0$}
  \State for each such input: $\tau_i\gets$ the $k_i$-th smallest gap above $\hat L_i$ ($k_i\approx0.2\,n_i$, at least $3$)
  \State attempt the input maximising $J_i=\dfrac{k_i/n_i}{\tau_i^{\tail}}\cdot\dfrac{b_i^{\tail+1}}{\tail+1}$; update $m_i,n_i$
\EndWhile
\State hand any remaining attempts round robin to inputs with $n_i<3\bud$ (with a bound: only those with $b_i>0$)
\State \Return $m_1,\dots,m_\Nin$
\end{algorithmic}
\end{algorithm}

The rules were first run in one package that also chose the regime from the probes; an audit shows that on S1 and S2 it
chose the declared rule for every input, and a replay with the regime forced reproduces every number exactly.

\subsection{Predictions and what the data show}
\begin{figure}[t]\centering
\includegraphics[width=0.42\linewidth]{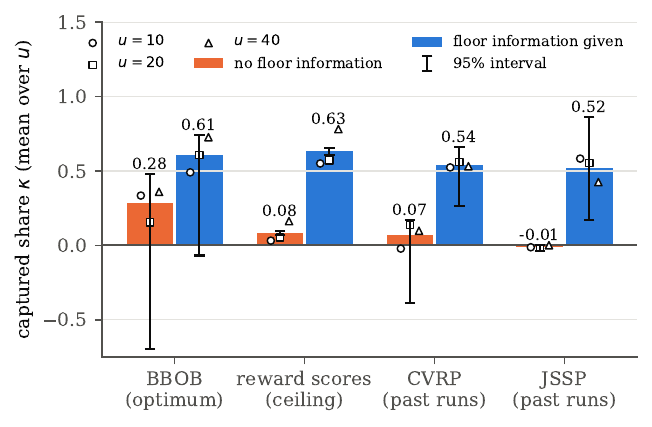}
\caption{What the information does (development split S2). Same rules and inputs; only the floor information differs: the known optimum on BBOB (hidden in the left bar by a random shift), the score ceiling on reward scores (five datasets), the minimum of a record of past runs on CVRP and JSSP (guarded rule). Bars: means over $\bud=10,20,40$; markers: the per-budget values (circle $10$, square $20$, triangle $40$; reward scores: mean over the five datasets). Whiskers: $95\%$ paired bootstrap intervals over inputs ($2000$ resamples, one shared by the budgets and bars). For CVRP and JSSP both bars come from the floor-estimate experiment, evaluated on the held-out half of each pool (cf.\ supplementary Table~\ref{tab:history}), so the CVRP ``no floor'' bar differs from the whole-pool no-floor rule of Table~\ref{tab:graded}. Paired interval of the difference between the bars: BBOB $[-0.14,\,1.03]$, reward scores $[0.52,\,0.58]$, CVRP $[0.28,\,0.80]$, JSSP $[0.18,\,0.90]$.}\label{fig:information}
\end{figure}
Allocation acts only on what further restarts of the same heuristic can still remove, which is at most the optimality
gap and here a few per cent, so a small effect in total cost is the prediction; the shares below are shares of this small gain (summary:
Figure~\ref{fig:information}).

\input{sections/tables_v41}

\paragraph{No floor information: the gain is small (Table~\ref{tab:graded}, CVRP and JSSP).} \emph{Prediction:} at most
the ceiling (Theorem~\ref{fl:thm:ceiling}); since the best floor-free stopping rules we found gained only $4.6$--$6.8$
per cent over uniform in simulation at $\tail=1.5$ (a lower bound on the realisation part, not its value;
Section~\ref{sec:limitations}), little beyond the heterogeneity part, and little when inputs are alike. \emph{Data:} the no-floor rule
is at $0.05$--$0.17$ on CVRP and at uniform on JSSP, where inputs are alike and the shrinkage weight is near zero;
AdaBoN is at $0.01$--$0.10$ on CVRP and at $-0.12$ to $0.06$ on JSSP (on newly generated JSSP instances it was ahead
at all three budgets: $0.08$, $0.09$, $0.02$). Neither obtains much, as predicted. The no-floor rule's intervals
contain $0$ in ten of the twelve cells; the interval lies just above $0$ on CVRP S2 at $\bud=40$ ($[0.01,\,0.29]$) and
just below on JSSP S1 at $\bud=20$ ($[-0.35,\,-0.0003]$), against the prediction, made before the intervals were
computed, that all six JSSP intervals contain $0$ (a failed prediction).

\paragraph{Floors estimated from the run: outside the tolerance.} \emph{Observation:} plug-in rules that estimate the
floor from the run's own probes are worse than uniform on CVRP and JSSP ($\capt$ from $-0.2$ to $-1.0$), also with
sample splitting. The error of these estimates has a robust standard deviation of $0.8$--$1.5$ stopping thresholds,
against about $0.3$ tolerated at $\tail=3$ and $0.6$ at $\tail=1.5$ (Proposition~\ref{fl:prop:imperfect}, second-order
formula of Section~\ref{fl:sec:ceiling}; Table~\ref{tab:rules}), and $17$--$32$ per cent of the inputs have their floor
under-estimated by more than the threshold. A filter that rejects a supplied floor inconsistent with the probes (in
the spirit of Aliakbarpour et al., 2024) also failed on development data: with $5$--$20$ draws it cannot tell a floor
not yet reached from one never reached.

\paragraph{An exact floor: the gain is large (Table~\ref{tab:graded}, BBOB).} \emph{Prediction:} with the floor the
realisation channel opens and the count index estimates the threshold rule of Section~\ref{fl:sec:known}. \emph{Data:}
with the optimum of each function given to every method, the count index captures $0.41$--$0.73$ of the reference's
gain over uniform on the two development splits ($0.62$--$0.79$ on newly generated instances), against $0.19$--$0.30$
($0.32$--$0.39$) for AdaBoN. With $23$ inputs per split the intervals are wide, and on the development splits the evidence for ``large'' rests on
S2 at the two larger budgets: only there does the count index's interval exclude $0$ ($[0.19,\,0.80]$,
$[0.48,\,0.80]$), and the paired interval of its difference from AdaBoN ranges from $[-1.13,\,0.92]$ ($\bud=10$, S1) to
$[0.25,\,0.58]$ ($\bud=40$, S2), the only cell where it excludes $0$. With the optimum hidden (a post hoc check on S2)
the no-floor rule reaches $0.34$, $0.16$, $0.36$ and AdaBoN $-0.14$, $0.07$, $0.04$: about half of the gain is due to
the floor, though the paired interval of the difference, $[-0.14,\,1.03]$ (mean over $\bud$), contains $0$.

\paragraph{The theory's rule itself (pre-registered).} The rule of Lemma~\ref{fl:lem:loss} run literally fits each
input's Weibull shape and scale by maximum likelihood to its own draws and gives the next draw to the largest expected
improvement $\E(b-X)^+$ under the fitted law (the common price that meets the budget). \emph{Prediction:} indistinguishable from the count index. \emph{Data}
(supplementary Table~\ref{tab:rulerun}): on BBOB it captures $0.45$--$0.59$;
the paired interval of its difference from the count index contains $0$ in all six cells, and its point estimate is
above AdaBoN's in all six (intervals containing $0$). On the exact-optimum operations-research data its mean is $0.59$
against $0.70$, behind on GAP and job-shop instances, whose gaps are far from Weibull. On synthetic Weibull data, where
its model is exact, it trails the count index at $\bud=10$ and $20$ ($0.54$, $0.64$ against $0.68$, $0.70$; a failed
prediction) and matches it at $\bud=40$: with $5$--$20$ draws a fitted shape is noisy. Pooling one shape across inputs
is much worse.

\paragraph{A floor estimate: safe either way (supplementary Table~\ref{tab:history}).} \emph{Prediction:} the guarded rule keeps most of the gain of a good estimate and
stays near uniform for a bad one (Proposition~\ref{fl:prop:guarded}). \emph{Data:} with the minimum of a disjoint half
of each pool as a floor estimate, the guarded rule reaches $0.43$--$0.65$ on CVRP and JSSP. If the estimate is far too
low it stays within $0.12$ of uniform while trusting the estimate costs $0.21$--$0.66$; if it is too high it stays
between $-0.02$ and $0.35$. The record of past runs is $100$--$250$ runs per input and its cost is not charged, so this
row is an upper bound on what cheap floor information could deliver.

\paragraph{A bound: large if often attained, small if loose (supplementary Tables~\ref{tab:reward},~\ref{tab:absolute}).} \emph{Observation, not a theorem's prediction} (a bound
that some attempts reach puts the input in the mixed regime): we expected only that the bound acts as an exact floor for
the inputs that reach it and as nothing for the others. \emph{Data:} with the LP
bound on generalised assignment the guarded rule lies between the no-floor rule and the rule given the optimum
(supplementary notes, Section~\ref{app:s3}). On language-model reward scores the score ceiling, as the bound, moves the
guarded index from $-0.09$--$0.29$ (no floor) to $0.04$--$1.00$, ahead of a bound-aware AdaBoN in $28$ of $30$
development cells. On MMLU (70B) the bound is rarely reached and the guarded index is behind round robin with stopping
in all six cells: with a loose bound and an atom, the density-based index lost to the rule for atoms, which no theorem
here predicted either way.

\paragraph{Success/failure: only a difficulty prior adds gain.} \emph{Prediction:} with a verifier and no prior, round
robin with stopping is optimal (Righter and Shanthikumar, 1989); a prior helps in proportion to its rank correlation
with the pass rate. \emph{Data:} with a prior taken from a related model's pass rates, the tempered rule is at least
as good as predictor greedy in $38$ of $41$ non-contaminated cells of S2 ($40$ of $42$ on S1).

\paragraph{Held-out inputs and further data (supplementary notes, Section~\ref{app:s3}).} On the
held-out third the original fourteen checks all held, and five of six checks of the declared rules held (trusting a
good history floor fell behind guarding it in two cells, by at most $0.03$). On the further data three of five
predictions held. Two failed: on TSP, whose optimal tour lengths differ by a factor of about $300$, the no-floor rule
captured $0.35$--$0.72$, which the heterogeneity part of the ceiling allows, so ``little without a floor'' holds only
for inputs of similar scale; and the guarded rule with a history floor lost to the no-floor rule in two of six cells,
one of them MIPLIB, where an objective eight orders of magnitude above the others dominates the share.

\paragraph{What it means in cost: why equal allocation is hard to beat (Table~\ref{tab:cost}; post hoc).} At
$\bud=10$ even the reference, which knows every input's law, lowers cost by less than one per cent on every
operations-research dataset of Table~\ref{tab:cost} except MIPLIB, since the gain of any allocation is bounded by the
optimality gap that equal allocation leaves ($1$--$3$ per cent on GAP and TSP); a rule without floor information is further
limited by the ceiling. With the optimum, the rule on GAP lowers the mean optimality gap
from $1.47\%$ to $1.36\%$ (reference $1.20\%$), a cost reduction of $0.10\%$ $[0.05,\,0.16]$; with the LP bound it
obtains half of that, and without a floor nothing. On TSP 2-opt the point estimate is larger (gap from $3.35\%$ to
$2.54\%$, reference $2.36\%$), and the rule without a floor also closes part of the gap ($3.35\%$ to $3.06\%$), the inputs
differing in scale. The TSP and MIPLIB intervals are wide: on TSP 2-opt the
rule's interval, $[-0.03,\,1.61]$, contains $0$, and one instance (p654) carries most of the effect; without it the
reference's reduction is $0.33\%$ $[0.03,\,0.65]$, whose upper end exceeds the $0.6\%$ we had predicted, before the
intervals were computed, as a bound on it. Definitions and exclusions (BBOB, MIPLIB means): supplementary notes,
Section~\ref{app:s3}.

\begin{table}[t]
\centering\small
\caption{Optimality gaps and cost reductions ($\bud=10$; computed after the results, not predicted). Gap: mean
optimality gap (\%) of uniform allocation (U), the rule (P) and the reference (O), divided by the optimum; for MIPLIB,
the median. Reduction: mean per-input cost reduction against uniform allocation (\%), divided by uniform's cost; the two
differ on inputs where uniform is far from the optimum, and on TSP most of the improvement comes from one such
instance (p654, uniform gap $38\%$; without it the reference's gap difference is $0.37$ points). The gain in total cost, which is dominated by the largest instances, differs again (supplementary notes, Section~\ref{app:s3}). Brackets: 95\% bootstrap interval over inputs ($2000$ resamples); without p654 the TSP 2-opt reductions are $0.15$ $[-0.07,\,0.41]$ (optimum), $-0.06$ $[-0.21,\,0.11]$ (none) and $0.33$ $[0.03,\,0.65]$ (reference).}\label{tab:cost}
\begin{tabular}{llrrrrr}
\toprule
& & \multicolumn{3}{c}{Gap} & \multicolumn{2}{c}{Reduction} \\
\cmidrule(lr){3-5}\cmidrule(lr){6-7}
Data & Floor & U & P & O & rule & reference \\
\midrule
CVRP & none & -- & -- & -- & $0.00$ {\scriptsize[$-0.01$,\,$0.02$]} & $0.13$ {\scriptsize[$0.10$,\,$0.17$]} \\
CVRP & history, guarded & -- & -- & -- & $0.08$ {\scriptsize[$0.05$,\,$0.11$]} & $0.14$ {\scriptsize[$0.11$,\,$0.18$]} \\
Job shop & none & -- & -- & -- & $-0.01$ {\scriptsize[$-0.02$,\,$0.00$]} & $0.50$ {\scriptsize[$0.42$,\,$0.59$]} \\
Job shop & history, guarded & -- & -- & -- & $0.28$ {\scriptsize[$0.22$,\,$0.35$]} & $0.46$ {\scriptsize[$0.38$,\,$0.55$]} \\
TSP 2-opt & exact optimum & $3.35$ & $2.54$ & $2.36$ & $0.59$ {\scriptsize[$-0.03$,\,$1.61$]} & $0.77$ {\scriptsize[$0.11$,\,$1.83$]} \\
TSP 2-opt & none & $3.35$ & $3.06$ & $2.36$ & $0.18$ {\scriptsize[$-0.18$,\,$0.73$]} & $0.77$ {\scriptsize[$0.11$,\,$1.83$]} \\
TSP ILS & exact optimum & $0.92$ & $0.71$ & $0.63$ & $0.18$ {\scriptsize[$-0.03$,\,$0.51$]} & $0.26$ {\scriptsize[$0.04$,\,$0.58$]} \\
TSP ILS & none & $0.92$ & $0.77$ & $0.63$ & $0.12$ {\scriptsize[$-0.06$,\,$0.39$]} & $0.26$ {\scriptsize[$0.04$,\,$0.58$]} \\
GAP & exact optimum & $1.47$ & $1.36$ & $1.20$ & $0.10$ {\scriptsize[$0.05$,\,$0.16$]} & $0.27$ {\scriptsize[$0.21$,\,$0.34$]} \\
GAP & LP bound & $1.47$ & $1.42$ & $1.20$ & $0.05$ {\scriptsize[$0.02$,\,$0.08$]} & $0.27$ {\scriptsize[$0.21$,\,$0.34$]} \\
GAP & none & $1.47$ & $1.47$ & $1.20$ & $-0.01$ {\scriptsize[$-0.02$,\,$0.01$]} & $0.27$ {\scriptsize[$0.21$,\,$0.34$]} \\
MIPLIB & exact optimum & $24.07$ & $24.07$ & $22.28$ & $0.15$ {\scriptsize[$-3.11$,\,$4.28$]} & $2.57$ {\scriptsize[$-0.93$,\,$6.58$]} \\
MIPLIB & none & $24.07$ & $24.07$ & $22.28$ & $-1.47$ {\scriptsize[$-3.69$,\,$0.52$]} & $2.57$ {\scriptsize[$-0.93$,\,$6.58$]} \\
\bottomrule
\end{tabular}
\end{table}

\subsection{A confirmatory test on hard job shops}\label{sec:jsp}
The data above leave small optimality gaps, so we pre-registered a test where the gap is large: six predictions and an
addendum of three, frozen with SHA-256 hashes and UTC time stamps, recorded by the author rather than an external
registry (Section~\ref{sec:limitations}), before any allocation result on these data was computed (supplementary
notes, Section~\ref{app:jsp}). The data are $104$ closed job-shop instances from the literature, disjoint
from the JSSP data above and of heterogeneous scales, each with $100$ restarts of a randomised iterated local search.
Uniform allocation leaves a mean optimality gap of $19.7\%$ at $\bud=10$, and only one of the $104$ pools
reaches the proven optimum. What matters for the theory is the lower end of the attempt law, which for such a heuristic
lies above the optimum, or carries negligible mass near it: in the model of Section~\ref{sec:setting} this lower end
plays the role of the floor, and the optimum is a valid lower bound at or below it, in effect a floor estimate far too
low by an offset that varies across inputs (Proposition~\ref{fl:prop:imperfect}\ref{fl:F:c} and
Remark~\ref{fl:rem:imperfect}: an error that is large in units of the stopping threshold makes a rule that trusts the
floor worse than uniform allocation at large budgets).
This is a reading of the existing model, not a change of the theory; the predictions (Table~\ref{tab:jsp}) follow from it.

\begin{table}[t]
\centering\footnotesize
\caption{Pre-registered predictions on $104$ hard job shops (pooled; $\capt$ at $\bud=10,20,40$) and the addendum on
$93$ of them with CP-SAT pools ($\bud=10$). Full tables: supplementary notes, Section~\ref{app:jsp}.}\label{tab:jsp}
\begin{tabular}{@{}lp{8.9cm}ll@{}}
\toprule
& Prediction & Verdict & Values \\
\midrule
P1 & Optimum as an exact floor: median $\capt\le0.30$ & held & $0.22$, $0.16$, $0.10$ \\
P2 & No floor: $|\capt|\le0.30$ & held & $0.02$, $-0.07$, $-0.08$ \\
P3 & History floor, guarded: $\capt\ge0.35$ at every $\bud$, and above the no-floor rule on the same half pools &\textbf{failed} & $0.48$, $0.27$, $0.35$ \\
P4 & Cost reduction, $\bud=10$: guarded history $\ge0.20\%$ (interval $>0$); reference $0.30$--$1.50\%$ & held & $0.28\%$ $[0.14,\,0.41]$; $0.54\%$ \\
P5 & Floor $1G$ high / $3G$ low: guarded $>$ trusted; trusted $<0$ / guarded $\ge-0.25$ & held & guarded $-0.02$ to $0.10$; trusted $\le-0.12$ \\
P6 & History floor $>$ optimum (count index), every $\bud$; trivial bound, guarded, in $[-0.10,0.30]$ & held & \begin{tabular}[t]{@{}l@{}}history $0.27$--$0.48$ vs.\ optimum $0.10$--$0.22$;\\ bound $0.15$--$0.18$\end{tabular} \\
\midrule
A1 & Optimum as exact floor, CP-SAT minus weak ($20$ runs): $\ge0.20$, interval $>0$ & \textbf{failed} & $-2.91$ $[-5.35,\,-2.11]$ \\
A2 & Optimum as exact floor, CP-SAT pools: $\capt\ge0.45$ & \textbf{failed} & $-2.60$ $[-5.03,\,-1.83]$ \\
A3 & Premise: median attainability ratio $\le1.0$ (CP-SAT) and $\ge2.0$ (weak) & \textbf{failed} & $373$; $3.04$ \\
\bottomrule
\end{tabular}
\end{table}

\paragraph{Reading.} Five of the six main predictions held; P3 and the three predictions of the addendum failed. An
exact but unattainable optimum helps little (P1, P6). The guarded rule with a floor estimate from past runs captures
$0.48$, $0.27$ and $0.35$ of the reference's gain and is above the no-floor rule at every budget, but falls below the
pre-registered $0.35$ at $\bud=20$ (P3, failed). Guarding protects against a wrong floor estimate (P5). In cost the
effects are small, as predicted (P4): at $\bud=10$ the guarded history rule lowers the mean per-input cost against
uniform allocation by $0.28\%$ (reference on the same half pools $0.71\%$; pre-registered reference on whole pools
$0.54\%$) despite a gap of $19.7\%$, consistent with the model, in which allocation acts only on the spread of restarts
above their own lower end. In the addendum, A1, A2 and its premise A3 failed: with the optimum declared an exact floor,
the count index did worse than uniform allocation on the CP-SAT pools ($\capt=-2.60$; mean per-input cost $+0.09\%$).
Post hoc: the $10$-second CP-SAT runs barely vary across seeds (median attainability ratio $373$ against $3.0$), so the
reference's gain is tiny ($0.04\%$) and the intended condition, a strong solver near the optimum, was not produced; as
fixed in advance, this explanation does not rescue A1 or A2.

%% file: sections/tables_v41.tex
\begin{table}[t]\centering\small
\resizebox{\linewidth}{!}{\begin{tabular}{@{}llrcrcrrr@{}}\toprule
dataset (split) & $u$ & rule from theory & 95\% interval & AdaBoN & rule $-$ AdaBoN, 95\% interval & succ.\ halving & probe rule & RR-stop \\
\midrule
BBOB, optimum given (S1) & 10 & 0.57 & [-0.76,\,0.86] & 0.22 & [-1.13,\,0.92] & 0.00 & -0.22 & 0.00 \\
 & 20 & 0.44 & [-0.67,\,0.73] & 0.30 & [-0.93,\,0.44] & -0.79 & -0.36 & 0.02 \\
 & 40 & 0.41 & [-0.79,\,0.71] & 0.29 & [-1.01,\,0.45] & -0.69 & -0.26 & 0.05 \\
BBOB, optimum given (S2) & 10 & 0.49 & [-0.99,\,0.74] & 0.19 & [-1.37,\,0.69] & 0.00 & -0.95 & 0.00 \\
 & 20 & 0.61 & [0.19,\,0.80] & 0.25 & [-0.03,\,0.50] & -0.83 & -0.48 & 0.00 \\
 & 40 & 0.73 & [0.48,\,0.80] & 0.25 & [0.25,\,0.58] & -0.60 & -0.23 & 0.01 \\
\addlinespace
CVRP, no floor (S1) & 10 & 0.16 & [-0.22,\,0.42] & 0.04 & [-0.17,\,0.43] & 0.00 & -0.13 & -- \\
 & 20 & 0.05 & [-0.27,\,0.21] & 0.01 & [-0.25,\,0.26] & 0.00 & 0.00 & -- \\
 & 40 & 0.08 & [-0.25,\,0.20] & 0.10 & [-0.26,\,0.11] & -0.62 & 0.01 & -- \\
CVRP, no floor (S2) & 10 & 0.08 & [-0.31,\,0.22] & 0.03 & [-0.17,\,0.33] & 0.00 & -0.13 & -- \\
 & 20 & 0.17 & [-0.03,\,0.26] & 0.09 & [-0.08,\,0.23] & 0.00 & 0.04 & -- \\
 & 40 & 0.16 & [0.01,\,0.29] & 0.09 & [-0.10,\,0.25] & -0.45 & 0.06 & -- \\
\addlinespace
JSSP, no floor (S1) & 10 & -0.02 & [-0.08,\,0.02] & -0.10 & [-0.04,\,0.41] & 0.00 & -0.37 & -- \\
 & 20 & -0.06 & [-0.35,\,-0.0003] & 0.01 & [-0.30,\,0.62] & 0.00 & -0.46 & -- \\
 & 40 & -0.03 & [-0.12,\,0.02] & 0.06 & [-0.25,\,0.39] & -1.14 & -0.20 & -- \\
JSSP, no floor (S2) & 10 & -0.00 & [-0.01,\,0.01] & -0.12 & [-0.06,\,1.11] & 0.00 & -0.52 & -- \\
 & 20 & -0.01 & [-0.06,\,0.00] & 0.01 & [-0.17,\,0.47] & 0.00 & -0.27 & -- \\
 & 40 & -0.01 & [-0.04,\,0.01] & 0.06 & [-0.18,\,0.07] & -0.93 & -0.16 & -- \\
\addlinespace
\bottomrule\end{tabular}}
\caption{Captured share $\capt$ on black-box optimisation (known optimum given to every method) and on routing and scheduling without floor information (development splits). Intervals: paired bootstrap over inputs ($2000$ resamples; $23$ inputs per BBOB split, $40$ CVRP, $50$ JSSP). Rule from theory: the count index with the optimum (BBOB), the no-floor rule (CVRP, JSSP).}\label{tab:graded}
\end{table}

%% file: sections/sec_related.tex
\section{Related work}\label{sec:related}

\paragraph{Budget allocation and restarts.}
Optimal computing budget allocation (Chen et al., 2000), the knowledge gradient (Frazier, Powell and Dayanik, 2008;
Chick and Frazier, 2012), successive halving (Karnin, Koren and Somekh, 2013; Jamieson and Talwalkar, 2016) and
budgeted best-arm identification (Li and Cheung, 2024) select one winner; here every input keeps its best attempt. Our
greedy reference is an expected-improvement rule (Jones, Schonlau and Welch, 1998). Restarts (Luby et al., 1993),
portfolios (Gomes and Selman, 2001; Shylo, Prokopyev and Rajgopal, 2011; Mostovyi, Prokopyev and Shylo, 2013),
restart schedules (Streeter, Golovin and Smith, 2007) and capped algorithm configuration (Kleinberg, Leyton-Brown and
Lucier, 2017) target the running time of one instance or configuration. Seed variability (Lodi and Tramontani, 2013)
makes multi-seed runs best-of-$k$ attempts; Adegbindin, Dietrich and Pender (2026) decide per instance whether to race
seeds, without reallocating across instances. Offline data of unknown bias help a bandit only under a bound on the bias
(Cheung and Lyu, 2024), as a floor estimate pays only when its error is small (Proposition~\ref{fl:prop:imperfect}).

\paragraph{Search, stopping and invariance.}
Beyond search with known detection probabilities (Koopman, 1957; Stone, 1975), with unknown exchangeable success
probabilities least-attained-service scheduling is optimal (Righter and Shanthikumar, 1989; Meir et al., 2026, for
language models). Adaptive greedy assumes known distributions (Golovin and Krause, 2011) or learns them across episodes
(Gabillon et al., 2013); our index is estimated within one run. With a price per inspection the optimal rule is a
reservation value (McCall, 1970; Weitzman, 1979; learned by Guo et al., 2021, and Gergatsouli and Tzamos, 2022; for
language models, Kalayci et al., 2025, and Belloni, Chen and Wei, 2026); our known-floor benchmark is this computation
with a shared budget and an unknown location. For one input at a fixed price the ceiling follows Kiefer's (1957)
sequential Hunt--Stein argument (Berger, 1985, Chapter~6); the additions are listed in the introduction.

\paragraph{Extremes, end points and best choice.}
Extreme and max-$K$ bandits maximise one maximum over arms (Cicirello and Smith, 2005; Streeter and Smith, 2006;
Carpentier and Valko, 2014; Nishihara et al., 2016; Achab et al., 2017; Baudry et al., 2022; Balef et al., 2025).
End-point estimation for a density $x^{\tail-1}$ (rate $n^{-1/\tail}$ for $\tail<2$, regular for $\tail>2$) involves
no allocation (Woodroofe, 1972, 1974; Akahira, 1975; Ibragimov and Has'minskii, 1981; Hall, 1982; Smith, 1985; Park,
Shin and Park, 2026). A strict loss from an unknown location was known only for uniform outcomes in best-choice
problems without recall (Petruccelli, 1978, 1980; Samuels, 1981; Gnedin, 2004; Stewart, 1978; Engen and Seim, 1987);
Petruccelli (1985) gives a maximin rule for normal observations with unknown mean and variance, for one sequence
without recall or floor. Goldenshluger and Zeevi (2022) classify stopping with an unknown distribution by extreme-value
domain, with a regret relative to the maximum that vanishes for every power-law end point; Russo, Zeevi and Zhang
(2021) stop a discounted location-family sequence without recall, shared budget or end point. We add the exact loss for
exponential outcomes and the ratio $4/3$ for uniform outcomes, with recall and a shared budget; learning the floor
during the run is left to a companion paper (\CompanionCite).

\paragraph{Known or estimated optima.}
A known best-arm value changes bandits (Bubeck, Perchet and Rigollet, 2013; David and Shimkin, 2015); a predicted best
value gives consistency--robustness guarantees for online search and knapsack (Sun et al., 2021; Lee et al., 2024;
Benomar et al., 2025; Daneshvaramoli et al., 2025), a form our guarded rule shares with Antoniadis et al.\ (2020). Minimum estimation from random search (de Haan, 1981; Zhigljavsky, 1990;
Zhigljavsky and \v{Z}ilinskas, 2008; Zhigljavsky and Hamilton, 2010) uses a known tail index, which also governs
optimal stopping for i.i.d.\ draws (Kennedy and Kertz, 1991). In operations research the optimum of an instance has long been estimated from
independent heuristic runs (Dannenbring, 1977; Golden and Alt, 1979; Derigs, 1985; Giddings, Rardin and Uzsoy, 2014),
and multistart methods stop by Bayesian rules (Boender and Rinnooy Kan, 1987); we ask what such an estimate is worth
when a budget is split across instances.

\paragraph{Best-of-$N$ sampling.}
Language-model samples (Brown et al., 2024; Snell et al., 2024) are allocated by predicted marginal reward (Damani et
al., 2025), Gaussian-type reward tails across the prefixes of one prompt (Li, Qian and Mou, 2026), success/failure
sample complexity (Zuo and Zhu, 2026), a two-stage density estimate (AdaBoN; Raman, Asi and Kale, 2025) or priors
(Bae, 2026a); tail shape governs best-of-$N$ for one input (Yano, Ishibashi and Oyamada, 2026). Raman, Asi and Kale
(2025) remark that, without knowledge of the reward distributions, uniform allocation is the minimax optimal
non-adaptive allocation; Theorem~\ref{fl:thm:ceiling} is an adaptive counterpart when the laws are known up to location
(its minimax value over all adaptive policies is approached, to within any $\varepsilon$, by a static split with per-input stopping, and for exponential
outcomes of equal scale by equal allocation; Corollary~\ref{fl:prop:exp}). We found no best-of-$N$ method that uses a
known reward ceiling; the nearest are fixed success thresholds (Zuo and Zhu, 2026) and a known optimum in Bayesian
optimisation (Nguyen, Deisenroth and Osborne, 2021). Under independent attempts a gain over uniform allocation comes from (H) heterogeneity of the inputs' laws (captured
by a static split), (R) stopping within an input (bounded by the realisation part), (F) floor information (a verified
success, which is an atom at the floor, or a predictor trained on other inputs), or (E) a different objective or
baseline. In our reading (not the cited authors' claim), Damani et al.\ (2025; verified success, trained predictor) and
Zuo and Zhu (2026; fixed success threshold) gain from F; Meir et al.\ (2026) from F and E (coverage, against solving
each question to completion); Raman, Asi and Kale (2025) from H, on reward scores without an end point, outside our
assumptions; Li, Qian and Mou (2026) from E (prefixes of one prompt, without an end point, outside our assumptions; their across-prompt part is not classified);
Adegbindin, Dietrich and Pender (2026) from E (proving optimality; gain not significant by their test). None
contradicts Theorem~\ref{fl:thm:ceiling}.

%% file: sections/sec_limits.tex
\section{Practical rules, limitations and open problems}\label{sec:limits}

\subsection{Practical rules}
Measure first what further restarts can still remove (at most the remaining optimality gap, often much less;
Section~\ref{sec:jsp}), since allocation acts only on that; equal allocation loses little only
for inputs of similar scale. Then ask what floor or bound is known for free (an optimum, a relaxation bound, a score
range, a feasibility target), give it to the allocator declared as what it is, and do not let a rule guess the
information or the regime from the probes. Table~\ref{tab:rules} gives the rule (theory: Sections~\ref{sec:results}
and~\ref{sec:floor}).

\begin{table}[ht]
\centering\small
\newcolumntype{Q}[1]{>{\raggedright\arraybackslash}p{#1}}
\begin{tabular}{@{}Q{2.2cm}Q{3.2cm}Q{3.2cm}Q{6.9cm}@{}}
\toprule
Outcomes & Information & Rule & Expect, and cautions \\
\midrule
success/failure, verifier & none & round robin with stopping & optimal (Righter and Shanthikumar, 1989) \\\addlinespace[3pt]
success/failure, verifier & difficulty prior & tempered Thompson sampling & use the prior only if its rank correlation with the
pass rate is clearly above $0.3$--$0.4$ (Bae, 2026a) \\\addlinespace[3pt]
density & exact optimum, or a bound often attained & count index & large gains when values near the floor are common
(small $\tail$); if $\tail$ is uncertain err towards the smaller value (Corollary~\ref{af:cor:misspec}); a bound rarely
attained helps little and, treated as exact, can hurt \\\addlinespace[3pt]
density & estimate of unknown quality (record of past runs, loose bound) & guarded rule, $\gamma=1/2$, cap $3\bud$ &
never worse than uniform with half the budget; trust the estimate fully only if its input-to-input error is below
about $0.3\,\tstar$ at $\tail=3$, more for smaller $\tail$ (Proposition~\ref{fl:prop:imperfect}); constants fixed before
any test \\\addlinespace[3pt]
density & none & static split, shrunk to uniform when inputs look alike & at most the ceiling of
Theorem~\ref{fl:thm:ceiling}; do not estimate the floor from the run \\
\bottomrule
\end{tabular}
\caption{Which rule to use. ``Cap $3\bud$'': no input receives more than three times the average budget. A common bias
of the floor estimates does not matter once the threshold is recalibrated.}\label{tab:rules}
\end{table}

\subsection{Limitations}\label{sec:limitations}
\begin{itemize}[leftmargin=*]
\item \emph{Assumptions and asymptotics.} Every result assumes independent attempts from a fixed law per input: this
fits language-model sampling, independent restarts, seed racing and plans computed from scratch, not warm-started or
incremental computation (much of production scheduling). The ceiling (Theorem~\ref{fl:thm:ceiling}) holds under an
expected budget for every number of inputs, under a realised one only as $N\to\infty$ (Corollary~\ref{af:cor:realised});
its bound does not need the laws, its attainment does. It is a worst case over floor vectors; floors known to cluster
can be pooled to beat it (Section~\ref{fl:sec:ceiling}); Proposition~\ref{fl:prop:imperfect} gives the cost of
plugging in the cluster centre as a floor estimate, not the optimal policy under that prior. Proposition~\ref{fl:prop:known} and the limits in
Propositions~\ref{fl:prop:imperfect}\ref{fl:F:c} and~\ref{fl:prop:guarded}\ref{fl:G:con} are asymptotic in the budget;
Proposition~\ref{fl:prop:imperfect} assumes an exact power law near the floor and a known common shape and scale; the
exponential closed form is exact only at integer budgets (for heterogeneous scales, only when the static optimum is
integer; Corollary~\ref{fl:prop:exp}). The count index has no proved guarantee.
\item \emph{A known shape.} The atom regime assumes none. In the density regime $\tail$ describes a task and its score,
so it can be fixed from development data, or estimated with a known floor from two held-out probes per input
(Proposition~\ref{af:prop:pooled}). An underestimated exponent keeps a guaranteed share of the static gain
(Corollary~\ref{af:cor:misspec}); an overestimated one has no distribution-free guarantee, nor do the stopping rules of
the realisation channel, although in simulation the adaptive known-floor greedy rule with probe-estimated scales keeps
$87$--$93$ per cent of its gain for $\beta'\in[0.75,3]$ at $\beta=1.5$ (Appendix~\ref{af:sec:ceil-channels}). A shape known only near the floor is not treated.
\item \emph{The realisation channel for $\tail\ne1$.} Its size is open: at most the known-floor gain ($33.5$ per cent
in the limit at $\tail=1.5$), and for identical inputs with a known common scale the best floor-free stopping rules we
found gain $4.6$--$6.8$ per cent over uniform at $u=20$--$500$ in simulation (supplementary notes,
Table~\ref{af:tab:numerics}; Monte Carlo lower bounds for the rules tried, not its value). Learning the floor during the
run is left to the companion paper (\CompanionCite).
\item \emph{Declared regime; mixed and lattice laws.} The rules are told the regime and the floor information. On a
HumanEval+ pool with partial test scores (development split) an automatic test classified the scores as mixed and used
the density index, although $88$ per cent of inputs reached the full score on some attempt; the index lost to round
robin with stopping, which the theory prescribes for that atom, as a density rule also did on the MMLU 70B reward
scores. For mixed and lattice laws only the ceiling and the guarded rule's safety, which need only a finite mean, are
proved; an atom at the floor is revealed by repeated values (Remark~\ref{af:rem:zeroprice}).
\item \emph{Evidence.} Offline replay; one optimiser, routing solver and reward-model family, and two job-shop local searches
(plus stored CP-SAT runs in an addendum); $23$--$50$
inputs per split for several datasets; baselines re-implemented at budgets below those of their papers; only the S3 and
hard job-shop predictions carry a time stamp (a commit time in a private repository, available to the editor on request,
or a recorded hash with its UTC time), not an external one; no live generation experiment. Failed development-split predictions are reported in
Section~\ref{sec:experiments}; an earlier version that chose the regime itself failed some held-out predictions and
was dropped; on S3 and the further data, opened after the predictions were time-stamped, three of twenty-five
predictions failed (supplementary notes, Section~\ref{app:s3}), and on the hard job shops four of nine
(Section~\ref{sec:jsp}).
\end{itemize}

\subsection{Open problems}
(i) The optimal rule for mixed and lattice scores; testing whether a supplied floor estimate is usable; an imperfect
verifier. (ii) An unknown $\tail$ with the form of the law known; unknown scales and shapes together; attaining the
ceiling when the shape or $\tail$ is unknown. (iii) The size of the realisation part for $\tail\ne1$; a closed form or
certified numerical method for $\varphi$ beyond the exponential and uniform cases. (iv) The minimax value for floors
spread neither widely nor narrowly, between the ceiling and the plug-in cost of Proposition~\ref{fl:prop:imperfect}.
(v) A model of warm-started or bound-sharing attempts.

%% file: sections/sec_datacode.tex
\section{Data and code accessibility}\label{sec:datacode}
The stored attempts of Section~\ref{sec:experiments} (routing, job-shop, BBOB/CMA-ES, TSP, GAP, MIPLIB and
language-model pools), the code of every rule and baseline, and the scripts behind every table and synthetic check are
\ifdefined\ARXIV available from the author on request and will be made public on publication;\else
available to the editor and referees on request during review and will be released as a replication package on
publication;\fi\ the supplementary notes (Section~\ref{supp:experiments}) map
files to tables, and public language-model pools are cited at their sources. \ifdefined\ARXIV
\paragraph{Use of generative AI.}
Generative AI tools were used throughout the preparation of this paper: Anthropic's Claude (Opus-class models,
including Claude Opus 5.5) for drafting and checking the text, the code and the proofs, and Google Gemini for
first-pass proofreading. The mathematical development was steered by fixed rules. Each proof was first written as a
separate note and then checked by at least two independent review passes, each run in a fresh session that recomputed
the key constants; errors found were corrected and the corrected note was checked again. Predictions for numerical
experiments were written down before the computations were run (the job-shop test of Section~\ref{sec:experiments} was
pre-registered), and failed predictions are reported as failed. The author takes full responsibility for all content.
\else
Generative AI tools were used in
drafting and checking the text, the code and the proofs; the author takes full responsibility for all content.\fi

%% file: appendix/s_app_ceiling.tex
\section{The no-information ceiling}\label{af:sec:ceiling}

This section proves Theorem~\ref{fl:thm:ceiling} and parts (i)--(ii) of Corollary~\ref{fl:cor:channels}; the chord
frontier for exponential outcomes (Proposition~\ref{af:prop:chord}), part (iii) of Corollary~\ref{fl:cor:channels}
and Corollary~\ref{fl:prop:exp} are proved in Section~\ref{app:chord} of the e-companion, and the uniform case in
Section~\ref{app:unif}. Notation is that of
Section~\ref{fl:sec:ceiling}. The proof uses only $W_{i,j}\ge0$ and $\mu_i<\infty$: no density, no tail exponent and
no second moment.

\subsection{Setting, budgets and per-input objects}\label{af:sec:ceil-setting}

\paragraph{Model and policies.}
The model is that of Section~\ref{fl:sec:ceiling}; the gap of input $i$ after $n$ draws is
$g_{i,n}=\min_{j\le n}W_{i,j}$. A \emph{floor-free} policy chooses, before each draw, an input or stops, measurably in
an independent randomisation $\Xi$ and in the values observed so far; it may know $(F_i)$ and any prior on $L$, but never
observes $L$. As in Section~\ref{fl:sec:model}, $T_i\ge1$ and $\sum_iT_i<\infty$ almost surely, and
$C(\pi;L)=\frac1N\sum_i\E_L\,g_{i,T_i}$.

\paragraph{Budgets.}
\emph{(B-ex)}: \eqref{fl:eq:budget} holds for every $L\in\R^N$. \emph{(B-ex-$Q$)}: $\frac1N\sum_i\E_Q\,T_i\le u$,
where $\E_Q$ also averages over floors $L\sim Q$. \emph{(B-as)}: $\sum_iT_i\le uN$ on every path. Clearly (B-as) $\Rightarrow$ (B-ex) $\Rightarrow$ (B-ex-$Q$) for every prior $Q$. Let $\Pi_R$ be the uniform law on
$[-R,R]$ and $Q_R=\Pi_R^{\otimes N}$ (floors i.i.d.\ uniform). The lower bounds below use only (B-ex-$Q_R$).

\paragraph{Uniform allocation.}
For integer $u$ let $V_i(k)=\E\min_{j\le k}W_{i,j}$ and $C_{\mathrm{unif}}(u)=\frac1N\sum_iV_i(u)$, the cost of
$T_i\equiv u$, which does not depend on $L$. It is positive unless every $F_i$ is the point mass at $0$.

\paragraph{Equivariant stopping.}
Fix one input with law $F_i$ and write $Y_j=L+W_j$. Let $Z_j=Y_j-Y_1=W_j-W_1$ ($j\ge2$), the maximal invariant of the
translation group acting on the data; its law does not depend on $L$. A randomised stopping time $\sigma\ge1$ is
\emph{equivariant} if $\{\sigma\le n\}\in\sigma(U,Z_2,\dots,Z_n)$ for every $n$, with $U$ an independent
randomisation (for $n=1$ the $\sigma$-field is $\sigma(U)$). Then $\sigma$ and $\min_{j\le\sigma}W_j$ are functions
of $(W,U)$ only, so their joint law is the same for every $L$. For a price $\lambda>0$ let
\[
  \ell_\lambda(\sigma)=\min_{j\le\sigma}W_j+\lambda\,\sigma\qquad(=+\infty\ \text{on}\ \{\sigma=\infty\}),
  \qquad
  v_i(\lambda)=\inf_{\sigma\ \text{equivariant}}\E\,\ell_\lambda(\sigma),
\]
the per-input equivariant value at price $\lambda$. The frontier $\varphi_i$ and its budgeted sum $\Phi$ are those of
Section~\ref{fl:sec:ceiling}. We write
\[
  f(u_1,\dots,u_N)=\frac1N\sum_i\varphi_i(u_i),\qquad
  K_u=\Bigl\{(u_i)\in[1,\infty)^N:\ \frac1N\sum_iu_i\le u\Bigr\},
\]
so that $\Phi(u)=\inf_{K_u}f$.

\begin{lemma}[Elementary facts]\label{af:lem:facts}
For every $i$:
\begin{enumerate}[label=\textup{(F\arabic*)},ref=\textup{(F\arabic*)}]
\item\label{af:F1} $\varphi_i$ is convex and nonincreasing on $[1,\infty)$, $\varphi_i(1)=\mu_i$ and $0\le\varphi_i\le\mu_i$.
\item\label{af:F2} $v_i(\lambda)=\inf_{v\ge1}\{\varphi_i(v)+\lambda v\}$ for every $\lambda>0$; in particular
      $0\le v_i(\lambda)\le\mu_i+\lambda$.
\item\label{af:F3} If $F_i=\mathrm{law}(a_iW)$ with $a_i>0$, then $\varphi_i(v)=a_i\varphi(v)$, where $\varphi$ is
      the frontier of $\mathrm{law}(W)$.
\item\label{af:F4} $\mu_i(1-\delta)\le\varphi_i(1+\delta)\le\mu_i$ for $\delta\in[0,1]$, so $\varphi_i$ is continuous on
      $[1,\infty)$. Consequently $f$ is continuous on the compact set $K_u$, and a minimiser $u^{\mathrm{opt}}$ of
      $\Phi(u)$ exists.
\end{enumerate}
\end{lemma}

\begin{proof}
\ref{af:F1} Let $\sigma,\sigma'$ be equivariant and $t\in[0,1]$. Use an independent coin with success probability $t$
(part of $U$) to run $\sigma$ or $\sigma'$. The mixture is equivariant, and its expected count and expected gap are
the $t$-mixtures of those of $\sigma$ and $\sigma'$. Taking infima gives convexity. The feasible set grows with $v$,
so $\varphi_i$ is nonincreasing. If $\E\,\sigma\le1$ then $\sigma=1$ almost surely, so $\varphi_i(1)=\mu_i$; and
$0\le\varphi_i\le\varphi_i(1)$.

\ref{af:F2} If $\E\,\sigma\le v$, then $\E\,\ell_\lambda(\sigma)\le\E\min_{j\le\sigma}W_j+\lambda v$; taking infima,
$v_i(\lambda)\le\varphi_i(v)+\lambda v$. Conversely, if $\E\,\sigma=\infty$ then $\E\,\ell_\lambda(\sigma)=\infty$;
otherwise $v=\E\,\sigma\ge1$ is admissible and $\E\,\ell_\lambda(\sigma)\ge\varphi_i(v)+\lambda v$. The bounds on
$v_i$ follow from $\varphi_i\ge0$ and from $v=1$.

\ref{af:F3} The differences of $a_iW$ are $a_i$ times those of $W$. Composing a rule with division of the differences
by $a_i$ maps equivariant rules for one law bijectively onto equivariant rules for the other, with the same law of
$\sigma$ and the gap multiplied by $a_i$.

\ref{af:F4} The upper bound is \ref{af:F1}. If $\E\,\sigma\le1+\delta$, then $\P(\sigma\ge2)\le\E\,\sigma-1\le\delta$,
since $\sigma$ is an integer $\ge1$. The event $\{\sigma=1\}=\{\sigma\le1\}$ lies in $\sigma(U)$ and is therefore
independent of $W_1$. Hence
\[
  \E\min_{j\le\sigma}W_j\;\ge\;\E\bigl[W_1;\ \sigma=1\bigr]\;=\;\mu_i\,\P(\sigma=1)\;\ge\;\mu_i(1-\delta).
\]
So $\varphi_i$ is right-continuous at $1$; on $(1,\infty)$ it is continuous because it is convex and finite. On
$K_u$ every coordinate satisfies $1\le u_i\le Nu-(N-1)$, so $K_u$ is compact, and $f$ attains its infimum.
\end{proof}

\begin{theorem}[Full form of Theorem~\ref{fl:thm:ceiling}]\label{af:thm:ceilfull}
Assume $W_{i,j}\ge0$ and $\mu_i<\infty$ for every $i$, and let $u>1$ be real.
\begin{enumerate}[label=\textup{(\alph*)},ref=\textup{(\alph*)}]
\item\label{af:ceil:a} \emph{Diffuse-prior lower bound.} For every $\lambda>0$ there is $\eps_R(\lambda)\to0$ as
      $R\to\infty$, depending on $\lambda$ and $(F_i)$ but not on the policy, such that every floor-free policy with
      \textup{(B-ex-$Q_R$)} satisfies
      \[
        \E_{Q_R}C(\pi;L)\;\ge\;\frac1N\sum_iv_i(\lambda)-\lambda u-\eps_R(\lambda).
      \]
\item\label{af:ceil:b} \emph{Duality.} $\sup_{\lambda>0}\bigl\{\frac1N\sum_iv_i(\lambda)-\lambda u\bigr\}=\Phi(u)$.
\item\label{af:ceil:c} \emph{Attainment.} For every $\eps>0$ there are deterministic $u_i\ge1$ depending only on
      $(F_i)$, with $\frac1N\sum_iu_i\le u$, and on each input an equivariant rule using only that input's draws with
      $\E\,T_i\le u_i$, such that the resulting policy satisfies \textup{(B-ex)} and has $C(\pi;L)\le\Phi(u)+\eps$ for
      every $L$.
\item\label{af:ceil:d} \emph{Minimax and Bayes values.} $\inf_\pi\sup_LC(\pi;L)=\Phi(u)$ over floor-free policies with
      \textup{(B-ex)}; $\inf_\pi\sup_LC(\pi;L)\ge\Phi(u)$ over floor-free policies with \textup{(B-as)}; and
      $\lim_{R\to\infty}\inf_\pi\E_{Q_R}C(\pi;L)=\Phi(u)$, the infimum being over floor-free policies with
      \textup{(B-ex-$Q_R$)}, or with \textup{(B-ex)}.
\item\label{af:ceil:e} \emph{Gain form.} For integer $u$ with $C_{\mathrm{unif}}(u)>0$, the largest minimax gain over
      uniform allocation of floor-free policies with \textup{(B-ex)} is
      $G^*=1-\Phi(u)/C_{\mathrm{unif}}(u)$, and the largest Bayes gain under $Q_R$ of floor-free policies with
      \textup{(B-ex-$Q_R$)} tends to the same value as $R\to\infty$. For policies with \textup{(B-as)} the largest
      minimax gain is at most $1-\Phi(u)/C_{\mathrm{unif}}(u)$; equality holds asymptotically as $N\to\infty$
      (Corollary~\ref{af:cor:realised}, when $C_{\mathrm{unif}}(u)$ stays bounded away from $0$), while at finite $N$
      it remains open, except for exponential outcomes with $Nu$ an integer, where a deterministic split attains
      $\Phi(u)$.
\end{enumerate}
\end{theorem}

Part~(i) of Theorem~\ref{fl:thm:ceiling} is~\ref{af:ceil:a} and~\ref{af:ceil:d}, part~(ii) is~\ref{af:ceil:c}, and
$\VU(u)=\Phi(u)$ and the formula for $G^*$ are~\ref{af:ceil:d} and~\ref{af:ceil:e}.

\subsection{Steps 1 and 2: decoupling, and why other inputs do not help}\label{af:sec:ceil-step12}

\paragraph{Step 1 (decoupling).}
The proof of Lemma~\ref{fl:lem:decoupling} uses the budget only through $\frac1N\sum_i\E\,T_i\le u$. Applied with
$\E_{Q_R}$ in place of $\E$, it gives for every $\lambda\ge0$ and every policy with (B-ex-$Q_R$)
\begin{equation}\label{af:eq:ceil-decouple}
  \E_{Q_R}C(\pi;L)\;\ge\;\frac1N\sum_i\E_{Q_R}\bigl[g_{i,T_i}+\lambda T_i\bigr]-\lambda u .
\end{equation}
Under (B-ex-$Q_R$) every $\E_{Q_R}T_i$ is finite, so no difference $\infty-\infty$ occurs. Nothing about the laws $F_i$
is used. The price $\lambda$ is a free parameter, the same for every input and every policy; it is optimised in Steps~4 and~5
(Lemma~\ref{af:lem:duality} and the proof of part~\ref{af:ceil:d}).

\paragraph{Step 2 (product prior).}
Fix $i$ and let
\[
  \mathcal E^i=\sigma\bigl(\Xi,\ L_k\ \text{and the whole tape}\ (W_{k,j})_{j\ge1}\ \text{for all}\ k\ne i\bigr).
\]
Under $Q_R$, $\mathcal E^i$ is independent of $(L_i,(W_{i,j})_{j\ge1})$: the prior is a product, the tapes are
independent (their laws may differ), and $\Xi$ is independent of everything else.

\begin{lemma}[Other inputs carry no information on $L_i$]\label{af:lem:product}
For every floor-free policy and every $n\ge0$, $\{T_i\le n\}\in\sigma(Y_{i,1},\dots,Y_{i,n})\vee\mathcal E^i$.
Consequently, for every $\lambda>0$ and every floor-free policy,
\[
  \E_{Q_R}\bigl[g_{i,T_i}+\lambda T_i\bigr]\;\ge\;b_i(\lambda;R)\;:=\;\inf_\tau\ \frac1{2R}\int_{-R}^{R}\E_L\bigl[g_\tau+\lambda\tau\bigr]\,dL ,
\]
where the infimum is over stopping times $\tau\ge1$ of the raw filtration $\sigma(Y_1,\dots,Y_n)$ of a single input
with law $F_i$, and $g_\tau=\min_{j\le\tau}W_j$ (the integrand is $+\infty$ on $\{\tau=\infty\}$).
\end{lemma}

\begin{proof}
Write $\mathcal G_n=\sigma(Y_{i,1},\dots,Y_{i,n})\vee\mathcal E^i$. Index the policy's draws by $t=1,2,\dots$. For
$t\ge1$ let $A_{t,n}$ be the event that at most $n$ of the draws $1,\dots,t-1$ are on input $i$, and $D_{t,n}$ the event
that the $t$-th draw is made and is the $(n+1)$-th draw on input $i$. Then
\[
  \{T_i>n\}\;=\;\bigcup_{t\ge1}D_{t,n},
\]
a countable union. We show by induction over $t$ that $A_{t,n}\in\mathcal G_n$ and that, on $A_{t,n}$, the decisions
$1,\dots,t$ are $\mathcal G_n$-measurable. For $t=1$, $A_{1,n}$ is the whole space and the first decision is a function
of $\Xi$. Suppose the claim holds for $t$. On $A_{t,n}$ the decision at time $t$ is a measurable function of $\Xi$ and of
the values drawn at times $1,\dots,t-1$. These are values $Y_{i,j}$ with $j\le n$, and values $L_k+W_{k,j}$ of other
inputs at indices $j$ that are themselves functions of the earlier decisions. Hence the decision at time $t$ is
$\mathcal G_n$-measurable on $A_{t,n}$, so $D_{t,n}\in\mathcal G_n$, and $A_{t+1,n}=A_{t,n}\setminus D_{t,n}$ is in
$\mathcal G_n$; on $A_{t+1,n}$ the decisions $1,\dots,t+1$ are $\mathcal G_n$-measurable by the same argument applied
at time $t+1$. Hence $\{T_i>n\}\in\mathcal G_n$.

(The allocation to other inputs may depend on input $i$'s past draws; this is harmless, since we condition on the
other inputs' whole tapes, not on which of their draws were made.)

By the first part, for every $n$ there is a measurable set $\Gamma_n$ with
$\{T_i\le n\}=\{(Y_{i,1},\dots,Y_{i,n},e)\in\Gamma_n\}$, $e$ the value of the $\mathcal E^i$-measurable data. So for
every fixed $e$ the section $T_i(\cdot,e)$ is a (non-randomised, since $\Xi$ is part of $e$) stopping time of input
$i$'s raw filtration. By independence, the conditional law of $(L_i,(W_{i,j})_j)$ given $\mathcal E^i=e$ is
$\Pi_R\otimes F_i^{\otimes\infty}$. By Fubini's theorem on the product space,
\[
  \E_{Q_R}\bigl[g_{i,T_i}+\lambda T_i\bigr]
  =\int\frac1{2R}\int_{-R}^{R}\E_L\bigl[g_{T_i(\cdot,e)}+\lambda T_i(\cdot,e)\bigr]\,dL\ \,\mathrm d\P_{\mathcal E^i}(e)
  \;\ge\;b_i(\lambda;R).
\]
\end{proof}

\subsection{Step 3: the diffuse-prior bound for one input}\label{af:sec:ceil-step3}

Fix $i$, write $W\sim F_i$ and $\mu_W=\mu_i$, fix a price $\lambda>0$ and write $\ell=\ell_\lambda$. For $M>0$ put
$p_M=\P(W>M)$ and $A_M=\E[W;W>M]$; both tend to $0$ as $M\to\infty$ because $\mu_W<\infty$. Let
\begin{equation}\label{af:eq:epsM}
  \eps_{i,\lambda}(M)\;=\;\inf_{n_0\ge4}\Bigl[\sqrt3\,\mu_W\Bigl(\frac{\mu_W+\lambda}{\lambda n_0}\Bigr)^{1/2}+A_M+\lambda n_0p_M\Bigr].
\end{equation}
Then $0\le\eps_{i,\lambda}(M)\to0$ as $M\to\infty$: if $p_M>0$, $n_0=\max(4,\lceil p_M^{-1/2}\rceil)$ gives at most
$\sqrt3\,\mu_W((\mu_W+\lambda)/\lambda)^{1/2}p_M^{1/4}+A_M+\lambda(p_M^{1/2}+4p_M)$; if $p_M=0$ then $A_M=0$ and
$n_0\to\infty$ gives $0$.

\begin{lemma}[Truncated equivariant value]\label{af:lem:trunc}
For every $M>0$ and every equivariant $\sigma$,
\[
  J_M(\sigma)\;:=\;\E\bigl[\ell(\sigma)\,\ind{W_1\le M}\bigr]\;\ge\;v_i(\lambda)-\eps_{i,\lambda}(M).
\]
\end{lemma}

\begin{proof}
Fix $n_0\ge4$; it suffices to prove the bound with the bracket of~\eqref{af:eq:epsM} at this $n_0$ in place of
$\eps_{i,\lambda}(M)$. The rule $\sigma=1$ has
$J_M(1)=\E[W;W\le M]+\lambda(1-p_M)=\mu_W+\lambda-A_M-\lambda p_M$.

\emph{Case 1: $J_M(\sigma)\ge J_M(1)$.} Since $v_i(\lambda)\le\E\,\ell(1)=\mu_W+\lambda$ and the bracket is at least
$A_M+\lambda p_M$, we get $J_M(\sigma)\ge J_M(1)\ge v_i(\lambda)-A_M-\lambda p_M\ge v_i(\lambda)-[\,\cdots]$.

\emph{Case 2: $J_M(\sigma)<J_M(1)\le\mu_W+\lambda$.} Then $\sigma<\infty$ almost surely on $\{W_1\le M\}$ and
$\lambda\,\E[\sigma;W_1\le M]\le\mu_W+\lambda$, so by Markov's inequality
\[
  \P(\sigma>n_0,\ W_1\le M)\;\le\;\frac{\mu_W+\lambda}{\lambda n_0}.
\]
Let $\sigma'=\sigma\wedge n_0$; it is equivariant and $\sigma'\ge1$. On $\{W_1\le M\}$ the price term does not
increase, and on $\{\sigma>n_0\}$ the gap increases from $g_\sigma\ge0$ to at most $g_{n_0}$, where
$g_n=\min_{j\le n}W_j$. Hence
\[
  \ell(\sigma')-\ell(\sigma)\;\le\;g_{n_0}\,\ind{\sigma>n_0}\qquad\text{on }\{W_1\le M\}.
\]
Since $n_0\ge4$, $g_{n_0}\le m:=\min(W_2,W_3,W_4)$. By Markov's inequality $\P(m>x)=\P(W>x)^3\le\min(1,(\mu_W/x)^3)$, so
\[
  \E\,m^2=\int_0^\infty2x\,\P(m>x)\,dx\;\le\;\int_0^{\mu_W}2x\,dx+\int_{\mu_W}^\infty2x\,\frac{\mu_W^3}{x^3}\,dx\;=\;3\mu_W^2 .
\]
By the Cauchy--Schwarz inequality,
\[
  \E\bigl[\ell(\sigma');W_1\le M\bigr]\;\le\;J_M(\sigma)+\sqrt3\,\mu_W\Bigl(\frac{\mu_W+\lambda}{\lambda n_0}\Bigr)^{1/2}.
\]
On $\{W_1>M\}$ the gap of $\sigma'$ is at most $W_1$, so $\ell(\sigma')\le W_1+\lambda n_0$ and
$\E[\ell(\sigma');W_1>M]\le A_M+\lambda n_0p_M$. Adding the two parts,
$v_i(\lambda)\le\E\,\ell(\sigma')\le J_M(\sigma)+[\,\cdots]$.
\end{proof}

\begin{lemma}[Bayes risk under a diffuse prior]\label{af:lem:window}
For every stopping time $\tau\ge1$ of the raw filtration $\sigma(Y_1,\dots,Y_n)$ of one input with law $F_i$ and every
$0<M<2R$,
\[
  B_R(\tau)\;:=\;\frac1{2R}\int_{-R}^{R}\E_L\bigl[g_\tau+\lambda\tau\bigr]\,dL\;\ge\;\Bigl(1-\frac M{2R}\Bigr)\bigl(v_i(\lambda)-\eps_{i,\lambda}(M)\bigr).
\]
In particular $\liminf_{R\to\infty}\inf_\tau B_R(\tau)\ge v_i(\lambda)$.
\end{lemma}

\begin{proof}
Write the data as $(X,Z)$ with $X=Y_1=L+W_1$ and $Z=(Z_2,Z_3,\dots)$. Since
$\{\tau\le n\}\in\sigma(Y_1,\dots,Y_n)=\sigma(X,Z_2,\dots,Z_n)$, there are Borel functions $h_n$ with
$\ind{\tau\le n}=h_n(X,Z_2,\dots,Z_n)$. For $x\in\R$ let $\tau_x(Z)=\inf\{n\ge1:h_n(x,Z_2,\dots,Z_n)=1\}$, the rule
$\tau$ evaluated on the data $(x,x+Z_2,x+Z_3,\dots)$. Then $\{\tau_x\le n\}\in\sigma(Z_2,\dots,Z_n)$, so every $\tau_x$
is an equivariant rule (with trivial randomisation), and $(x,W)\mapsto\tau_x(Z)$ is jointly measurable. At floor $L$
the data have $X=L+W_1$, so the loss of $\tau$ equals $\Lambda(L+W_1,W)$, where
$\Lambda(x,W)=\ell(\tau_x(Z))$ and $\ell$ is computed from the tape $W$ (recall $W_j=W_1+Z_j$). By Tonelli's theorem
(the integrand is nonnegative) and the substitution $x=L+W_1$,
\[
  B_R(\tau)=\frac1{2R}\,\E\int_{W_1-R}^{W_1+R}\Lambda(x,W)\,dx
  =\frac1{2R}\int_{\R}\E\bigl[\Lambda(x,W)\,\ind{x-R\le W_1\le x+R}\bigr]\,dx .
\]
For $x\in[-R+M,R]$ we have $x-R\le0\le W_1$ always (because $W\ge0$), and $W_1\le M$ implies $W_1\le x+R$. Dropping
the other $x$ (the integrand is nonnegative) and applying Lemma~\ref{af:lem:trunc} to each $\tau_x$,
\[
  B_R(\tau)\;\ge\;\frac1{2R}\int_{-R+M}^{R}J_M(\tau_x)\,dx\;\ge\;\frac{2R-M}{2R}\bigl(v_i(\lambda)-\eps_{i,\lambda}(M)\bigr).
\]
For the last claim let $R\to\infty$ and then $M\to\infty$.
\end{proof}

The Bayes rule may exploit the prior support near $\pm R$; the proof never controls $\tau_x$ there, but discards a
window of length $M$, and Lemma~\ref{af:lem:trunc} removes the truncation at the cost $\eps_{i,\lambda}(M)$. The
construction $\tau_x$ is the translated rule of Kiefer (1957, Assumption~1), and the window argument is his averaging
over growing sets; what is added for one input is the verification of his unbounded-loss condition for stopping with
recall under a first moment only, and the statement for least Bayes risks uniformly in the rule.

\begin{proof}[Proof of Theorem~\ref{af:thm:ceilfull}\ref{af:ceil:a}]
Combine~\eqref{af:eq:ceil-decouple}, Lemma~\ref{af:lem:product} and Lemma~\ref{af:lem:window}: for every
$\lambda>0$, every $0<M<2R$ and every floor-free policy with (B-ex-$Q_R$),
\[
  \E_{Q_R}C(\pi;L)\;\ge\;\frac1N\sum_i\Bigl(1-\frac M{2R}\Bigr)\bigl(v_i(\lambda)-\eps_{i,\lambda}(M)\bigr)-\lambda u .
\]
Since $\eps_{i,\lambda}(M)\ge0$ and $0\le v_i(\lambda)\le\mu_i+\lambda$ (Fact~\ref{af:F2}),
$(1-\frac M{2R})(v_i-\eps_{i,\lambda})\ge v_i-\eps_{i,\lambda}-\frac M{2R}(\mu_i+\lambda)$. Take $M=M_R=R^{1/2}$, which
satisfies $M_R<2R$ for $R>1/4$. Then~\ref{af:ceil:a} holds with
\begin{equation}\label{af:eq:epsR}
  \eps_R(\lambda)\;=\;\frac1N\sum_i\Bigl[\frac{M_R}{2R}\,(\mu_i+\lambda)+\eps_{i,\lambda}(M_R)\Bigr]\;\longrightarrow\;0\qquad(R\to\infty),
\end{equation}
which depends on $\lambda$ and $(F_i)$ only.
\end{proof}

\subsection{Step 4: coupling the inputs through the budget}\label{af:sec:ceil-step4}

For $\lambda\ge0$ let
\[
  d(\lambda)\;=\;\inf_{(u_i)\in[1,\infty)^N}\Bigl[f(u_1,\dots,u_N)+\lambda\Bigl(\frac1N\sum_iu_i-u\Bigr)\Bigr].
\]

\begin{lemma}[Duality]\label{af:lem:duality}
For $\lambda>0$, $d(\lambda)=\frac1N\sum_iv_i(\lambda)-\lambda u$. Moreover there is $\lambda^*\ge0$ with
$d(\lambda^*)=\Phi(u)$, and
\[
  \sup_{\lambda>0}d(\lambda)\;=\;\sup_{\lambda\ge0}d(\lambda)\;=\;\max_{\lambda\ge0}d(\lambda)\;=\;\Phi(u).
\]
\end{lemma}

\begin{proof}
\emph{Dual function.} The infimum defining $d(\lambda)$ separates over $i$. For $\lambda>0$, Fact~\ref{af:F2} gives
$\inf_{u_i\ge1}[\varphi_i(u_i)+\lambda u_i]=v_i(\lambda)$, hence the formula.

\emph{Weak duality.} For $(u_i)\in K_u$ the bracket is at most $f(u_1,\dots,u_N)$. Hence $d(\lambda)\le\Phi(u)$ for
every $\lambda\ge0$.

\emph{Strong duality.} For $c\ge1$ let $p(c)=\inf\{f(u_1,\dots,u_N):(u_i)\in[1,\infty)^N,\ \frac1N\sum_iu_i\le c\}$, so
$p(u)=\Phi(u)$.
\begin{enumerate}[label=(\arabic*)]
\item $p$ is finite, $0\le p(c)\le f(1,\dots,1)=\frac1N\sum_i\mu_i$, and nonincreasing (the feasible sets are nested).
      It is convex: if $(u_i)$ is feasible for $c$ and $(u'_i)$ for $c'$, then $t(u_i)+(1-t)(u'_i)$ is feasible for
      $tc+(1-t)c'$, and $f$ is convex by Fact~\ref{af:F1}; take infima.
\item Since $u>1$ is an interior point of $[1,\infty)$, the finite convex function $p$ has finite one-sided
      derivatives $p'_-(u)\le p'_+(u)$ at $u$, and every $g\in[p'_-(u),p'_+(u)]$ satisfies $p(c)\ge p(u)+g\,(c-u)$ for
      all $c\ge1$ (monotonicity of chord slopes). As $p$ is nonincreasing, $g\le p'_+(u)\le0$. Put $\lambda^*=-g\ge0$.
\item For any $(u_i)\in[1,\infty)^N$ let $c=\frac1N\sum_iu_i\ge1$. Then
      $f(u_1,\dots,u_N)\ge p(c)\ge p(u)-\lambda^*(c-u)$, that is
      $f(u_1,\dots,u_N)+\lambda^*(\frac1N\sum_iu_i-u)\ge\Phi(u)$. Taking the infimum, $d(\lambda^*)\ge\Phi(u)$.
\end{enumerate}
With weak duality, $\max_{\lambda\ge0}d=d(\lambda^*)=\Phi(u)$. Only the interiority of $u$ is used here, not the
continuity of the $\varphi_i$.

\emph{Positive prices suffice.} $d$ is concave on $[0,\infty)$ (an infimum of affine functions of $\lambda$) and
finite ($-\lambda u\le d(\lambda)\le\Phi(u)$, since $f\ge0$). For $\lambda_1>0$ and $t\in(0,1]$,
$d(t\lambda_1)\ge t\,d(\lambda_1)+(1-t)\,d(0)\to d(0)$ as $t\to0$. Hence $\sup_{\lambda>0}d\ge d(0)$, and so
$\sup_{\lambda>0}d=\sup_{\lambda\ge0}d$.
\end{proof}

\begin{remark}[A zero price can be optimal]\label{af:rem:zeroprice}
The last step is needed because $\lambda^*=0$ can occur, while Lemma~\ref{af:lem:trunc} needs $\lambda>0$. If every
$F_i$ is uniform on $\{0,1\}$, the equivariant rule ``draw until a value different from $W_1$ appears'' has
$\E\,\sigma=3$ and gap $0$, so $\varphi_i(v)=0$ for $v\ge3$; for $u>3$, $\Phi(u)=0=d(0)$ and $\lambda^*=0$ is the only
dual maximiser.
\end{remark}

\subsection{Step 5: attainment, and the minimax and Bayes values}\label{af:sec:ceil-step5}

\begin{proof}[Proof of Theorem~\ref{af:thm:ceilfull}\ref{af:ceil:b}--\ref{af:ceil:e}]
Part~\ref{af:ceil:b} is Lemma~\ref{af:lem:duality}.

\emph{\ref{af:ceil:c}.} Pick $(u_i)\in K_u$ with $f(u_1,\dots,u_N)\le\Phi(u)+\eps/2$ (or $u^{\mathrm{opt}}$ of
Fact~\ref{af:F4}); it depends on $(F_i)$ only. For each $i$ pick an equivariant rule $\sigma_i$ for $F_i$ with
$\E\,\sigma_i\le u_i$ and $\E\min_{j\le\sigma_i}W_{i,j}\le\varphi_i(u_i)+\eps/2$. Run $\sigma_i$ on
$(Y_{i,j})_{j\ge1}$, input after input, with independent randomisations. Then $T_i=\sigma_i\ge1$ and
$\sum_iT_i<\infty$ almost surely. By equivariance the cost $\frac1N\sum_i\E\min_{j\le\sigma_i}W_{i,j}\le\Phi(u)+\eps$
and the expected counts do not depend on $L$, so (B-ex) holds and the cost bound holds for every $L$.

\emph{\ref{af:ceil:d}.} The whole run is a measurable function of $(L,W,\Xi)$, so $L\mapsto C(\pi;L)$ is Borel by
Fubini's theorem and $\sup_LC(\pi;L)\ge\E_{Q_R}C(\pi;L)$. Let $\pi$ be floor-free with (B-ex) or (B-as); both imply
(B-ex-$Q_R$) for every $R$. By~\ref{af:ceil:a} and Lemma~\ref{af:lem:duality}, for every $R$ and $\lambda>0$,
\[
  \sup_LC(\pi;L)\;\ge\;\E_{Q_R}C(\pi;L)\;\ge\;d(\lambda)-\eps_R(\lambda).
\]
Let $R\to\infty$ and then take the supremum over $\lambda>0$: $\sup_LC(\pi;L)\ge\Phi(u)$. With~\ref{af:ceil:c},
which is a (B-ex) policy, $\inf_\pi\sup_LC(\pi;L)=\Phi(u)$ over (B-ex) policies. Under (B-as) only the lower bound is
obtained, because the policy of~\ref{af:ceil:c} has random counts and need not satisfy (B-as).
For the Bayes value, \ref{af:ceil:a} gives $\liminf_R\inf_\pi\E_{Q_R}C\ge d(\lambda)$ for every $\lambda>0$ over
policies with (B-ex-$Q_R$), hence $\ge\Phi(u)$ by~\ref{af:ceil:b}; no dual maximiser is needed. Conversely the policy
of~\ref{af:ceil:c} satisfies (B-ex), hence (B-ex-$Q_R$), and has constant risk, so $\inf_\pi\E_{Q_R}C\le\Phi(u)+\eps$
for every $R$ and $\eps$. The infimum over (B-ex) policies lies between the two and has the same limit.

All bounds hold at every finite $R$ and uniformly in $\pi$ (Lemma~\ref{af:lem:window} is uniform in $\tau$), so no
limit is exchanged with an infimum over policies.

\emph{\ref{af:ceil:e}.} For integer $u$, $C_{\mathrm{unif}}(u)$ does not depend on $L$ and is positive by assumption.
Dividing the statements of~\ref{af:ceil:d} by it gives the minimax gain $1-\Phi(u)/C_{\mathrm{unif}}(u)$ for (B-ex),
its limit for the Bayes gain, and the inequality for (B-as).
\end{proof}

\paragraph{The realised budget as $N$ grows.}
Consider a triangular array: for each $N$ there are $N$ independent inputs with laws $F_{N,1},\dots,F_{N,N}$ on
$[0,\infty)$ and means $\mu_{N,i}$, and input $i$ of row $N$ has i.i.d.\ draws $W_{i,1},W_{i,2},\dots$ with law
$F_{N,i}$. Its gap $g_{i,n}$ is nonincreasing in $n$, with $0\le g_{i,n}\le W_{i,1}$ for $n\ge1$. Let $\Phi_N$ be the
value $\Phi$ of row $N$, and let $V^{\mathrm{as}}_N(u)$ be the infimum of $\sup_LC(\pi;L)$ over floor-free policies with
(B-as) for row $N$ (the policy may know the laws). Let $\omega:(0,\infty)\to[0,\infty)$ with $\omega(M)\to0$ as
$M\to\infty$. The array has \emph{modulus} $\omega$ if
\[
  \sup_N\max_{i\le N}\E_{F_{N,i}}\bigl[W;\ W>M\bigr]\;\le\;\omega(M)\qquad\text{for every }M>0,
\]
that is, the array is uniformly integrable. This implies
$\sup_{N,i}\mu_{N,i}\le\bar\mu:=\inf_{M>0}(M+\omega(M))<\infty$, so no separate hypothesis on the means is needed.
Identical laws, finitely many laws, and scale families $aW$ with $a\le a_{\max}$
($\E[aW;aW>M]\le a_{\max}\E[W;W>M/a_{\max}]$) all have a common modulus.

\begin{corollary}[Realised budget, asymptotically]\label{af:cor:realised}
Let the array have modulus $\omega$, and let $u>1$ be real. Then $V^{\mathrm{as}}_N(u)-\Phi_N(u)\ge0$ for every $N$, and
\[
  \lim_{N\to\infty}\ \sup_{\text{arrays with modulus }\omega}\ \bigl[V^{\mathrm{as}}_N(u)-\Phi_N(u)\bigr]\;=\;0 .
\]
\end{corollary}

No claim is made at a fixed $N$, where the question of Theorem~\ref{af:thm:ceilfull}\ref{af:ceil:e} stays open in
general. For exponential outcomes with $Nu$ an integer, equality holds at finite $N$: there $\varphi_i=a_i\chi$, with $\chi$ the
linear interpolation of $k\mapsto1/k$ between consecutive integers (Proposition~\ref{af:prop:chord} in
Section~\ref{app:chord}), is linear between consecutive integers, so $f$ is linear on each cell
$\prod_i[k_i,k_i+1]$ and attains $\Phi(u)$ at a vertex of a cell intersected with $K_u$; such a vertex has at most one
non-integer coordinate, which is then an integer because the coordinates sum to $Nu$. The deterministic split $T_i=u_i$
attains $\Phi(u)$ and satisfies (B-as) surely; for identical laws it is the split of $k$ and $k+1$ draws with mean $u$,
and $\Phi(u)=a\chi(u)$. More generally equality holds whenever near-optimal rules can be taken deterministic with an
integral split. The gain form of Theorem~\ref{af:thm:ceilfull}\ref{af:ceil:e} follows from the corollary only when
$C_{\mathrm{unif}}(u)$ is bounded away from $0$ uniformly in $N$ (true under uniform integrability with laws that do not
concentrate at $0$); otherwise the statement is for the cost difference only. The policy of the proof uses the laws,
since it is built from Theorem~\ref{af:thm:ceilfull}\ref{af:ceil:c}.

\begin{proof}
For every event $A$, every $M>0$ and every input,
\begin{equation}\label{af:eq:UItrunc}
  W_{i,1}\ind{A}\le M\ind{A}+W_{i,1}\ind{W_{i,1}>M},\qquad\text{hence}\qquad \E[W_{i,1};A]\le M\,\P(A)+\omega(M);
\end{equation}
no independence between $A$ and $W_{i,1}$ is required.

\emph{Lower bound.} Theorem~\ref{af:thm:ceilfull}\ref{af:ceil:d} holds under (B-as) for every $N$ and every row: every
floor-free policy with (B-as) has $\sup_LC\ge\Phi_N(u)$. Hence the bracket is nonnegative for every $N$.

\emph{Upper bound.} Fix $\eps\in(0,u-1)$, $\delta>0$, an integer $K\ge1$ and $M>0$. Fix $N$ and an array with
modulus $\omega$.

(a) \emph{Continuity in $u$, uniformly in $N$.} By item~(1) of the proof of Lemma~\ref{af:lem:duality}, $\Phi_N$ is
finite, nonincreasing and convex on $[1,\infty)$. Also $\Phi_N(1)=\frac1N\sum_i\mu_{N,i}\le\bar\mu$ and $\Phi_N\ge0$.
For $1<u-\eps<u$, monotone chord slopes give
\[
  \frac{\Phi_N(u)-\Phi_N(u-\eps)}{\eps}\;\ge\;\frac{\Phi_N(u-\eps)-\Phi_N(1)}{u-1-\eps}\;\ge\;-\frac{\bar\mu}{u-1-\eps},
  \qquad\text{so}\qquad
  \Phi_N(u-\eps)-\Phi_N(u)\;\le\;\frac{\eps\,\bar\mu}{u-1-\eps}.
\]

(b) \emph{Near-optimal rules.} Apply Theorem~\ref{af:thm:ceilfull}\ref{af:ceil:c} at budget $u-\eps>1$ with slack
$\delta$. Its proof (Step~5) gives deterministic $u_i\ge1$ with $\frac1N\sum_iu_i\le u-\eps$ (the split depends on the
whole row $F_{N,1},\dots,F_{N,N}$; only each $\sigma_i$ is a rule for $F_{N,i}$ alone), and on each input an
equivariant rule $\sigma_i$ using only that input's draws and its own randomisation $U_i$, with $\E\,\sigma_i\le u_i$
and
\[
  \frac1N\sum_i\E\,g_{i,\sigma_i}\;\le\;\Phi_N(u-\eps)+\delta .
\]
Only existence for each $N$ is used; the rules may depend on $N$.

(c) \emph{Truncation.} Put $\sigma_i'=\sigma_i\wedge K$. It is equivariant ($\{\sigma_i'\le n\}=\{\sigma_i\le n\}$ for
$n<K$, and the whole space for $n\ge K$), $1\le\sigma_i'\le K$ and $\E\,\sigma_i'\le u_i$. Pathwise
\[
  g_{i,\sigma_i'}-g_{i,\sigma_i}\;\le\;g_{i,K}\ind{\sigma_i>K}\;\le\;W_{i,1}\ind{\sigma_i>K}.
\]
By Markov's inequality $\P(\sigma_i>K)\le\E\,\sigma_i/K\le u_i/K$, so~\eqref{af:eq:UItrunc} with $A=\{\sigma_i>K\}$
gives $\E[W_{i,1};\sigma_i>K]\le Mu_i/K+\omega(M)$; $\sigma_i$ need not be independent of $W_{i,1}$. Averaging,
\[
  \frac1N\sum_i\E\,g_{i,\sigma_i'}\;\le\;\Phi_N(u-\eps)+\delta+\frac{M(u-\eps)}K+\omega(M)
  \;\le\;\Phi_N(u-\eps)+\delta+\frac{Mu}K+\omega(M).
\]

(d) \emph{The policy $\pi_N$.} Phase~1: draw once from every input ($N$ draws; $N\le\lfloor Nu\rfloor$ since $u>1$).
Phase~2: for $i=1,\dots,N$ in order, continue input $i$ according to $\sigma_i'$ on its own tape with its own
randomisation $U_i$ (its first draw is the Phase-1 draw). As soon as the total number of draws reaches $\lfloor Nu\rfloor$,
stop everything; each input reports its best value so far. Let
\[
  B=\Bigl\{\sum_i\sigma_i'>\lfloor Nu\rfloor\Bigr\}=\Bigl\{\sum_i\sigma_i'>Nu\Bigr\},
\]
the same event since the counts are integers. Off $B$ nothing is cut and $T_i=\sigma_i'$ for every $i$; on $B$ the inputs
before the cut index finish, the cut input is partial, and later inputs keep $T_i=1$. In all cases $1\le T_i\le\sigma_i'$.

(e) \emph{Admissibility and independence.} On every path $T_i\ge1$ and $\sum_iT_i\le\lfloor Nu\rfloor\le Nu$, so (B-as)
holds. The stopping uses only counts and the equivariant rules $\sigma_i'$, so $\pi_N$ is floor-free. Every quantity is
a function of $(W,U)$, so $C(\pi_N;L)$ does not depend on $L$ and $\sup_LC(\pi_N;L)=C(\pi_N)$. Since the proof of
Theorem~\ref{af:thm:ceilfull}\ref{af:ceil:c} runs the $\sigma_i$ with independent randomisations, $\sigma_i'$ is a
function of $(W_{i,\cdot},U_i)$ only, and the $\sigma_i'$ are independent across $i$.

(f) \emph{Overflow probability.} $\sum_i\E\,\sigma_i'\le N(u-\eps)$, so on $B$,
$\sum_i\sigma_i'-\sum_i\E\,\sigma_i'>Nu-N(u-\eps)=N\eps$. The $\sigma_i'$ are independent with values in $[1,K]$, so
$\Var(\sum_i\sigma_i')\le NK^2$, and Chebyshev's inequality gives
\[
  \P(B)\;\le\;\frac{NK^2}{(N\eps)^2}\;=\;\frac{K^2}{N\eps^2}.
\]

(g) \emph{Loss from cutting.} Since $g_{i,n}$ is nonincreasing in $n$, $g_{i,n}\le W_{i,1}$ for $n\ge1$, $T_i\ge1$,
$T_i\le\sigma_i'$ and $T_i=\sigma_i'$ off $B$, pathwise
\[
  g_{i,T_i}\;\le\;g_{i,\sigma_i'}+W_{i,1}\ind{B}.
\]
By~\eqref{af:eq:UItrunc} with $A=B$ (which depends on $W_{i,1}$; this is irrelevant),
$\E[W_{i,1};B]\le M\,\P(B)+\omega(M)\le MK^2/(N\eps^2)+\omega(M)$.

(h) \emph{Combination.} From (c), (e) and (g),
\[
  V^{\mathrm{as}}_N(u)\;\le\;C(\pi_N)\;\le\;\Phi_N(u-\eps)+\delta+\frac{Mu}K+2\omega(M)+\frac{MK^2}{N\eps^2},
\]
and with (a)
\[
  V^{\mathrm{as}}_N(u)-\Phi_N(u)\;\le\;\frac{\eps\,\bar\mu}{u-1-\eps}+\delta+\frac{Mu}K+2\omega(M)+\frac{MK^2}{N\eps^2}.
\]
Every term on the right depends only on $(\omega,u,\eps,\delta,K,M)$ and $N$, not on the array; $\Phi_N$ enters only
through the difference bounded in (a). So the bound holds for the supremum over all arrays with modulus $\omega$.

(i) \emph{Limits, in this order.} Take $\limsup_N$ first at fixed $(\eps,\delta,K,M)$: the term $MK^2/(N\eps^2)$
vanishes. Then let $K\to\infty$ at fixed $M$: $Mu/K$ vanishes ($K$ must go before $M$). Then let $M\to\infty$:
$2\omega(M)$ vanishes. Then let $\eps\to0$ and $\delta\to0$: the terms $\eps\bar\mu/(u-1-\eps)$ and $\delta$ vanish.
Hence $\limsup_N\sup\,[V^{\mathrm{as}}_N(u)-\Phi_N(u)]\le0$ over arrays with modulus $\omega$, and with the lower bound
the limit is $0$. The value $\Phi_N(u)$ itself need not converge; only differences at fixed $N$ appear.
\end{proof}

\begin{remark}[Identical laws]\label{af:rem:identical}
If $F_i=F$ for every $i$, with frontier $\varphi$, then for $(u_i)\in K_u$ convexity and monotonicity
(Fact~\ref{af:F1}) give $\frac1N\sum_i\varphi(u_i)\ge\varphi(\frac1N\sum_iu_i)\ge\varphi(u)$, with equality at $u_i=u$.
Hence $\VU(u)=\Phi(u)=\varphi(u)$ for every $N$. So $E(v)$ of Corollary~\ref{fl:cor:channels} is the floor-free
minimax gain of identical inputs at budget $v$, measured against the continuous relaxation $\Gamma(1+1/\beta)\,v^{-1/\beta}$.
\end{remark}

\subsection{Two channels: the corollary}\label{af:sec:ceil-channels}

$G^*$ is the gain of Theorem~\ref{fl:thm:ceiling} (expected budget), $M_q(a)=(\frac1N\sum_ia_i^q)^{1/q}$, and the
static optimum $n^*$ is given in Lemma~\ref{af:lem:static}.

\begin{corollary}[Two channels]\label{fl:cor:channels}
Let $F_i=\mathrm{law}(a_iW)$ with $a_i>0$, $W$ Weibull of exponent $\beta$ and $\E\,W=\Gamma(1+1/\beta)$, let $u>1$ be
an integer, let $G_{\mathrm{het}}=1-M_p(a)/M_1(a)$ with $p=\beta/(\beta+1)$, and let $n_i^*$ be the optimal static split of the
continuous relaxation. With $E(v)=1-\varphi(v)/\bigl(\Gamma(1+1/\beta)\,v^{-1/\beta}\bigr)$ and $\bar E=\sup_{v\ge1}E(v)$:
\begin{enumerate}[label=\textup{(\roman*)}]
\item $\bar E\in[0,1]$, and $1-G^*\ge(1-G_{\mathrm{het}})(1-\bar E)$; this half needs the budget only on average under a diffuse prior,
so it also bounds the gain of policies with an almost-sure budget and of policies that do not know the scales
(provided their budget holds for every floor vector at the true scales);
\item if $n_i^*\ge1$ for every $i$, then $1-G^*\le(1-G_{\mathrm{het}})(1-E_{\mathrm{lo}})$ with $E_{\mathrm{lo}}=\min_iE(n_i^*)$
(expected budget);
\item for $\beta=1$, $\varphi(v)$ is the linear interpolation of $1/k$ between consecutive integers, so $\bar E=0$ and
$G^*\le G_{\mathrm{het}}$, with equality if and only if every $n_i^*$ is an integer.
\end{enumerate}
\end{corollary}

Write $\alpha=1/\beta$ and $C_W=\Gamma(1+\alpha)$. For Weibull $W$ with $\E\,W=C_W$, the minimum of $k$ independent
copies is distributed as $k^{-\alpha}W$, so $V_i(k)=a_iC_Wk^{-\alpha}$ exactly and
$C_{\mathrm{unif}}(u)=C_Wu^{-\alpha}M_1(a)$. By Fact~\ref{af:F3}, $\varphi_i=a_i\varphi$, and by definition
\begin{equation}\label{af:eq:phiE}
  \varphi(v)\;=\;\bigl(1-E(v)\bigr)\,C_W\,v^{-\alpha}\qquad(v\ge1).
\end{equation}

\begin{lemma}[Static optimum of the continuous relaxation]\label{af:lem:static}
Let $p=1/(1+\alpha)=\beta/(\beta+1)$ and
$\mathrm{STAT}^*=\min\{\frac1N\sum_ia_iC_Wn_i^{-\alpha}:\ n_i>0,\ \frac1N\sum_in_i\le u\}$. The minimum equals
$C_Wu^{-\alpha}M_p(a)$ and is attained only at $n_i^*=uN\,a_i^p/\sum_ja_j^p$. Hence
$\mathrm{STAT}^*/C_{\mathrm{unif}}(u)=M_p(a)/M_1(a)=1-G_{\mathrm{het}}$.
\end{lemma}

\begin{proof}
Let $n_i>0$ with $\sum_in_i\le uN$. H\"older's inequality with exponents $1/p$ and $1/(1-p)$, applied to
$a_i^p=(a_in_i^{-\alpha})^p\,n_i^{1-p}$ (note $\alpha p=1-p$), gives
$\sum_ia_i^p\le(\sum_ia_in_i^{-\alpha})^p(\sum_in_i)^{1-p}$, so
\[
  \frac1N\sum_ia_in_i^{-\alpha}\;\ge\;\frac1N\Bigl(\sum_ia_i^p\Bigr)^{1/p}(uN)^{-\alpha}\;=\;u^{-\alpha}M_p(a),
\]
using $1/p=1+\alpha$. Equality in H\"older requires $a_in_i^{-\alpha}\propto n_i$, i.e.\ $n_i\propto a_i^p$, and
equality in the last step requires $\sum_in_i=uN$; together these determine $n^*$.
\end{proof}

\paragraph{A wrong exponent in the static split.}
For $q\in[0,1)$ let $n_i(q)=uN\,a_i^q/\sum_ja_j^q$ and $\bar m(t)=\frac1N\sum_ia_i^t$. A policy that believes the exponent
is $\beta'$ uses $q=p'=\beta'/(\beta'+1)$; uniform allocation is $q=0$ and the optimum is $q=p$
(Lemma~\ref{af:lem:static}). Write $R(q)$ for the cost of the split $n(q)$ in the continuous relaxation divided by
$C_{\mathrm{unif}}(u)$, and $G(q)=1-R(q)$.

\begin{corollary}[Exponent misspecification]\label{af:cor:misspec}
Let $a_i>0$ (for a general scale law, assume $\bar m(t)$ finite for the $t$ used, including the negative moment
$\bar m(1-q/\beta)$ when $\beta<1$). Then
\begin{enumerate}[label=\textup{(\roman*)}]
\item $R(q)=\bar m(q)^{1/\beta}\,\bar m(1-q/\beta)/\bar m(1)$; $q\mapsto\log R(q)$ is convex with $R(0)=1$ and is minimal at $q=p$,
where $R(p)=1-G_{\mathrm{het}}$; hence $\log R(p')-\log R(p)=O((p'-p)^2)$.\label{af:mis:i}
\item If $0<\beta'\le\beta$, then $G(p')\ge(p'/p)\,G(p)$ with $p'/p=\beta'(\beta+1)/(\beta(\beta'+1))$; in particular
$G(p')\ge0$.\label{af:mis:ii}
\item If $\log a_i\sim\mathcal N(\mu_a,s^2)$ (as a scale law), then
$\log R(q)=\frac{s^2}{2\beta^2}\bigl((\beta+1)q^2-2\beta q\bigr)$, $\log R(p)=-\frac{s^2}{2(\beta+1)}$, and
\[
\frac{\log R(p')-\log R(p)}{-\log R(p)}=\Bigl(\frac{\beta'-\beta}{\beta(\beta'+1)}\Bigr)^2 ;
\]
the split with $\beta'$ is worse than uniform if and only if $\beta<1$ and $\beta'>2\beta/(1-\beta)$, i.e.\ $p'>2p$.
\label{af:mis:iii}
\end{enumerate}
\end{corollary}

\begin{proof}
With $\alpha=1/\beta$, the cost of $n(q)$ is $\frac1N\sum_ia_iC_Wn_i(q)^{-\alpha}=C_Wu^{-\alpha}\bar m(q)^{\alpha}\bar m(1-\alpha q)$,
and $C_{\mathrm{unif}}(u)=C_Wu^{-\alpha}\bar m(1)$, which gives the formula for $R$. Let $K=\log\bar m$, the cumulant generating
function of $\log a$ under the empirical law; it is convex by H\"older's inequality. Then
$\log R(q)=\alpha K(q)+K(1-\alpha q)-K(1)$ is convex, $R(0)=1$ since $\bar m(0)=1$, and
$\frac{d}{dq}\log R(q)=\alpha\bigl(K'(q)-K'(1-\alpha q)\bigr)$ vanishes at $q=p$ because $1-\alpha p=p$. So $p$ is a
minimiser, and $R(p)=M_p(a)/M_1(a)$ by Lemma~\ref{af:lem:static}. Smoothness of $K$ gives the second-order loss.
(ii) Let $g=\log R$ and $t=p'/p\in(0,1]$. Convexity and $g(0)=0$ give $g(p')\le t\,g(p)$, so $R(p')\le R(p)^t$. For
$x\in(0,1]$, $x^t\le1+t(x-1)$ (concavity of $x\mapsto x^t$), hence $G(p')\ge1-R(p)^t\ge t\,G(p)\ge0$.
(iii) Here $K(t)=\mu_a t+s^2t^2/2$; substituting, the terms in $\mu_a$ cancel and
$\log R(q)=\frac{s^2}{2}\bigl(\alpha q^2+\alpha^2q^2-2\alpha q\bigr)$, a quadratic with minimiser $p$, minimum
$-s^2/(2(\beta+1))$ and leading coefficient $s^2(\beta+1)/(2\beta^2)$. With
$p'-p=(\beta'-\beta)/((\beta'+1)(\beta+1))$ the stated ratio follows. The split is worse than uniform iff the ratio
exceeds $1$, i.e.\ $|\beta'-\beta|>\beta(\beta'+1)$; for $\beta'<\beta$ this is impossible, and for $\beta'>\beta$ it
reads $\beta'(1-\beta)>2\beta$.
\end{proof}

The threshold in (iii) is specific to lognormal scales; for two-point scale laws with small $\beta$ overestimating the
exponent is worse than uniform already at $q\approx1.34\,p$. If the scales are estimated from equal numbers of probes
per input by a scale-equivariant estimator, the estimates are $a_iZ_i$ with $Z_i$ i.i.d.\ and independent of $a_i$, so
a wrong exponent creates no relative bias; the noise $Z_i$ is not covered. The corollary assumes a common Weibull
exponent and the continuous relaxation; input-specific exponents, other tail shapes and the stopping rules of the
realisation channel are not covered. In simulation (scales lognormal with $s=1$, $\beta=1.5$, $u=20$, $N=300$, three
probes per input, Weibull maximum-likelihood scales with exponent $\beta'$, twelve repetitions) the adaptive known-floor
greedy rule gains $46.8$ per cent over uniform with $\beta'=\beta$ and $40.5$--$43.6$ per cent with
$\beta'\in\{0.75,1,2.25,3\}$, that is $87$--$93$ per cent of the gain with
$\beta'=\beta$; integer rounding of the static split changes $R$ by less than $0.005$
(a script in the replication package).

\paragraph{The pooled exponent of the experiments.}
With two held-out gaps $Y_{i,1},Y_{i,2}>0$ per input (floor known), the rules of Section~\ref{sec:rules} use
\[
  \hat\beta=\frac{N}{\sum_{i=1}^N D_i},\qquad D_i=\bigl|\log Y_{i,1}-\log Y_{i,2}\bigr| ,
\]
which is unchanged when the gaps of input $i$ are multiplied by any $a_i>0$.

\begin{proposition}[Two-probe pooled exponent]\label{af:prop:pooled}
Let the inputs be independent and the two held-out gaps of each input i.i.d.\ given the input.
\begin{enumerate}[label=\textup{(\roman*)}]
\item If $F_i(y)=(y/y_i^*)^{\beta}$ for $0\le y\le y_i^*$, with any $y_i^*>0$, then $N\beta/\hat\beta\sim
\mathrm{Gamma}(N,1)$; hence $\E\hat\beta=N\beta/(N-1)$ for $N\ge2$, $\mathrm{sd}(\hat\beta)=N\beta/\bigl((N-1)\sqrt{N-2}\bigr)$
for $N\ge3$, and $\hat\beta\to\beta$ almost surely.
\item If $Y_{i,j}=a_iW_{i,j}$ with $W$ Weibull of exponent $\beta$ and any $a_i>0$, then
$\hat\beta\to\beta/(2\log2)$ almost surely as $N\to\infty$. With $\beta'=\beta/(2\log2)$,
$p'/p=(\beta+1)/(\beta+2\log2)\in(1/(2\log2),1)$, increasing in $\beta$.
\end{enumerate}
\end{proposition}

\begin{proof}
(i) $Y_{i,j}=y_i^*U_{i,j}^{1/\beta}$ with $U$ uniform, so $\log Y_{i,j}=\log y_i^*-E_{i,j}/\beta$ with $E=-\log U\sim
\mathrm{Exp}(1)$, and $\beta D_i=|E_{i,1}-E_{i,2}|\sim\mathrm{Exp}(1)$ by memorylessness. Thus
$\beta\sum_iD_i=N\beta/\hat\beta\sim\mathrm{Gamma}(N,1)$. For $G\sim\mathrm{Gamma}(N,1)$, $\E[1/G]=1/(N-1)$ and
$\E[1/G^2]=1/((N-1)(N-2))$; with $\hat\beta=N\beta/G$ this gives the mean and the standard deviation, and the strong
law gives $G/N\to1$.
(ii) $\log Y_{i,j}=\log a_i+\beta^{-1}\log V_{i,j}$ with $V=W^{\beta}\sim\mathrm{Exp}(1)$, so $\beta D_i=|\eta_i|$ with
$\eta_i=\log(V_{i,1}/V_{i,2})$. Since $\P(V_1/V_2\le r)=r/(1+r)$, $\eta_i$ is standard logistic, and by symmetry
$\E|\eta_i|=2\int_0^\infty\P(\eta_i>t)\,dt=2\int_0^\infty(1+e^t)^{-1}dt=2\log2$. The strong law gives $\frac1N\sum_iD_i\to
2\log2/\beta$. Finally $p'/p=\frac{\beta'}{\beta'+1}\cdot\frac{\beta+1}{\beta}=\frac{\beta+1}{\beta+2\log2}$, whose
derivative in $\beta$ is $(2\log2-1)/(\beta+2\log2)^2>0$.
\end{proof}

Part (i) is exact for outcomes that follow a power law on their whole support; the density regime assumes the power law
only near the floor, so with two probes per input the estimate reflects the law where the probes fall. In the Weibull
scale model the bias is downward, so, asymptotically and for the static split of Corollary~\ref{af:cor:misspec}, the
estimate errs on the side that keeps the share $p'/p$ ($0.87$ at $\beta=1.5$); at finite $N$ it can overshoot
($N=20$, $\beta=1.5$: about $6$ per cent of runs), the factor $1/(2\log2)$ is specific to two probes per input (about
$0.63$ with five), and for other laws the direction of the bias is not established. In the code, inputs with fewer
than two positive gaps are skipped (an atom at the floor), ties bias the estimate upward, and the held-out probes are
kept apart from the index only for $u\ge4$. The floor-free exponent estimate of the guarded rule is not covered
(a script in the replication package).

\begin{proof}[Proof of Corollary~\ref{fl:cor:channels}\textup{(i)} and \textup{(ii)}]
Since $\varphi(1)=\mu_W=\Gamma(1+1/\beta)=C_W$, $E(1)=0$; and $E\le1$ since $\varphi\ge0$. Hence $\bar E\in[0,1]$.

(i) For every $(u_i)\in K_u$, by~\eqref{af:eq:phiE}, $\varphi(u_i)\ge(1-\bar E)C_Wu_i^{-\alpha}$, and since
$1-\bar E\ge0$ and $(u_i)$ is feasible for $\mathrm{STAT}^*$ (relaxing the constraint $n_i\ge1$ can only lower the
minimum),
\[
  \frac1N\sum_ia_i\varphi(u_i)\;\ge\;(1-\bar E)\,\frac1N\sum_ia_iC_Wu_i^{-\alpha}\;\ge\;(1-\bar E)\,\mathrm{STAT}^* .
\]
Taking the infimum, $\Phi(u)\ge(1-\bar E)\mathrm{STAT}^*$, and by Theorem~\ref{af:thm:ceilfull}\ref{af:ceil:e} and
Lemma~\ref{af:lem:static}, $1-G^*=\Phi(u)/C_{\mathrm{unif}}(u)\ge(1-\bar E)(1-G_{\mathrm{het}})$. The lower bound on the cost holds for
every policy with (B-ex-$Q_R$) (Theorem~\ref{af:thm:ceilfull}\ref{af:ceil:a},\ref{af:ceil:d}), hence for (B-as)
policies. A policy that does not know the scales is, at the true scales, a particular floor-free policy; if its budget
holds for every floor vector at the true scales, the same bound applies to it.

(ii) If $n_i^*\ge1$ for every $i$, then $(n_i^*)\in K_u$, and by~\eqref{af:eq:phiE}
\[
  \Phi(u)\;\le\;\frac1N\sum_ia_i\bigl(1-E(n_i^*)\bigr)C_W(n_i^*)^{-\alpha}\;\le\;(1-E_{\mathrm{lo}})\,\mathrm{STAT}^* .
\]
Divide by $C_{\mathrm{unif}}(u)$. This half uses the attainment part of Theorem~\ref{af:thm:ceilfull}, hence the
expected budget (B-ex).
\end{proof}


%% file: references_short.tex
\begin{footnotesize}
\begin{list}{}{\setlength{\leftmargin}{1.5em}\setlength{\itemindent}{-1.5em}\setlength{\itemsep}{0.5pt}}
\item Achab, M., Cl\'emen\c{c}on, S., Garivier, A., Sabourin, A., Vernade, C. (2017). Max $K$-armed bandit: on the
ExtremeHunter algorithm and beyond. Machine Learning and Knowledge Discovery in Databases (ECML-PKDD 2017), LNCS
10535, 389--404. Springer.
\item Adegbindin, M., Dietrich, B., Pender, J. (2026). To race or not to race? Exploiting performance variability in
mixed-integer programming via root-gated resource allocation. arXiv:2611.16543.
\item Akahira, M. (1975). Asymptotic theory for estimation of location in non-regular cases, I: Order of convergence
of consistent estimators. Reports of Statistical Application Research, JUSE 22(1), 8--26.
\item Aliakbarpour, M., Indyk, P., Rubinfeld, R., Silwal, S. (2024). Optimal algorithms for augmented testing of
discrete distributions. NeurIPS 37, 11186--11227. arXiv:2412.00974.
\ifdefined\ARXIV\else
\item Anonymous (2026). Companion paper on learning the floor during the run when the shape is known (anonymised;
supplied to the referees with this submission).
\fi
\item Antoniadis, A., Gouleakis, T., Kleer, P., Kolev, P. (2020). Secretary and online matching problems with
machine learned advice. NeurIPS. arXiv:2006.01026.
\item Bae, J. (2026a). Give up to get more: priors, not policies, govern test-time compute allocation.
arXiv:2611.06372.
\item Bae, J. (2026b). When does reallocating a sampling budget pay? Instance-wise allocation for neural routing
solvers. arXiv:2609.27917.
\ifdefined\ARXIV
\item Bae, J. (2026c). Learning the optimum from restarts: the Hellinger index and the exponent-two threshold. Working paper; these results appeared in version 1 of arXiv:2612.07517.
\fi
\item Balef, A. R., Vernade, C., Eggensperger, K. (2025). Put CASH on bandits: a max $K$-armed problem for automated
machine learning. NeurIPS. arXiv:2505.05226.
\item Basu, D. (1955). On statistics independent of a complete sufficient statistic. Sankhy\=a 15(4), 377--380.
\item Baudry, D., Russac, Y., Kaufmann, E. (2022). Efficient algorithms for extreme bandits. Proc. AISTATS 2022, PMLR 151, 2210--2248.
arXiv:2203.10883.
\item Belloni, A., Chen, Y., Wei, Y. (2026). Online Pandora's box for contextual LLM cascading. NeurIPS 2026
Workshop on MLxOR (accepted). arXiv:2606.07392.
\item Benomar, Z., Croissant, L., Perchet, V., Angelopoulos, S. (2025). Pareto-optimality, smoothness, and
stochasticity in learning-augmented one-max-search. Proc.\ ICML 2025, PMLR 267, 3776--3805.
\item Berger, J. O. (1985). Statistical Decision Theory and Bayesian Analysis, 2nd ed. Springer, New York.
\item Boender, C. G. E., Rinnooy Kan, A. H. G. (1987). Bayesian stopping rules for multistart global optimization
methods. Mathematical Programming 37(1), 59--80.
\item Brown, B., Juravsky, J., Ehrlich, R., Clark, R., Le, Q. V., R\'e, C., Mirhoseini, A. (2024). Large language monkeys:
scaling inference compute with repeated sampling. arXiv:2407.21787.
\item Bubeck, S., Perchet, V., Rigollet, P. (2013). Bounded regret in stochastic multi-armed bandits. Proc. COLT 2013, PMLR 30, 122--134.
\item Carpentier, A., Valko, M. (2014). Extreme bandits. NeurIPS 27, 1089--1097.
\item Chen, C.-H., Lin, J., Y\"ucesan, E., Chick, S. E. (2000). Simulation budget allocation for further enhancing the
efficiency of ordinal optimization. Discrete Event Dynamic Systems 10(3), 251--270.
\item Cheung, W. C., Lyu, L. (2024). Leveraging (biased) information: multi-armed bandits with offline data. Proc.\
ICML 2024, PMLR 235, 8286--8309.
\item Chick, S. E., Frazier, P. (2012). Sequential sampling with economics of selection procedures. Management Science
58(3), 550--569.
\item Chow, Y. S., Robbins, H. (1961). A martingale system theorem and applications. Proc.\ Fourth Berkeley Symposium on Mathematical Statistics and Probability 1, 93--104.
\item Chow, Y. S., Robbins, H., Siegmund, D. (1971). Great Expectations: The Theory of Optimal Stopping. Houghton
Mifflin.
\item Chu, P. C., Beasley, J. E. (1997). A genetic algorithm for the generalised assignment problem. Computers \&
Operations Research 24(1), 17--23.
\item Cicirello, V. A., Smith, S. F. (2005). The max $K$-armed bandit: a new model of exploration applied to search
heuristic selection. Proc.\ AAAI 2005, 1355--1361.
\item Damani, M., Shenfeld, I., Peng, A., Bobu, A., Andreas, J. (2025). Learning how hard to think: input-adaptive
allocation of LM computation. Proc.\ ICLR 2025. arXiv:2410.04707.
\item Daneshvaramoli, M., Karisani, H., Lechowicz, A., Sun, B., Musco, C., Hajiesmaili, M. (2025). Near-optimal
consistency-robustness trade-offs for learning-augmented online knapsack problems. Proc.\ ICML 2025, PMLR 267,
12459--12489.
\item Dannenbring, D. G. (1977). Procedures for estimating optimal solution values for large combinatorial problems.
Management Science 23(12), 1273--1283.
\item David, Y., Shimkin, N. (2015). The max $K$-armed bandit: PAC lower bounds and efficient algorithms. arXiv:1512.07650.
\item de Haan, L. (1981). Estimation of the minimum of a function using order statistics. Journal of the American
Statistical Association 76(374), 467--469.
\item Derigs, U. (1985). Using confidence limits for the global optimum in combinatorial optimization. Operations
Research 33(5), 1024--1049.
\item Efron, B., Morris, C. (1973). Stein's estimation rule and its competitors: an empirical Bayes approach. Journal of the American Statistical Association 68(341),
117--130.
\item Engen, S., Seim, E. (1987). Uniformly best invariant stopping rules. Journal of Applied Probability 24(1),
77--87.
\item Frazier, P. I., Powell, W. B., Dayanik, S. (2008). A knowledge-gradient policy for sequential information
collection. SIAM Journal on Control and Optimization 47(5), 2410--2439.
\item Gabillon, V., Kveton, B., Wen, Z., Eriksson, B., Muthukrishnan, S. (2013). Adaptive submodular maximization in
bandit setting. Advances in Neural Information Processing Systems 26, 2697--2705.
\item Gergatsouli, E., Tzamos, C. (2022). Online learning for min sum set cover and Pandora's box. Proc.\ ICML 2022,
PMLR 162, 7382--7403.
\item Giddings, A. P., Rardin, R. L., Uzsoy, R. (2014). Statistical optimum estimation techniques for combinatorial
optimization problems: a review and critique. Journal of Heuristics 20(3), 329--358.
\item Gleixner, A., Hendel, G., Gamrath, G., Achterberg, T., Bastubbe, M., Berthold, T., Christophel, P., Jarck, K.,
Koch, T., Linderoth, J., L\"ubbecke, M., Mittelmann, H. D., Ozyurt, D., Ralphs, T. K., Salvagnin, D., Shinano, Y.
(2021). MIPLIB 2017: data-driven compilation of the 6th mixed-integer programming library. Mathematical Programming
Computation 13(3), 443--490.
\item Gnedin, A. V. (2004). Best choice from the planar Poisson process. Stochastic Processes and their Applications
111(2), 317--354.
\item Golden, B. L., Alt, F. B. (1979). Interval estimation of a global optimum for large combinatorial problems.
Naval Research Logistics Quarterly 26(1), 69--77.
\item Goldenshluger, A., Zeevi, A. (2022). Optimal stopping of a random sequence with unknown distribution.
Mathematics of Operations Research 47(1), 29--49.
\item Golovin, D., Krause, A. (2011). Adaptive submodularity: theory and applications in active learning and stochastic
optimization. Journal of Artificial Intelligence Research 42, 427--486.
\item Gomes, C., Selman, B. (2001). Algorithm portfolios. Artificial Intelligence 126(1--2), 43--62.
\item Guo, C., Huang, Z., Tang, Z. G., Zhang, X. (2021). Generalizing complex hypotheses on product distributions:
auctions, prophet inequalities, and Pandora's problem. Proc.\ COLT 2021, PMLR 134, 2248--2288.
\item Hall, P. (1982). On estimating the endpoint of a distribution. Annals of Statistics 10(2), 556--568.
\item Hansen, N., Auger, A., Ros, R., Mersmann, O., Tu\v{s}ar, T., Brockhoff, D. (2021). COCO: a platform for
comparing continuous optimizers in a black-box setting. Optimization Methods and Software 36(1), 114--144.
\item Hansen, N., Ostermeier, A. (2001). Completely derandomized self-adaptation in evolution strategies.
Evolutionary Computation 9(2), 159--195.
\item Hill, B. M. (1975). A simple general approach to inference about the tail of a distribution. Annals of
Statistics 3(5), 1163--1174.
\item Huangfu, Q., Hall, J. A. J. (2018). Parallelizing the dual revised simplex method. Mathematical Programming
Computation 10(1), 119--142.
\item Ibragimov, I. A., Has'minskii, R. Z. (1981). Statistical Estimation: Asymptotic Theory. Springer.
\item James, W., Stein, C. (1961). Estimation with quadratic loss. Proc.\ Fourth Berkeley Symposium on Mathematical Statistics
and Probability 1, 361--379.
\item Jamieson, K., Talwalkar, A. (2016). Non-stochastic best arm identification and hyperparameter optimization.
Proc.\ AISTATS 2016, PMLR 51, 240--248.
\item Jones, D. R., Schonlau, M., Welch, W. J. (1998). Efficient global optimization of expensive black-box functions.
Journal of Global Optimization 13(4), 455--492.
\item Kalayci, Y., Raman, V., Dughmi, S. (2025). Optimal stopping vs best-of-$N$ for inference time optimization.
arXiv:2510.01394.
\item Karnin, Z., Koren, T., Somekh, O. (2013). Almost optimal exploration in multi-armed bandits. Proc.\ ICML 2013,
PMLR 28(3), 1238--1246.
\item Kennedy, D. P., Kertz, R. P. (1991). The asymptotic behavior of the reward sequence in the optimal stopping of
i.i.d.\ random variables. Annals of Probability 19(1), 329--341.
\item Kiefer, J. (1957). Invariance, minimax sequential estimation, and continuous time processes. Annals of Mathematical Statistics 28(3), 573--601.
\item Kleinberg, R., Leyton-Brown, K., Lucier, B. (2017). Efficiency through procrastination: approximately optimal
algorithm configuration with runtime guarantees. Proc.\ IJCAI 2017, 2023--2031.
\item Koopman, B. O. (1957). The theory of search III: the optimum distribution of searching effort. Operations
Research 5(5), 613--626.
\item Last, G., Penrose, M. (2017). Lectures on the Poisson Process. Cambridge University Press. doi:10.1017/9781316104477.
\item Le Cam, L. (1973). Convergence of estimates under dimensionality restrictions. Annals of Statistics 1(1), 38--53.
\item Lee, R., Sun, B., Hajiesmaili, M., Lui, J. C. S. (2024). Online search with predictions: Pareto-optimal algorithm
and its applications in energy markets. Proc.\ ACM e-Energy 2024, 386--407. arXiv:2211.06567.
\item Li, M., Qian, J., Mou, W. (2026). Predicting and improving test-time scaling laws via reward tail-guided search.
NeurIPS 2026. arXiv:2602.01485.
\item Li, Z., Cheung, W. C. (2024). Best arm identification with resource constraints. Proc.\ AISTATS 2024, PMLR 238,
253--261. Extended version: arXiv:2602.24146.
\item Lodi, A., Tramontani, A. (2013). Performance variability in mixed-integer programming. INFORMS TutORials in
Operations Research, 1--12.
\item Luby, M., Sinclair, A., Zuckerman, D. (1993). Optimal speedup of Las Vegas algorithms. Information Processing
Letters 47(4), 173--180.
\item McCall, J. J. (1970). Economics of information and job search. Quarterly Journal of Economics 84(1), 113--126.
\item Meir, S., Keidar, T. D., Levi, N., Reuveni, S., Hirshberg, B. (2026). Reset-and-Discard (ReD) improves coverage at
every budget under inference power-law scaling. ICML 2026 Workshop on High Dimensional Learning Dynamics: The Science of Scaling.
arXiv:2601.21522 (arXiv title: More bang for the buck: improving the inference of large language models at a fixed
budget using Reset and Discard (ReD)).
\item Mostovyi, O., Prokopyev, O. A., Shylo, O. V. (2013). On maximum speedup ratio of restart algorithm portfolios.
INFORMS Journal on Computing 25(2), 222--229.
\item Nguyen, V., Deisenroth, M. P., Osborne, M. A. (2021). Gaussian process sampling and optimization with
approximate upper and lower bounds. arXiv:2110.12087.
\item Nishihara, R., Lopez-Paz, D., Bottou, L. (2016). No regret bound for extreme bandits. Proc. AISTATS 2016, PMLR 51, 259--267.
\item Park, J., Shin, Y., Park, J.-S. (2026). Fisher information and differentiability for $r$-largest generalized
extreme-value models. arXiv:2610.16136.
\item Petruccelli, J. D. (1978). Some best choice problems with partial information. PhD thesis, Purdue University.
\item Petruccelli, J. D. (1980). On a best choice problem with partial information. Annals of Statistics 8(5),
1171--1174.
\item Petruccelli, J. D. (1985). Maximin optimal stopping for normally distributed random variables. Sankhy\=a
Series~A 47(1), 36--46.
\item Pitman, E. J. G. (1939). The estimation of the location and scale parameters of a continuous population of any
given form. Biometrika 30(3/4), 391--421.
\item Raman, V., Asi, H., Kale, S. (2025). AdaBoN: adaptive best-of-$N$ alignment. arXiv:2505.12050.
\item Reinelt, G. (1991). TSPLIB---a traveling salesman problem library. ORSA Journal on Computing 3(4), 376--384.
\item Righter, R., Shanthikumar, J. G. (1989). Scheduling multiclass single server queueing systems to stochastically
maximize the number of successful departures. Probability in the Engineering and Informational Sciences 3(3),
323--333.
\item Russo, D., Zeevi, A., Zhang, T. (2021). Learning to stop with surprisingly few samples. arXiv:2102.10025.
\item Saad-Falcon, J., Buchanan, E. K., Chen, M. F., Huang, T.-H., McLaughlin, B., Bhathal, T., Zhu, S., Athiwaratkun, B., Sala, F., Linderman, S., Mirhoseini, A., R\'e, C. (2025). Shrinking the generation-verification gap with weak verifiers. NeurIPS 2025. arXiv:2506.18203.
\item Samuels, S. M. (1981). Minimax stopping rules when the underlying distribution is uniform. Journal of the
American Statistical Association 76(373), 188--197.
\item Shylo, O. V., Prokopyev, O. A., Rajgopal, J. (2011). On algorithm portfolios and restart strategies. Operations
Research Letters 39(1), 49--52.
\item Smith, R. L. (1985). Maximum likelihood estimation in a class of nonregular cases. Biometrika 72(1), 67--90.
\item Snell, C., Lee, J., Xu, K., Kumar, A. (2024). Scaling LLM test-time compute optimally can be more effective than
scaling model parameters. arXiv:2408.03314.
\item Stewart, T. J. (1978). Optimal selection from a random sequence with learning of the underlying distribution.
Journal of the American Statistical Association 73(364), 775--780.
\item Stone, L. D. (1975). Theory of Optimal Search. Academic Press.
\item Streeter, M., Golovin, D., Smith, S. F. (2007). Restart schedules for ensembles of problem instances. Proc. AAAI 2007, 1204--1210.
\item Streeter, M. J., Smith, S. F. (2006). A simple distribution-free approach to the max $k$-armed bandit problem.
Principles and Practice of Constraint Programming (CP 2006), Lecture Notes in Computer Science, 560--574. Springer.
\item Sun, B., Lee, R., Hajiesmaili, M., Wierman, A., Tsang, D. H. K. (2021). Pareto-optimal learning-augmented
algorithms for online conversion problems. NeurIPS 34.
\item Weitzman, M. L. (1979). Optimal search for the best alternative. Econometrica 47(3), 641--654.
\item Woodroofe, M. (1972). Maximum likelihood estimation of a translation parameter of a truncated distribution.
Annals of Mathematical Statistics 43(1), 113--122.
\item Woodroofe, M. (1974). Maximum likelihood estimation of translation parameter of truncated distribution II.
Annals of Statistics 2(3), 474--488.
\item Wouda, N. A., Lan, L., Kool, W. (2024). PyVRP: a high-performance VRP solver package. INFORMS Journal on
Computing 36(4), 943--955.
\item Yano, T., Ishibashi, Y., Oyamada, M. (2026). Tail competition explains scaling in best-of-$N$ sampling with
imperfect judges. NeurIPS 2026. arXiv:2610.19362.
\item Zhigljavsky, A. (1990). Branch and probability bound methods for global optimization. Informatica 1(1),
125--140.
\item Zhigljavsky, A., Hamilton, E. (2010). Stopping rules in $k$-adaptive global random search algorithms. Journal of
Global Optimization 48(1), 87--97.
\item Zhigljavsky, A., \v{Z}ilinskas, A. (2008). Stochastic Global Optimization. Springer.
\item Zuo, B., Zhu, Y. (2026). Strategic scaling of test-time compute: a bandit learning approach. Proc.\ ICLR 2026.
arXiv:2506.12721.
\end{list}
\end{footnotesize}

%% file: appendix/s_app_fl.tex
\section{Floor information: proofs}\label{app:floor}

This appendix proves the other results of Section~\ref{sec:floor}: the two tools, the known-floor benchmark, the
imperfect floor estimate and the guarded rule.
The no-information ceiling is proved in Appendix~\ref{af:sec:ceiling}, its exponential and uniform corollaries in
Sections~\ref{app:chord} and~\ref{app:unif}.

\subsection{The two tools: statements and proofs}\label{af:sec:tools}

\begin{lemma}[Decoupling]\label{fl:lem:decoupling}
For every policy of either kind that satisfies~\eqref{fl:eq:budget}, and every $\lambda\ge0$,
\[
  C \;\ge\; \frac1N\sum_{i=1}^N \E\bigl[\,g_{i,T_i}+\lambda\,T_i\,\bigr]\;-\;\lambda\,u .
\]
\end{lemma}

\paragraph{Filtrations.}
For input $i$ let
\[
  \cF^i_n \;=\; \sigma\bigl(L_i, W_{i,1},\dots,W_{i,n}\bigr)\ \vee\
               \sigma\bigl(\Xi,\ \text{all tapes and floors of the other inputs}\bigr).
\]
Because the tapes are independent, $W_{i,n+1}$ is independent of $\cF^i_n$. For any policy the event
$\{T_i\le n\}$ belongs to $\cF^i_n$: whether an $(n+1)$-th draw is made on input $i$ is decided from the first $n$
draws of input $i$, the data of the other inputs, and $\Xi$. Hence $T_i$ is a stopping time of the filtration
$(\cF^i_n)_n$.

\begin{lemma}[Loss identity]\label{fl:lem:loss}
Fix one input, drop the index $i$, write $\cF_n$ for $\cF^i_n$, and fix $\lambda>0$. Put
\[
  \tau_{\mathrm K}\;=\;\inf\{\,n\ge1:\ r(g_n)\le\lambda\,\},\qquad
  J(\tau)\;=\;\E\bigl[\,g_\tau+\lambda\,\tau\,\bigr]\quad\text{for an $(\cF_n)$-stopping time }\tau\ge1 .
\]
Assume $\E\,g_1<\infty$. Then $\tau_{\mathrm K}$ is almost surely finite, and for every $(\cF_n)$-stopping time
$\tau\ge1$ with $\E\,\tau<\infty$,
\begin{equation}\label{fl:eq:loss-identity}
  J(\tau)-J(\tau_{\mathrm K})
  \;=\;\E\sum_{j\ge1}\Bigl[\,\ind{j<\tau}\,\pos{\lambda-r(g_j)}+\ind{j\ge\tau}\,\pos{r(g_j)-\lambda}\Bigr].
\end{equation}
In particular $\tau_{\mathrm K}$ minimises $J$ over $(\cF_n)$-stopping times; we write
$v_{\mathrm K}(\lambda)=J(\tau_{\mathrm K})$.
\end{lemma}

\begin{corollary}[Known-floor lower bound]\label{fl:cor:lower}
For every policy satisfying~\eqref{fl:eq:budget}, with or without the floors, and every $\lambda>0$,
$C\ge v_{\mathrm K}(\lambda)-\lambda\,u$. Hence $\VK(u)\ge\sup_{\lambda>0}\{v_{\mathrm K}(\lambda)-\lambda\,u\}$.
\end{corollary}

\begin{proof}[Proof of Lemma~\ref{fl:lem:decoupling}]
By~\eqref{fl:eq:budget},
\[
  \lambda\Bigl(\frac1N\sum_i\E\,T_i-u\Bigr)\;\le\;0 .
\]
Subtract this nonpositive quantity from $C$.
\end{proof}

\begin{proof}[Proof of Lemma~\ref{fl:lem:loss}]
\emph{One-step decrease.} We have $g_j-g_{j+1}\ge0$, and since $W_{j+1}$ is independent of $\cF_j$,
\[
  \E\bigl[g_j-g_{j+1}\,\big|\,\cF_j\bigr]\;=\;\E\bigl[\pos{g_j-aW_{j+1}}\,\big|\,\cF_j\bigr]\;=\;r(g_j).
\]

\emph{Telescoping.} For $n\ge1$,
\[
  g_{\tau\wedge n}\;=\;g_1-\sum_{j=1}^{n-1}\ind{j<\tau}\,(g_j-g_{j+1}).
\]
All terms are nonnegative and $\{j<\tau\}\in\cF_j$. Hence
\begin{align*}
  \E\,g_{\tau\wedge n}
  &=\E\,g_1-\sum_{j<n}\E\bigl[\ind{j<\tau}\,r(g_j)\bigr] && \text{(Tonelli; one-step decrease)}.
\end{align*}
Let $n\to\infty$. Since $\tau<\infty$ almost surely, $g_{\tau\wedge n}$ decreases to $g_\tau$ and is dominated by
$g_1$. Hence
\begin{align*}
  \E\,g_\tau&=\E\,g_1-\E\sum_{j\ge1}\ind{j<\tau}\,r(g_j) && \text{(both sides finite)},\\
  \lambda\,\E\,\tau&=\lambda+\E\sum_{j\ge1}\ind{j<\tau}\,\lambda && \text{(since $\E\,\tau<\infty$)}.
\end{align*}
Adding the two relations,
\begin{equation}\label{fl:eq:J}
  J(\tau)\;=\;\E\,g_1+\lambda+\E\sum_{j\ge1}\ind{j<\tau}\,\bigl(\lambda-r(g_j)\bigr),
\end{equation}
where the sum of the positive parts and the sum of the negative parts are separately integrable.

\emph{The informed rule.} The time $\tau_{\mathrm K}$ has $\E\,\tau_{\mathrm K}<\infty$: it is the first $j$ with
$g_j\le t$, where $t$ solves $r(t)=\lambda$ (a solution exists for every $\lambda>0$, since $r$ is continuous,
$r(0)=0$ and $r(g)\ge g-\E\,g_1\to\infty$); this is a geometric time. Because $g_j$ is nonincreasing in $j$ and $r$ is nondecreasing,
\[
  \{j<\tau_{\mathrm K}\}\;=\;\{r(g_j)>\lambda\}.
\]

\emph{Subtraction.} Apply~\eqref{fl:eq:J} to $\tau$ and to $\tau_{\mathrm K}$ and subtract:
\begin{align*}
  J(\tau)-J(\tau_{\mathrm K})
  &=\E\sum_{j\ge1}\bigl(\lambda-r(g_j)\bigr)\Bigl(\ind{j<\tau}-\ind{r(g_j)>\lambda}\Bigr)\\
  &=\E\sum_{j\ge1}\Big[\ind{j<\tau}\,\ind{r(g_j)\le\lambda}\,\bigl(\lambda-r(g_j)\bigr)\\
  &\qquad\qquad+\ind{j\ge\tau}\,\ind{r(g_j)>\lambda}\,\bigl(r(g_j)-\lambda\bigr)\Big],
\end{align*}
which is~\eqref{fl:eq:loss-identity}. Every term is nonnegative, so $\tau_{\mathrm K}$ is optimal among stopping
times with finite mean; a stopping time with $\E\,\tau=\infty$ has $J(\tau)=\infty$.
\end{proof}

\begin{remark}[Credit and interpretation]\label{fl:rem:loss}
Identity~\eqref{fl:eq:loss-identity} is the Doob decomposition in the monotone case of optimal stopping (Chow and
Robbins, 1961; Chow, Robbins and Siegmund, 1971), not claimed as new: the loss of any rule is the price of continuing
when the informed rule would stop plus the price of stopping when it would continue. Nothing uses the location
structure ($g_j$ may be any nonincreasing state).
\end{remark}

\begin{proof}[Proof of Corollary~\ref{fl:cor:lower}]
By Lemma~\ref{fl:lem:decoupling}, $C\ge\frac1N\sum_i J_i(T_i)-\lambda u$, where $J_i$ is $J$ for input $i$. Each
$T_i$ is an $(\cF^i_n)$-stopping time, so $J_i(T_i)\ge v_{\mathrm K}(\lambda)$ by Lemma~\ref{fl:lem:loss} (if
$\E\,T_i=\infty$ the bound is trivial); $v_{\mathrm K}$ does not depend on $L_i$.
\end{proof}

\subsection{Known floor}\label{af:sec:known}

\begin{proof}[Proof of Proposition~\ref{fl:prop:known}]
\emph{Uniform allocation.} We have
\[
  \P(g_u>x)=(1-F(x/a))^u,\qquad \E\,g_u=\int_0^\infty\P(g_u>x)\,dx .
\]
Substitute $x=a\,s\,(c\,u)^{-1/\beta}$. Then, for every fixed $s$,
\[
  (1-F(x/a))^u\;\to\;\exp(-s^\beta).
\]
To pass to the limit under the integral, use \ref{fl:A1} to choose $y_0>0$ and $c'>0$ with $F(y)\ge c'y^\beta$ on
$(0,y_0]$. Split the range of $x$.
\begin{itemize}
  \item For $x/a\le y_0$ the integrand is bounded by an integrable function of $s$:
        \[
          (1-F(x/a))^u\;\le\;\exp(-u\,c'(x/a)^\beta)\;=\;\exp(-(c'/c)\,s^\beta),
        \]
        so dominated convergence applies on this range.
  \item For $x/a>y_0$ the integrand is at most $(1-F(y_0))^{u-1}\,\P(aW>x)$, and
        \[
          \int(1-F(y_0))^{u-1}\,\P(aW>x)\,dx\;\le\;(1-F(y_0))^{u-1}\,a\,\E\,W,
        \]
        which is exponentially small in $u$ and finite because $\E\,W<\infty$.
\end{itemize}
Hence
\[
  \frac{\E\,g_u}{a\,(c\,u)^{-1/\beta}}\;\longrightarrow\;\int_0^\infty e^{-s^\beta}ds\;=\;\Gamma\!\Bigl(1+\frac1\beta\Bigr).
\]

\emph{Lower bound for $\VK$.} Use Corollary~\ref{fl:cor:lower}. For $\lambda<r(\infty)$ let
$t=t_\lambda$ solve $r(t)=\lambda$. Then $\tau_{\mathrm K}$ is the first $j$ with $aW_j\le t$, so
$\E\,\tau_{\mathrm K}=1/q(t)$, the gap at $\tau_{\mathrm K}$ has the law of $aW$ given $aW\le t$, and
\[
  v_{\mathrm K}(\lambda)\;=\;m(t)+\frac{\lambda}{q(t)} .
\]
By~\eqref{fl:eq:A1cons}, as $t\to0$,
\begin{align*}
  m(t)&\sim\frac{\beta t}{\beta+1},\qquad
  \frac{\lambda}{q(t)}=\frac{r(t)}{q(t)}\sim\frac{t}{\beta+1},
  \qquad\text{so}\qquad v_{\mathrm K}(\lambda)=t\,(1+o(1)).
\end{align*}
Take $t=\tstar$. Then $\lambda\,u=r(\tstar)\,u\sim\tstar/(\beta+1)$, and therefore
\[
  \VK(u)\;\ge\;\tstar\,(1+o(1))-\frac{\tstar}{\beta+1}\,(1+o(1))\;=\;\frac{\beta}{\beta+1}\,\tstar\,(1+o(1)).
\]

\emph{Upper bound for $\VK$.} Consider the policy ``draw input $i$ until $aW_{i,j}\le t$'', with $t$ chosen so
that $1/q(t)=u$ (possible for large $u$ because $F$ is continuous). Then
\begin{align*}
  \E\,T_i&=u, & \text{cost}&=m(t)\sim\frac{\beta}{\beta+1}\,t, & t&\sim\tstar && \text{(by~\eqref{fl:eq:A1cons})}.
\end{align*}
\end{proof}

\begin{remark}[Exact form]\label{fl:rem:known-exact}
By~\eqref{fl:eq:m}, \emph{exactly},
\[
  v_{\mathrm K}(\lambda)\;=\;m(t_\lambda)+r(t_\lambda)/q(t_\lambda)\;=\;t_\lambda .
\]
Take $q(t_u)=1/u$ (continuous $F$, $u>1$) and $\lambda=r(t_u)$. Then Corollary~\ref{fl:cor:lower} gives
\[
  \VK(u)\;\ge\;t_u-r(t_u)/q(t_u)\;=\;m(t_u),
\]
attained by the threshold policy of the proof; so $\VK(u)=m(t_u)$ exactly.\end{remark}

\subsection{Imperfect floor estimates}\label{af:sec:imperfect}

\begin{proof}[Proof of Proposition~\ref{fl:prop:imperfect}]
\emph{Draw count and cost for a given $R$.} Fix $R\ge\zeta$ with $R+Z>0$ almost surely and consider
$\mathrm{PLUG}(R\,\tstar)$ on one input. Since $Z$ is independent of the tape, conditionally on $Z$ the gaps of
the input are i.i.d.\ with the law of $aW$, and the rule stops at the first gap that is at most
\[
  \theta=(R+Z)\,\tstar\in(0,a\,x_0].
\]
Hence $T$ is geometric with success probability
\[
  q(\theta)=c\,(\theta/a)^{\beta}=(R+Z)^{\beta}/u\in(0,1],
\]
and the final gap has density proportional to $x^{\beta-1}$ on $(0,\theta)$, with mean $\beta\theta/(\beta+1)$.
Therefore
\[
  \E\,T=u\,\Omega(R),\qquad C=\frac{\beta}{\beta+1}\,\tstar\,(R+b).
\]

\emph{The best feasible $R$.} The cost is increasing in $R$ and $\E\,T$ is decreasing in $R$, and for $R<\zeta$
the rule fails to stop with positive probability. So the best feasible $R$ is the smallest $R\ge\zeta$ with
$\Omega(R)\le1$, which is $R^{*}$ once $R^{*}$ is shown to be well defined.

\emph{Properties of $\Omega$.} The function $\Omega$
\begin{itemize}
  \item is finite on $(\zeta,\infty)$, because $R+Z\ge R-\zeta>0$;
  \item is continuous, by dominated convergence on $[R_1,\infty)$ for every $R_1>\zeta$;
  \item is strictly decreasing;
  \item satisfies $\Omega(R)\le(R-\zeta)^{-\beta}\to0$ as $R\to\infty$;
  \item increases to $\E\,(\zeta+Z)^{-\beta}$ as $R$ decreases to $\zeta$, by monotone convergence.
\end{itemize}
So $R^{*}$ is well defined. If $R^{*}=\zeta$ then $\Omega(\zeta)<\infty$, hence $\P(Z=-\zeta)=0$ and $R^{*}+Z>0$
almost surely. This gives $T_i\ge1$, $T_i<\infty$ almost surely, and the formula for $\E\,T_i$:
\[
  \E\,T_i=\begin{cases}
    u\,\Omega(R^{*})=u, & \Omega(\zeta)>1,\\
    u\,\Omega(\zeta), & \Omega(\zeta)\le1.
  \end{cases}
\]

\emph{The ratio is at least one.} For every $R$,
\begin{align*}
  \Omega(R)\;\ge\;(R+b)^{-\beta}
  &&\text{(Jensen; $x\mapsto x^{-\beta}$ convex on $(0,\infty)$)},
\end{align*}
strictly unless $Z$ is constant. We consider the cases.
\begin{itemize}
  \item If $\Omega(R^{*})=1$, this gives $R^{*}+b\ge1$.
  \item If $\Omega(\zeta)<1$, then $(\zeta+b)^{-\beta}\le\Omega(\zeta)<1$, so $R^{*}+b=\zeta+b>1$.
  \item If $\zeta+b\le1$, then $\Omega(\zeta)\ge(\zeta+b)^{-\beta}\ge1$, strictly for non-constant $Z$, and
        $\Omega(\zeta)=\infty$ for constant $Z$; this proves the second sufficient condition.
\end{itemize}
The first sufficient condition is immediate, because an atom at $-\zeta$ makes $\Omega(\zeta)=\infty$.

\emph{The benchmark.} By Remark~\ref{fl:rem:known-exact}, $\VK(u)=m(t_u)$ with $q(t_u)=1/u$. Under the exact
power law this gives
\[
  t_u=\tstar,\qquad \VK(u)=\beta\,\tstar/(\beta+1),
\]
which is valid because
\[
  \tstar\;\le\;\bigl(R^{*}+\operatorname*{ess\,sup}Z\bigr)\tstar\;\le\;a\,x_0
  \qquad\text{(note that $R^{*}+\operatorname*{ess\,sup}Z\ge R^{*}+b\ge1$)}.
\]
Hence $C=\rho_F(\nu)\,\VK(u)$ exactly.

\emph{Part \ref{fl:F:a}.} We have
\[
  \Omega_\nu(R)=\E\bigl((R+b)+(Z-b)\bigr)^{-\beta},\qquad \zeta+b=-\operatorname*{ess\,inf}(Z-b),
\]
so $R^{*}+b$ is a functional of the law of $Z-b$.

\emph{Part \ref{fl:F:b}.} By~\ref{fl:F:a} we may take $b=0$, so that $|Z|\le\delta_Z<1$; write
$\sigma_Z^2=\Var Z$ and $m_3=\E\,|Z|^3$. Then $\zeta\le\delta_Z<1$, so $\Omega(\zeta)>1$ and $R=R^{*}\ge1$
solves $\Omega(R)=1$. For $|x|\le\delta_Z$,
\[
  |(1+x)^{-\beta}-1+\beta x-\tfrac12\beta(\beta+1)x^2|\;\le\;C_1(\beta,\delta_Z)|x|^3 .
\]
Putting $x=Z/R$ in $R^{\beta}=\E\,(1+Z/R)^{-\beta}$ gives
\[
  R^{\beta}=1+\beta(\beta+1)\sigma_Z^2/(2R^2)+\mathrm{rem},\qquad |\mathrm{rem}|\le C_1m_3 .
\]
Put $R=1+d$ with $d\ge0$. First,
\[
  (1+d)^{\beta}-1\;\le\;\tfrac12\beta(\beta+1)\,\sigma_Z^2+C_1m_3
  \quad\Longrightarrow\quad d\;\le\;C_2\,(\sigma_Z^2+m_3)
\]
(and $d$ is bounded because $\sigma_Z^2\le\delta_Z^2$). Then
\[
  \beta\,d+O(d^2)\;=\;\tfrac12\beta(\beta+1)\,\sigma_Z^2+O(\sigma_Z^2\,d)+O(m_3),
\]
so
\[
  d=\tfrac12(\beta+1)\,\sigma_Z^2+O(\sigma_Z^4+m_3),\qquad
  \sigma_Z^4\le\delta_Z\,\sigma_Z^3\le\delta_Z\,m_3\quad\text{(Lyapunov's inequality)}.
\]

\emph{Part \ref{fl:F:c}.} This follows from the formula for $C$ and the asymptotics of $\Vunif$ in
Proposition~\ref{fl:prop:known}.
\end{proof}

\begin{remark}[Modelling and counterexamples]\label{fl:rem:imperfect}
The error of the estimate is assumed to scale like $\tstar\sim u^{-1/\beta}$. An estimate of fixed accuracy has a
$Z$-scale that grows with $u$, and then $\rho_F\to\infty$. The definition of $R^{*}$ cannot be simplified:
\begin{itemize}
  \item a positive bias makes the root negative ($Z\sim U(1.5,2.5)$, $\beta=1.667$: $R^{*}=-0.894$);
  \item the root need not exist ($\beta=0.5$, $Z\sim U(-3,3)$: $\Omega(\zeta+)=0.816$, so that $R^{*}=\zeta$,
        $\E\,T=0.816\,u$ and $\rho_F=3$; simulated $0.815$ and $2.997$).
\end{itemize}
The proposition gives the cost of one rule; nothing is claimed about the optimal use of an imperfect estimate.
\end{remark}

\subsection{The guarded rule}\label{af:sec:guarded}

Figure~\ref{fig:floorerror} (Section~\ref{sec:floor}) shows the error tolerance of the known-floor rule.

\begin{proof}[Proof of Proposition~\ref{fl:prop:guarded}]
\emph{Part \ref{fl:G:rob}.} Since $u$ is an integer, $n_1\le u$, so the guided phase has a nonnegative allowance.
On every path the total number of draws is at most
\[
  Nn_1+N(u-n_1)\;=\;Nu .
\]
The guided phase can only add draws, and the first $n_1$ draws of each tape are not chosen by anybody. Hence, on
every path,
\[
  T_i\ge n_1\qquad\text{and}\qquad g_{i,T_i}\le g_{i,n_1}.
\]
Taking expectations, whatever the estimates, the threshold and the order rule,
\[
  C\;\le\;\E\,g_{1,n_1}\;=\;\Vunif(n_1).
\]
The asymptotic factor follows from Proposition~\ref{fl:prop:known}, since $n_1/u\to1-\gamma$.

\emph{Part \ref{fl:G:con}: demand.} Write
\[
  x'=x(\gamma)\,(1+\xi)^{\beta},\qquad\text{so that}\qquad s=x'^{1/\beta}\,\tstar .
\]
Let $u\ge u_0(\gamma,\xi)$ be so large that $s\le a\,x_0$ and that the margin below holds; this is fixed before
$N\to\infty$. Then
\[
  q:=q(s)\;=\;c\,(s/a)^{\beta}\;=\;x'/u .
\]
For input $i$ let $H_i$ be the first $j$ with $g_{i,j}\le s$, a geometric time with success probability $q$, and let
\[
  D_i=\pos{H_i-n_1}
\]
be the number of guided draws that input $i$ demands. Because $\hat L_i=L_i$, the $D_i$ are i.i.d.\ functionals of
the separate tapes. Inputs whose uniform-phase minimum is at most $s$ have $D_i=0$, and
\[
  \E\,D_1\;=\;\sum_{k\ge1}\P(H_1\ge n_1+k)\;=\;\frac{(1-q)^{n_1}}{q} .
\]
As $u\to\infty$, $(1-x'/u)^{n_1}\to e^{-(1-\gamma)x'}$. Hence $\E\,D_1/u\to h(x')$ with
\[
  h(x)=e^{-(1-\gamma)x}/x .
\]

\emph{The root and the margin.} The function
\[
  \psi(x)=e^{-(1-\gamma)x}-\gamma x
\]
has $\psi(0)=1$, is strictly decreasing and tends to $-\infty$. So~\eqref{fl:eq:xgamma} has a unique positive root
$x(\gamma)$. The function $h$ is strictly decreasing and $h(x(\gamma))=\gamma$, so
\[
  x'>x(\gamma)\;\Longrightarrow\;h(x')<\gamma\quad\text{strictly}.
\]
The allowance per input is $u-n_1$, and $(u-n_1)/u\to\gamma$. Hence there is $\eta=\eta(\gamma,\xi)>0$ such that,
for $u\ge u_0(\gamma,\xi)$,
\[
  \E\,D_1\;\le\;(u-n_1)-\eta\,u .
\]

\emph{The overflow event.} Let $B_N=\bigl\{\sum_{i\le N}D_i>N(u-n_1)\bigr\}$. Then
\begin{align*}
  \Var D_1 &\le \E\,H_1^2\;\le\;2/q^2\;=\;2u^2/x'^2,\\
  \P(B_N)  &\le 2/(x'^2\eta^2N) && \text{(Chebyshev)}.
\end{align*}

\emph{Cost for $N\to\infty$.} Off $B_N$ every demand is met whatever the order, and input $i$ ends with the gap
\[
  G_i:=g_{i,\max(H_i,n_1)} .
\]
On $B_N$ the cost is at most $\bar G_N:=\frac1N\sum_{i\le N}g_{i,n_1}$ by part~\ref{fl:G:rob}. Since
$0\le G_i\le g_{i,n_1}$,
\begin{align*}
  \E\,G_1-\E\Bigl[\frac1N\sum_iG_i;B_N^c\Bigr] &\in \bigl[0,\E[\bar G_N\ind{B_N}]\bigr],\\
  \E[\text{cost};B_N] &\le \E[\bar G_N\ind{B_N}].
\end{align*}
For fixed $u$ the family $(\bar G_N)_N$ consists of averages of i.i.d.\ integrable variables and is therefore
uniformly integrable. Since $\P(B_N)\to0$,
\[
  \E[\bar G_N\ind{B_N}]\to0 .
\]
Only $\E\,W<\infty$ is used. Hence $\lim_{N\to\infty}C=\E\,G_1$.

\emph{The limit $u\to\infty$.} There are two cases.
\begin{itemize}
  \item If the uniform-phase minimum $g_{1,n_1}$ is at most $s$, then $G_1=g_{1,n_1}$.
  \item Otherwise $G_1$ is the first gap that is at most $s$. It has the law of $aW$ given $aW\le s$, is independent
        of $H_1$, and has mean $\beta s/(\beta+1)$ under the exact power law.
\end{itemize}
Therefore
\[
  \frac{\E\,G_1}{\tstar}\;=\;\int_0^{s/\tstar}z\;d\,\P\bigl(g_{1,n_1}/\tstar\le z\bigr)
     +\P\bigl(g_{1,n_1}>s\bigr)\,\frac{\beta}{\beta+1}\,\frac{s}{\tstar},
\]
and, uniformly for $z$ in compact sets,
\[
  \P(g_{1,n_1}>z\,\tstar)\;=\;(1-z^{\beta}/u)^{n_1}\;\to\;e^{-(1-\gamma)z^{\beta}} .
\]
Since $s/\tstar=x'^{1/\beta}$ does not depend on $u$, the right-hand side converges to the
expression~\eqref{fl:eq:kgamma} evaluated at $x'$ in place of $x(\gamma)$.

\emph{The limit $\xi\to0$ and the end points.} The expression~\eqref{fl:eq:kgamma} is continuous in $x$, and
$x'\to x(\gamma)$ as $\xi\to0$; this gives $k(\gamma)$. The root $x(\gamma)$ is continuous in $\gamma$, hence so
is $k$. At the end points:
\begin{itemize}
  \item As $\gamma\to1$: $x(\gamma)\to1$, the integral tends to $0$ and the second term tends to $\beta/(\beta+1)$.
  \item As $\gamma\to0$: $x(\gamma)\sim\log(1/\gamma)\to\infty$, and the integral tends to
        \[
          \int_0^\infty z\,d(1-e^{-z^{\beta}})\;=\;\Gamma(1+1/\beta).
        \]
        By~\eqref{fl:eq:xgamma} the second term equals $\gamma\,x^{1+1/\beta}\beta/(\beta+1)\to0$.
\end{itemize}
\end{proof}

%% file: appendix/s_app_unif.tex
\section{Uniform outcomes}\label{app:unif}

\begin{corollary}[Uniform outcomes]\label{fl:cor:unif}
Let $W\sim\mathrm{Uniform}(0,1)$ and let all inputs have scale $a$. For every $N\ge1$,
\[
  \VK(u)=\frac{a}{2u}\ (u\ge1),\qquad
  \VU(u)=\Phi(u)=\frac{2a}{3u}\ (u\ge2),\qquad
  \Vunif(u)=\frac{a}{u+1}\ (u\ \text{integer}),
\]
and $\VU(u)=a\bigl(\tfrac12-\tfrac{u-1}6\bigr)$ for $1\le u\le2$. Hence $\VU/\VK=4/3$ exactly for $u\ge2$. The ceiling
is attained by the rule that stops an input as soon as $w_n=a-(\max_{j\le n}Y_j-\min_{j\le n}Y_j)\le w^*=2a/u$.
\end{corollary}

\begin{proof}
Take $a=1$. \emph{Known floor.} At gap $g\le1$ one more draw lowers the expected gap by $\E(g-U)^+=g^2/2$, which
increases with $g$, and the gap never increases; the problem is monotone (Chow, Robbins and Siegmund, 1971), so the
threshold rule ``stop when $g\le t$'' is optimal at each price. It needs $1/t$ draws on average and ends with a gap
uniform on $[0,t]$, so its cost is $t/2$ at budget $1/t$. \emph{Uniform allocation}: the minimum of $u$ uniforms has
mean $1/(u+1)$.

\emph{No floor information.} For identical laws $\VU=\Phi=\varphi$ (Remark~\ref{af:rem:identical}), the least expected
gap of an equivariant stopping rule with $\E\,\sigma\le u$. An equivariant rule is a stopping time of the filtration
$\mathcal E_n=\sigma(U,D_2,\dots,D_n)$, $D_j=Y_j-Y_1$, with $U$ independent of the draws.

\emph{Conditional law of the gap (Pitman's form).} Fix $L$ and put $X_j=Y_j-L$, i.i.d.\ uniform on $[0,1]$. The map
$(x_1,\dots,x_n)\mapsto(x_1,d_2,\dots,d_n)$, $d_j=x_j-x_1$, has unit Jacobian, so the conditional density of $X_1$
given $D_2,\dots,D_n$ (and $U$) is proportional to $\prod_{j\le n}\ind{0\le x+d_j\le1}$, with $d_1=0$. This is the
posterior of $Y_1-L$ under a flat prior on $L$ (Pitman, 1939), here obtained as an ordinary conditional law at each
fixed $L$, so no improper prior is used. After $n$ draws with minimum $m$ and maximum $M$ it makes $X_1$ uniform on
an interval of width $w_n=1-(M-m)$, so the gap $g_n=m-L$, which is $X_1$ plus a function of the differences, is
uniform on $[0,w_n]$ and $\E[g_n\mid\mathcal E_n]=w_n/2$. Since $0\le g_n\le1$ and $\E\,\sigma<\infty$, Tonelli gives
$\E\,g_\sigma=\sum_n\E[\ind{\sigma=n}\,w_n/2]$ for every $(\mathcal E_n)$-stopping time $\sigma$, at every $L$. So
the problem is to stop the process $(w_n)$, which is a function of the differences, at cost
$\E[w_\sigma/2+\lambda\sigma]$. The next draw falls below $m$ with probability $w/2$; then $(L,Y)$ is uniform on
$\{M-1\le L\le Y\le m\}$ and the new width $Y-(M-1)$ has density $2y/w^2$ on $[0,w]$. By symmetry the same holds above
$M$. Otherwise $w$ is unchanged. So continuing lowers the expected gap by
\[
  \frac w2-\Bigl[(1-w)\frac w2+w\cdot\frac{w}{3}\Bigr]=\frac{w^2}{6},
\]
which increases with $w$, while $w$ never increases.

\emph{Optimality of the threshold rule (monotone case).} We verify it directly, by the argument of
Lemma~\ref{fl:lem:loss} with $r(g_j)$ replaced by $w_j^2/6$. By the computation above,
$\E[w_j/2-w_{j+1}/2\mid\mathcal E_j]=w_j^2/6$. For an $(\mathcal E_n)$-stopping time $\sigma\ge1$ with
$\E\,\sigma<\infty$, telescoping the bounded sequence $w_{\sigma\wedge n}/2$ and letting $n\to\infty$ (dominated
convergence, $0\le w_n\le1$) gives
\[
  \E\Bigl[\frac{w_\sigma}2+\lambda\sigma\Bigr]=\frac12+\lambda+\E\sum_{j\ge1}\ind{j<\sigma}\Bigl(\lambda-\frac{w_j^2}6\Bigr),
\]
both sums of positive and negative parts being finite since $\E\,\sigma<\infty$. Because $w_j$ is nonincreasing in
$j$, the rule $\sigma^*=\inf\{j\ge1:w_j^2/6\le\lambda\}$ has $\{j<\sigma^*\}=\{w_j^2/6>\lambda\}$, so it keeps exactly
the negative terms and minimises the right side; a rule with $\E\,\sigma=\infty$ has infinite cost. Hence
``stop when $w\le w^*$'' is optimal at the price $\lambda=w^{*2}/6$, and $\varphi$ follows from these prices by
Fact~\ref{af:F2}.

\emph{Its budget and cost, for $w^*\in(0,1)$.} Let $N(w)$ be the expected number of further draws from width $w$, so
$N=0$ on $(0,w^*]$ and, for $w>w^*$, $N(w)=1/w+\int_{w^*}^{w}N(y)\,2y\,dy/w^2$. The function $N(w)=2/w^*-1/w$ solves
this Volterra equation, whose solution is unique:
\[
  \frac1w+\frac{1}{w^2}\Bigl[\frac{2}{w^*}(w^2-w^{*2})-2(w-w^*)\Bigr]=\frac2{w^*}-\frac1w .
\]
The first draw leaves $w=1$, so $\E\,\sigma=1+N(1)=2/w^*$. Similarly the expected final gap $G(w)$ satisfies $G=w/2$
on $(0,w^*]$ and $G(w)=\int_0^wG(y)\,2y\,dy/w^2$ above, solved by the constant $G=w^*/3$:
$\bigl[w^{*3}/3+(w^*/3)(w^2-w^{*2})\bigr]/w^2=w^*/3$. With $w^*=2/u$ the cost is $2/(3u)$ for $u>2$, and $u=2$ is
the limit $w^*\to1^-$. For $1\le u\le2$ mixing the one-draw rule (cost $1/2$) with the rule at $u=2$ gives the chord;
its slope $-1/6$ equals the derivative of $2/(3u)$ at $u=2$, so $\varphi$ is convex.
\end{proof}

The closest precedent is Samuels (1981), who found minimax stopping rules for a uniform law with unknown location and
scale by invariance, as formal Bayes rules under an improper prior, for a fixed horizon without recall; there the
expected-quantile risk is about $3.478/n$, against $2/n$ for a known law. Here the scale is known, recall is allowed and
the budget is shared; the exponential case (Corollary~\ref{fl:prop:exp}) has the same exponent and ratio $2$.

%% file: appendix/s_app_chord.tex
\section{Exponential outcomes: the frontier is the chord of \texorpdfstring{$1/k$}{1/k}}\label{app:chord}\label{af:sec:ceil-chord}

For real $v\ge1$ let $k=\lfloor v\rfloor$ and
\[
  \chi(v)\;=\;\frac{k+1-v}{k}+\frac{v-k}{k+1},
\]
the linear interpolation of $k\mapsto1/k$. Since $1/k-1/(k+1)=1/(k(k+1))$ is decreasing in $k$, the sequence $1/k$ is
convex, so $\chi$ is convex and nonincreasing on $[1,\infty)$, and $\chi(k)=1/k$ at integers.

\begin{proposition}[Chord frontier for exponential outcomes]\label{af:prop:chord}
Let $W\sim\mathrm{Exp}(1)$. Then $\varphi(v)=\chi(v)$ for every real $v\ge1$. Consequently
$E(v)=1-v\,\chi(v)\le0$ for $\beta=1$, with equality if and only if $v$ is an integer, and $\bar E=0$.
\end{proposition}

\begin{proof}
Fix $n$ and let $M_n=\min_{j\le n}W_j$, which is exponential with mean $1/n$. By the memorylessness of the exponential
law (the R\'enyi representation of exponential order statistics), $M_n$ is independent of the excess vector
$(W_j-M_n)_{j\le n}$. For $2\le j\le n$, $Z_j=(W_j-M_n)-(W_1-M_n)$ is a function of that vector, and $U$ is independent
of $W$. Hence $M_n$ is independent of $(U,Z_2,\dots,Z_n)$, and so of the event $\{\sigma=n\}$ for every equivariant
$\sigma$ (equivalently, Basu's theorem; Remark~\ref{fl:rem:exp-scope}).

Let $\sigma$ be equivariant with $\E\,\sigma\le v<\infty$, so $\sigma<\infty$ almost surely. Then
\[
  \E\min_{j\le\sigma}W_j\;=\;\sum_{n\ge1}\E\bigl[M_n;\ \sigma=n\bigr]\;=\;\sum_{n\ge1}\frac1n\,\P(\sigma=n)\;=\;\E\Bigl[\frac1\sigma\Bigr].
\]
Since $\sigma$ is integer-valued, $\E[1/\sigma]=\E\,\chi(\sigma)\ge\chi(\E\,\sigma)\ge\chi(v)$ by Jensen's inequality and
monotonicity of $\chi$. So $\varphi(v)\ge\chi(v)$. Conversely, the rule that draws $k$ or $k+1$ values, chosen by $U$
with probabilities $k+1-v$ and $v-k$, is equivariant, has $\E\,\sigma=v$ and $\E[1/\sigma]=\chi(v)$. Hence
$\varphi=\chi$.

For $\beta=1$, $C_W=\Gamma(2)=1$, so $E(v)=1-\chi(v)/v^{-1}=1-v\,\chi(v)$. Since $1/x$ is strictly convex, its chord lies
strictly above it between consecutive integers: $\chi(v)>1/v$ for non-integer $v$, and $\chi(k)=1/k$. Hence $E(v)<0$
at non-integers, $E(v)=0$ at integers, and $\bar E=\sup_vE(v)=E(1)=0$.
\end{proof}

\begin{proof}[Proof of Corollary~\ref{fl:cor:channels}\textup{(iii)}]
The description of $\varphi$ and $\bar E=0$ are Proposition~\ref{af:prop:chord}. With $\bar E=0$, part~(i) gives
$G^*\le G_{\mathrm{het}}$. Here $C_W=1$, $\varphi_i=a_i\chi$, $n_i^*=uN\sqrt{a_i}/\sum_j\sqrt{a_j}$, and
$\mathrm{STAT}^*=\frac1N\sum_ia_i/n_i^*$ by Lemma~\ref{af:lem:static}.

\emph{If.} If every $n_i^*$ is an integer, then $n_i^*\ge1$ because $n_i^*>0$, and $E(n_i^*)=0$ for every $i$ by
Proposition~\ref{af:prop:chord}. So $E_{\mathrm{lo}}=0$ and part~(ii) gives $1-G^*\le1-G_{\mathrm{het}}$; with part~(i), $G^*=G_{\mathrm{het}}$.

\emph{Only if.} Let $u^{\mathrm{opt}}\in K_u$ be a minimiser of $\Phi(u)$ (Fact~\ref{af:F4}). Then
\[
  \Phi(u)-\mathrm{STAT}^*
  \;=\;\frac1N\sum_ia_i\Bigl[\chi(u_i^{\mathrm{opt}})-\frac1{u_i^{\mathrm{opt}}}\Bigr]
  \;+\;\Bigl[\frac1N\sum_i\frac{a_i}{u_i^{\mathrm{opt}}}-\mathrm{STAT}^*\Bigr].
\]
The first bracket is nonnegative because $\chi(x)\ge1/x$, and the second because $u^{\mathrm{opt}}$ is feasible for
$\mathrm{STAT}^*$. Suppose $G^*=G_{\mathrm{het}}$, i.e.\ $\Phi(u)=\mathrm{STAT}^*$ (Theorem~\ref{af:thm:ceilfull}\ref{af:ceil:e} and
Lemma~\ref{af:lem:static}). Then the second bracket vanishes, so $u^{\mathrm{opt}}=n^*$ by the uniqueness in
Lemma~\ref{af:lem:static}; in particular $n_i^*\ge1$ for every $i$, since $u^{\mathrm{opt}}\in K_u$. Then the first
bracket vanishes, so $\chi(n_i^*)=1/n_i^*$ for every $i$, which by strict convexity of $1/x$ means that every $n_i^*$ is
an integer. Hence, if some $n_i^*$ is not an integer (including the case $n_i^*<1$), then $\Phi(u)>\mathrm{STAT}^*$
and $G^*<G_{\mathrm{het}}$.
\end{proof}

For $\beta\ne1$ the size of $\bar E$ is not determined here.

\begin{proof}[Proof of Corollary~\ref{fl:prop:exp}]
Let $F_i=\mathrm{law}(a_iW)$ with $W\sim\mathrm{Exp}(1)$ (the equal-scale statement is the case $a_i=a$). By
Fact~\ref{af:F3} and Proposition~\ref{af:prop:chord}, $\varphi_i=a_i\chi$.

\emph{$u=1$.} The budget~\eqref{fl:eq:budget} and $T_i\ge1$ force $T_i=1$ almost surely, so every policy costs
$\frac1N\sum_ia_i\,\E\,W=\frac1N\sum_ia_i$, which is the value of the minimum in the statement (its only feasible point
is $n_i=1$) and equals $a/u$ when $a_i=a$.

\emph{$u>1$.} By Theorem~\ref{af:thm:ceilfull}\ref{af:ceil:d}, $\VU(u)=\Phi(u)=\inf_{K_u}\frac1N\sum_ia_i\chi(u_i)$,
and every floor-free policy with~\eqref{fl:eq:budget} has $\sup_LC(\pi;L)\ge\Phi(u)$. Since $\chi(x)\ge1/x$ (the chord
of the convex function $1/x$ lies above it), $\Phi(u)\ge S:=\min_{K_u}\frac1N\sum_ia_i/u_i$, the minimum in the
statement (attained, because $K_u$ is compact and the function is continuous). If a minimiser $n$ of $S$ is integer,
then $\chi(n_i)=1/n_i$ and $\Phi(u)\le\frac1N\sum_ia_i\chi(n_i)=S$, so $\VU(u)=S$; it is attained by the static
allocation $T_i=n_i$ (deterministic, hence equivariant), whose cost $\frac1N\sum_ia_i/n_i$ does not depend on $L$. By
Lemma~\ref{af:lem:static} with $\alpha=1$, $p=1/2$, the minimiser is $n_i\propto\sqrt{a_i}$ when no constraint
$n_i\ge1$ binds.

\emph{Identical scales.} If $a_i=a$ and $u$ is an integer, Remark~\ref{af:rem:identical} gives
$\Phi(u)=a\chi(u)=a/u$, so $\sup_LC(\pi;L)\ge a/u$ for every floor-free policy with~\eqref{fl:eq:budget}, and uniform
allocation attains $\Vunif(u)=a\,\E\min(W_1,\dots,W_u)=a/u$ for every $L$. Finally $\VK(u)\sim a/(2u)$ is
Proposition~\ref{fl:prop:known} with $\beta=1$, $c=1$.
\end{proof}
\begin{remark}[Credit]\label{fl:rem:exp-credit}
Corollary~\ref{fl:prop:exp} is a short corollary of classical facts: the independence of the minimum and the
spacings of an exponential sample (Basu, 1955; the R\'enyi representation), the fixed-sample-size principle, and the
Hunt--Stein theorem. The closest precedent is Samuels (1981, Theorem 4.1): for the uniform location-scale family in
the best-choice problem the minimax rule uses only relative ranks, and his formal-Bayes characterisation under the
invariant prior is the closest analogue of the diffuse-prior argument used here. Per input the statement is the classical fixed-sample-size optimality for an exponential location, which we take
as known (Kiefer, 1957, treats the sequential exponential-location case); what we did not find in the stopping,
selection or sequential-estimation literature is the statement for many inputs sharing one budget.
\end{remark}

%% file: appendix/s_app_scale.tex
\section{What the policy needs to know}\label{app:scale}\label{app:scale-knowless}

The lower bounds of Section~\ref{fl:sec:ceiling} allow the policy to know every law and scale. This appendix records
which results survive when the policy does not know the shape or the scale of the laws.

\begin{remark}[Knowing less cannot help]\label{fl:rem:knowless}
Let $\mathcal P$ be a class of law vectors $(F_i)$ that the policy does not know. Such a policy is a fixed measurable
rule in its randomisation $\Xi$ and its observations. At each fixed true $(F_i)\in\mathcal P$ it is therefore a
floor-free policy in the sense of Appendix~\ref{af:sec:ceiling}, which may know $(F_i)$ but need not. If its budget,
(B-ex) or (B-as), holds for every $L$ at that true $(F_i)$, then (B-ex-$Q_R$) holds there, and
Theorem~\ref{af:thm:ceilfull}\ref{af:ceil:a} and~\ref{af:ceil:d} give, at every $(F_i)\in\mathcal P$,
\[
  \sup_LC(\pi;L)\;\ge\;\Phi_{(F_i)}(u),
\]
where $\Phi_{(F_i)}$ is the ceiling computed from the true laws. The same per-law argument applies to every lower bound
proved by decoupling under the expected budget: Corollary~\ref{fl:prop:exp}, and
the lower bounds of the companion paper (\CompanionCite). Where such a bound carries a constant or a threshold budget
that depends on the law, the transfer gives it at each true law separately; the per-law bounds therefore give no
uniformity over the class $\mathcal P$.

The budget must hold at each true law. If it held only on average over a prior on $\mathcal P$ (Bayesian over laws),
the policy could shift budget between laws and the per-law bound fails; only an averaged bound of the form
$\E_F\,\Phi_F(u(F))$ with $\E\,u(F)\le u$ survives.

Table~\ref{tab:knowless} lists which results hold without a known shape or scale, with the budget holding at each
true law throughout. The observation is not new: the paragraph ``Why the worst case over floors'' in
Section~\ref{fl:sec:ceiling} states that knowing the laws only helps the policy and that only attainment uses them, and
Corollary~\ref{fl:cor:channels}(i) states that its bound covers policies that do not know the scales, provided their
budget holds for every floor vector at the true scales. The remark collects these statements and extends them to the
shape.
\end{remark}

\begin{table}[ht]
\centering\small
\newcolumntype{Q}[1]{>{\raggedright\arraybackslash}p{#1}}
\caption{Which results hold when the policy does not know the shape or the scale of the laws (the budget holds at each
true law throughout).}\label{tab:knowless}
\begin{tabular}{@{}Q{5.6cm}Q{9.4cm}@{}}
\toprule
Result & Holds without known shape or scale? \\
\midrule
ceiling lower bound (Theorem~\ref{af:thm:ceilfull}\ref{af:ceil:a},\ref{af:ceil:d}); lower bound of
Corollary~\ref{fl:prop:exp} & yes \\\addlinespace[2pt]
exponential outcomes: uniform allocation attains the value & identical scales, integer $u$: yes. Heterogeneous scales:
the lower bound $\min_{K_u}\frac1N\sum_ia_i/u_i$ holds (Corollary~\ref{fl:prop:exp}), equal to $(\frac1N\sum_i\sqrt{a_i})^2/u$ when no constraint $n_i\ge1$ binds; its attainment uses the static
split $n_i\propto\sqrt{a_i}$, which uses the $a_i$, and only when the minimiser is integer; uniform allocation costs
$\frac1N\sum_ia_i/u>(\frac1N\sum_i\sqrt{a_i})^2/u$ unless the $a_i$ are equal; attainment by a scale-free policy is
open \\\addlinespace[2pt]
ceiling attainment in general (Theorem~\ref{af:thm:ceilfull}\ref{af:ceil:c}); the ratio $4/3$ for uniform outcomes
(Corollary~\ref{fl:cor:unif}) & no (part~\ref{af:ceil:c} picks $u_i$ and $\sigma_i$ from $F_i$; the width rule of
Corollary~\ref{fl:cor:unif} uses the scale $a$) \\\addlinespace[2pt]
realised-budget asymptotics (Corollary~\ref{af:cor:realised}) & no (its policy is built from
Theorem~\ref{af:thm:ceilfull}\ref{af:ceil:c}) \\\addlinespace[2pt]
guarded rule, safety (Proposition~\ref{fl:prop:guarded}\ref{fl:G:rob}) & yes: $\mathsf P_\gamma$ uses only $\gamma$, $u$,
$s$ and $\hat L_i$; the safety bound needs only $\E\,W<\infty$ and holds for every $s$; the limit
$(1-\gamma)^{-1/\beta}$ is a property of $F$ and is not used by the rule \\\addlinespace[2pt]
guarded rule, consistency (Proposition~\ref{fl:prop:guarded}\ref{fl:G:con}) & no (uses $s$ of the order of $\tstar$)
\\\addlinespace[2pt]
Proposition~\ref{fl:prop:imperfect} (the plug-in rule at $R^*\tstar$ uses $c$, $\beta$, $a$, $\nu$) & no
\\\addlinespace[2pt]
Corollary~\ref{fl:cor:channels}(i) & yes (stated there) \\\addlinespace[2pt]
Corollary~\ref{fl:cor:channels}(ii), and the equality case of (iii) & no \\\addlinespace[2pt]
Corollary~\ref{af:cor:misspec} (exponent misspecification) & is itself a knowing-less result \\
\bottomrule
\end{tabular}
\end{table}

%% file: appendix/s_app_databaselines.tex
\section{Data and baselines}\label{app:data}
\subsection{Datasets}
\begin{center}\footnotesize\setlength{\tabcolsep}{3.5pt}
\begin{tabular}{@{}p{2.5cm}p{5.6cm}p{2.2cm}p{3.6cm}@{}}
\toprule
group & content & outcome & floor information available\\
\midrule
language-model pass/fail & stored samples on mathematics, code and proof benchmarks, several models; Weaver answers
(Saad-Falcon et al., 2025) graded for correctness & success/failure & verifier; for some, a related model's pass rates as a prior\\
BBOB & 14 functions, 5 instances each, dimension 10, 200 CMA-ES runs of 2000 evaluations & gap to the optimum & exact
optimum\\
CodeContests partial & 140 problems, 200 samples; fraction of tests passed & graded, few levels & full score\\
CVRP & 120 instances (50, 100 or 150 customers; uniform or clustered), 300 PyVRP runs of 200 iterations & integer cost & none; a record of past runs in the
history experiment\\
JSSP & 150 instances of five sizes ($10\times10$ to $20\times15$), 500 local-search runs & integer makespan & as CVRP\\
reward scores & Weaver answers scored by a reward model, 100 samples per question & score in $[0,1]$ & ceiling $1$\\
\bottomrule
\end{tabular}
\end{center}
In all: $27$ language-model pass/fail pools, the CodeContests partial-score pool, $5$ reward-score pools, BBOB, CVRP
and JSSP, that is $36$ datasets; the further TSP, GAP and MIPLIB data of Section~\ref{app:s3} come in addition.
Newly generated data, defined and hashed before generation: BBOB instances 6--10 of the same functions, 60 new CVRP and
50 new JSSP instances, and four synthetic families (known floor; atom plus density; integer lattice; unknown floor).

\subsection{Baselines}
\emph{Round robin with stopping}: the unfinished input with the fewest attempts goes next; an input is finished at a
success, or at the floor or bound when one is given. \emph{Zuo and Zhu}: elimination with at least four attempts.
\emph{Predictor greedy}: attempts in the order of the prior. \emph{AdaBoN}: $75\%$ of the per-input budget uniformly,
then greedy allocation on each input's expected best-of-$j$ curve from a Gaussian kernel density (bandwidth
$\hat\sigma d^{-1/5}$, $256$ Monte Carlo paths); the bound-aware variant clips at the bound. \emph{Successive halving}:
half the per-input budget uniformly, then rounds keeping the half of the inputs with the largest recent improvement, if
the survivors can absorb the remaining budget. \emph{Probe rule}: $m=\min(20,\bud/2)$ probes, then allocation in
proportion to (median $-$ minimum)/median.

No code was available for AdaBoN. Our re-implementation was audited against the paper, an independent strict one gave
the same numbers, and it reproduces the paper's range of batch win rates on smooth unbounded synthetic rewards; settings
were chosen on development data. As published it is below uniform on reward scores, because a Gaussian kernel puts mass
above the ceiling (also with the exponent $+1/5$ printed in the paper).

%% file: appendix/s_app_exp.tex
\section{Experimental details}\label{supp:experiments}\label{app:experiments}
\subsection{Reference policy and the captured share}
The reference is greedy allocation with knowledge of each input's pool distribution. It is not a hindsight oracle.
Cells in which the reference is not better than uniform are omitted.

\subsection{Reproducibility}
Code, scripts and logs are \ifdefined\ARXIV available from the author on request and will be made public on
publication\else available to the editor and referees on request during review and will be released as a replication
package on publication\fi. They comprise the rules (\texttt{tara\_v41.py}), the
runner and analysis scripts (\texttt{confirm\_v41.py}, \texttt{analyze\_v41.py}), the
regime audit and forced-regime replay of Section~\ref{sec:rules} (\texttt{replay\_declared.py}), the frozen S3
predictions and the runs of Section~\ref{app:s3} (\texttt{PREREG\_S3\_declared.md}, \texttt{PREREG\_S3\_llm.md},
\texttt{replay\_declared\_S3.py}, \texttt{replay\_or\_new.py}), and the scripts behind every synthetic check of
Section~\ref{af:sec:numerics}.

\subsection{Further tables}

Table~\ref{tab:history} gives the floor-estimate experiment of Section~\ref{sec:experiments} cell by cell, and
Table~\ref{tab:absolute} the absolute scores behind the reward-score comparison.

\begin{table}[t]\centering\footnotesize\setlength{\tabcolsep}{3.5pt}\renewcommand{\arraystretch}{0.8}
\caption{The theory's rule run literally (plug-in Weibull fit per input, greedy on $\E(b-X)^+$) on BBOB with the
optimum given; captured share with $95\%$ paired input-bootstrap intervals (same method as Table~\ref{tab:graded}).
Predictions in \texttt{PREREG\_rule\_run.md}, written before the code (\texttt{rule\_run.py}); all four real-data
predictions held, the synthetic one failed at $\bud=10,20$. The count index and AdaBoN columns are from the runs of this
experiment; they differ from Table~\ref{tab:graded} only in the AdaBoN cell at S1, $\bud=10$ ($0.23$ against $0.22$).}\label{tab:rulerun}
\begin{tabular}{@{}llrrrcc@{}}\toprule
split & $\bud$ & plug-in rule & count index & AdaBoN & plug-in $-$ count index & plug-in $-$ AdaBoN \\\midrule
S1 & 10 & 0.53 & 0.57 & 0.23 & $[-0.49,\,1.20]$ & $[-0.32,\,0.80]$ \\
   & 20 & 0.48 & 0.44 & 0.30 & $[-0.43,\,1.24]$ & $[-0.14,\,0.57]$ \\
   & 40 & 0.49 & 0.41 & 0.29 & $[-0.48,\,1.62]$ & $[-0.20,\,0.71]$ \\
S2 & 10 & 0.45 & 0.49 & 0.19 & $[-0.94,\,2.15]$ & $[-0.65,\,1.24]$ \\
   & 20 & 0.46 & 0.61 & 0.25 & $[-0.67,\,0.51]$ & $[-0.23,\,0.60]$ \\
   & 40 & 0.59 & 0.73 & 0.25 & $[-0.52,\,0.25]$ & $[-0.07,\,0.65]$ \\\bottomrule
\end{tabular}
\end{table}

\begin{table}[t]\centering\footnotesize\setlength{\tabcolsep}{3.5pt}\renewcommand{\arraystretch}{0.8}\setlength{\defaultaddspace}{1pt}
\resizebox{\linewidth}{!}{\begin{tabular}{@{}llrrrrrrrr@{}}\toprule
 & & & \multicolumn{2}{c}{history floor} & \multicolumn{2}{c}{$3G$ too low} & \multicolumn{2}{c}{$1G$ too high} &  \\
\cmidrule(lr){4-5}\cmidrule(lr){6-7}\cmidrule(lr){8-9}
dataset (split) & $u$ & no floor & guarded & trusted & guarded & trusted & guarded & trusted & uniform, $u/2$ \\
\midrule
CVRP (S1) & 10 & 0.10 & 0.63 & 0.69 & 0.12 & -0.21 & 0.35 & -0.26 & -0.84 \\
 & 20 & 0.00 & 0.50 & 0.61 & -0.02 & -0.41 & 0.26 & -1.25 & -1.11 \\
 & 40 & 0.14 & 0.52 & 0.63 & -0.12 & -0.66 & 0.15 & -2.25 & -0.88 \\
CVRP (S2) & 10 & -0.02 & 0.52 & 0.65 & 0.08 & -0.46 & 0.20 & -0.61 & -1.46 \\
 & 20 & 0.14 & 0.56 & 0.76 & 0.05 & -0.50 & 0.19 & -1.27 & -0.90 \\
 & 40 & 0.10 & 0.53 & 0.69 & -0.08 & -0.44 & 0.21 & -1.89 & -0.73 \\
\addlinespace
JSSP (S1) & 10 & -0.01 & 0.65 & 0.75 & -0.07 & -0.27 & 0.04 & -4.09 & -1.83 \\
 & 20 & -0.04 & 0.64 & 0.73 & -0.07 & -0.35 & 0.05 & -5.36 & -1.40 \\
 & 40 & -0.02 & 0.62 & 0.69 & -0.10 & -0.52 & 0.01 & -7.32 & -1.35 \\
JSSP (S2) & 10 & -0.01 & 0.58 & 0.60 & -0.01 & -0.37 & -0.01 & -4.17 & -1.78 \\
 & 20 & -0.02 & 0.55 & 0.63 & 0.10 & -0.29 & -0.02 & -5.56 & -1.41 \\
 & 40 & 0.00 & 0.43 & 0.48 & -0.05 & -0.29 & -0.01 & -6.15 & -1.24 \\
\addlinespace
\bottomrule\end{tabular}}
\caption{Floor estimates from a record of past runs (the minimum of a disjoint half of each pool; the cost of that record is not charged), exact and with an independent error of $3G$ below or $1G$ above, $G$ being the median over inputs of (median $-$ minimum). ``Guarded'': the guarded rule (floor declared an estimate); ``trusted'': the count index with the same floor declared exact. The last column is uniform allocation with half the budget, the worst case allowed by the guarded-rule proposition of Section~\ref{sec:floor}. Development splits. The trusted arm leaves much of its budget unspent when the floor is too high, which exaggerates its loss. All columns are evaluated on the other half of each pool, so the ``no floor'' column differs from Table~\ref{tab:graded}, which uses whole pools.}\label{tab:history}
\end{table}

\input{appendix/tab_reward}

\begin{table}[t]\centering\footnotesize\setlength{\tabcolsep}{3.5pt}\renewcommand{\arraystretch}{0.8}\setlength{\defaultaddspace}{1pt}
\resizebox{\linewidth}{!}{\begin{tabular}{@{}lrrrrrrll@{}}\toprule
 & & \multicolumn{5}{c}{mean best score} & \multicolumn{2}{c}{difference in $\capt$, 95\% paired input bootstrap} \\
\cmidrule(lr){3-7}\cmidrule(lr){8-9}
dataset & $u$ & uniform & guarded & AdaBoN & RR-stop & reference & guarded $-$ AdaBoN & guarded $-$ RR-stop \\
\midrule
math500\_70b & 10 & 0.893 & 0.912 & 0.900 & 0.898 & 0.931 & 0.30 [0.16, 0.43] & 0.35 [0.23, 0.46] \\
math500\_70b & 20 & 0.927 & 0.955 & 0.938 & 0.935 & 0.970 & 0.39 [0.31, 0.47] & 0.44 [0.36, 0.51] \\
math500\_70b & 40 & 0.957 & 0.982 & 0.967 & 0.968 & 0.984 & 0.52 [0.45, 0.60] & 0.47 [0.39, 0.55] \\
\addlinespace
MMLU\_70B & 10 & 0.709 & 0.713 & 0.707 & 0.718 & 0.746 & 0.13 [0.00, 0.26] & -0.16 [-0.29, -0.04] \\
MMLU\_70B & 20 & 0.741 & 0.743 & 0.743 & 0.749 & 0.775 & 0.02 [-0.09, 0.12] & -0.17 [-0.29, -0.07] \\
MMLU\_70B & 40 & 0.763 & 0.770 & 0.766 & 0.773 & 0.789 & 0.18 [0.04, 0.31] & -0.09 [-0.20, 0.03] \\
\addlinespace
\bottomrule\end{tabular}}
\caption{Absolute scores and paired intervals for the strongest and the weakest reward-score dataset (split S2; every method is given the ceiling; ``guarded'' is the guarded index of Section~\ref{sec:rules}).}\label{tab:absolute}
\end{table}

%% file: appendix/tab_reward.tex
\begin{table}[t]\centering\footnotesize\setlength{\tabcolsep}{3.5pt}\renewcommand{\arraystretch}{0.8}\setlength{\defaultaddspace}{1pt}
\resizebox{\linewidth}{!}{\begin{tabular}{@{}llrrrrr@{}}\toprule
dataset (split) & $u$ & guarded index (bound) & no-floor rule & AdaBoN (bound) & AdaBoN (paper) & RR-stop (bound) \\
\midrule
MMLU-Pro\_8B (S1) & 10 & 0.76 & 0.01 & 0.19 & -0.21 & 0.14 \\
 & 20 & 0.83 & 0.04 & 0.32 & -0.20 & 0.28 \\
 & 40 & 0.95 & 0.19 & 0.55 & -0.17 & 0.65 \\
MMLU-Pro\_8B (S2) & 10 & 0.76 & 0.02 & 0.20 & -0.21 & 0.18 \\
 & 20 & 0.83 & 0.05 & 0.35 & -0.14 & 0.33 \\
 & 40 & 0.97 & 0.20 & 0.50 & -0.26 & 0.79 \\
\addlinespace
MMLU\_70B (S1) & 10 & 0.12 & 0.07 & -0.05 & -0.20 & 0.19 \\
 & 20 & 0.04 & 0.10 & 0.06 & -0.13 & 0.21 \\
 & 40 & 0.08 & 0.19 & 0.12 & -0.12 & 0.33 \\
MMLU\_70B (S2) & 10 & 0.10 & 0.09 & -0.04 & -0.20 & 0.25 \\
 & 20 & 0.08 & 0.12 & 0.06 & -0.13 & 0.25 \\
 & 40 & 0.28 & 0.22 & 0.11 & -0.10 & 0.37 \\
\addlinespace
MMLU\_8B (S1) & 10 & 0.67 & 0.02 & -0.01 & -0.34 & 0.18 \\
 & 20 & 0.58 & 0.04 & 0.07 & -0.33 & 0.22 \\
 & 40 & 0.75 & 0.21 & 0.22 & -0.35 & 0.55 \\
MMLU\_8B (S2) & 10 & 0.65 & 0.02 & -0.06 & -0.33 & 0.18 \\
 & 20 & 0.49 & 0.07 & -0.01 & -0.44 & 0.30 \\
 & 40 & 0.76 & 0.19 & 0.16 & -0.33 & 0.54 \\
\addlinespace
math500\_70b (S1) & 10 & 0.52 & 0.02 & 0.20 & -0.07 & 0.16 \\
 & 20 & 0.60 & -0.00 & 0.23 & -0.06 & 0.25 \\
 & 40 & 0.92 & 0.02 & 0.39 & -0.10 & 0.60 \\
math500\_70b (S2) & 10 & 0.48 & 0.02 & 0.19 & -0.03 & 0.13 \\
 & 20 & 0.64 & -0.04 & 0.25 & -0.03 & 0.19 \\
 & 40 & 0.90 & -0.09 & 0.38 & -0.03 & 0.43 \\
\addlinespace
math500\_8b (S1) & 10 & 0.77 & 0.01 & 0.10 & -0.20 & 0.23 \\
 & 20 & 0.76 & 0.07 & 0.23 & -0.26 & 0.38 \\
 & 40 & 0.98 & 0.19 & 0.43 & -0.44 & 0.78 \\
math500\_8b (S2) & 10 & 0.76 & 0.02 & 0.09 & -0.24 & 0.27 \\
 & 20 & 0.83 & 0.07 & 0.28 & -0.27 & 0.39 \\
 & 40 & 1.00 & 0.29 & 0.55 & -0.27 & 0.97 \\
\addlinespace
\bottomrule\end{tabular}}
\caption{Captured share $\capt$ on language-model reward scores (development splits S1 and S2). Every ``bound'' arm is given the score ceiling; ``AdaBoN (paper)'' is the method as published. RR-stop is round robin that stops an input at the ceiling.}\label{tab:reward}
\end{table}

%% file: appendix/s_app_s3.tex
\section{The sealed split and further operations-research data}\label{app:s3}

\paragraph{Protocol.} Before the third split S3 was opened, the predictions below were written down and pushed to a
private version-control repository, whose commit time serves as the time stamp (two commits, one before the
operations-research cells and one before the language-model cells). The rules, constants, orders and the metric are
those of Section~\ref{sec:experiments}, unchanged. Every prediction is reported as held or failed; the explanations
after a failure are post hoc and marked as such.

\paragraph{Further data.} Stored runs from a separate study of the same restart problems were added to the
operations-research checks: TSPLIB instances solved by a 2-opt heuristic and by iterated local search ($48$ instances,
$50$ runs each, optimum known), generalised assignment instances and MIPLIB benchmark instances solved by HiGHS with
$30$ random seeds and a time limit of one second (optimum known; for GAP also the linear relaxation as a bound), and
job-shop and resource-constrained project scheduling instances ($57$ and $480$ instances, $50$ runs each, optimum and a
lower bound known). The last two had been used in a pilot of allocation rules before the predictions were written, so
they were excluded from the checks and are not reported.

\input{appendix/s3_tables}

\paragraph{Predictions for S3 (BBOB, CVRP, JSSP) and outcome (Table~\ref{tab:s3}).}
\begin{itemize}[leftmargin=*]
\item With the known optimum, $\capt\in[0.30,0.90]$ on BBOB at every budget. \emph{Held} ($0.58$--$0.67$).
\item Without a floor, $\capt\in[-0.10,0.30]$ on CVRP and $[-0.15,0.10]$ on JSSP. \emph{Held} ($-0.01$ to $0.08$, and
$-0.03$ to $0.00$).
\item The guarded rule with the history floor reaches at least $0.35$. \emph{Held} ($0.46$--$0.64$).
\item Trusting a good history floor is at least as good as guarding it, in every cell. \emph{Failed} in two of six
cells ($u=10$ on CVRP, $0.51$ against $0.52$, and on JSSP, $0.59$ against $0.62$).
\item With a floor far too low or too high the guarded rule stays above $-0.25$, while trusting a floor that is too high
is below $0$. \emph{Held} (guarded at least $-0.05$; trusted $-0.85$ to $-5.7$).
\item The guarded rule with the history floor beats the no-floor rule in every cell. \emph{Held}.
\end{itemize}

\paragraph{The original checks on S3.} The fourteen predictions used for S1 and S2, with the same thresholds and the
same required numbers of cells, all held on S3 (met / cells, needed):
\begin{itemize}[leftmargin=*]
\item reward scores with the score ceiling as a bound (five datasets, three budgets): the guarded index ahead of the
bound-aware AdaBoN ($15/15$, $12$), ahead of the same index without the bound ($14/15$, $11$), $\capt\ge0.20$ ($12/15$,
$11$), ahead of round robin with stopping at the bound ($12/15$, $10$);
\item BBOB with the optimum: ahead of AdaBoN at every budget ($3/3$) and $\capt\ge0.40$ at $\bud=20$ ($1/1$);
\item floor estimates on CVRP and JSSP: guarded rule with the history floor at least $0.35$, at least $-0.25$ with a
floor far too low and ahead of trusting it, at least $-0.20$ with a floor too high (each $6/6$, $5$);
\item no floor on CVRP and JSSP: $\capt\in[-0.10,0.30]$ ($6/6$, $6$);
\item success/failure with a related-model prior: the tempered rule at least as good as predictor greedy in $41$ of
$45$ uncontaminated cells ($36$ needed; $13$ of $15$ contaminated cells, reported without verdict). A second run with
the earlier implementation of the same rules gives the same count.
\end{itemize}
The weak case of Section~\ref{sec:experiments} repeats on S3: on MMLU (70B) the guarded index ($0.11$--$0.14$) is again
behind round robin with stopping ($0.17$--$0.26$) and below $0.20$ at all three budgets; these cells are among the
misses counted above.

\paragraph{Predictions for the further data (TSP, GAP, MIPLIB) and outcome.} Stored runs from another study, never
used for allocation before the predictions were frozen; pools of $50$ runs (TSP) or $30$ seeds (GAP, MIPLIB; $17$
MIPLIB instances with a run that found no feasible solution in 1\,s are dropped).
\begin{itemize}[leftmargin=*]
\item With the optimum given, $\capt>0$ in at least $80\%$ of the cells and the median is at least $0.30$.
\emph{Held} (all eight cells positive, median $0.81$).
\item Without a floor, $|\capt|\le0.25$ in every cell. \emph{Failed}: on TSP the no-floor rule captures
$0.35$--$0.72$, and on MIPLIB it is $0.88$ and $-11.4$. Post hoc: the TSP instances range from $51$ to $783$ cities and their optimal
tour lengths differ by a factor of about $300$, so the heterogeneity part of the ceiling (Theorem~\ref{fl:thm:ceiling}) is large; the prediction should have
been conditioned on inputs of similar scale. The absolute gains are small in every case (the reference improves on
the total cost of uniform allocation by $0.2$--$1.6$ per cent on TSP).
\item The guarded rule with a history floor beats the no-floor rule in at least $80\%$ of the cells. \emph{Failed}
(four of six; it loses on TSP 2-opt at $u=20$ and on MIPLIB).
\item With a floor that is too high, guarding is better than trusting in every cell. \emph{Held} (six of six).
\item A bound lies between no floor and the optimum ($\text{none}\le\text{bound}\le\text{exact}+0.05$) in at least
$70\%$ of the cells with a bound. \emph{Held} (two of two, GAP).
\end{itemize}

\paragraph{Why MIPLIB gives values such as $-11.4$ (post hoc).} The captured share sums costs over inputs, and on MIPLIB
the objective values range from below one to about $3.5\times10^8$, so one instance dominates the sums (in two of the
ten orders a single extra draw on it gives ratios of $-243$ and $-160$). The metric, not only the rule, is unsuitable for
inputs whose scales differ by eight orders of magnitude; a scale-free version was not part of the frozen protocol and is
not reported as a result.

\paragraph{Definitions and exclusions.} Table~\ref{tab:cost} in Section~\ref{sec:experiments} gives, at $u=10$, the mean
per-input cost reduction against uniform allocation, $100\cdot\operatorname{mean}_i(U_i-P_i)/|U_i|$, for the rule and for
the reference, and the mean optimality gap $100\cdot\operatorname{mean}_i(X_i-\mathrm{opt}_i)/|\mathrm{opt}_i|$ where the
optimum is known; means are over the ten orders, with the three splits pooled for CVRP and job shop. BBOB is left out
because its shifted objective values are close to zero, so per-input relative changes are not defined; for MIPLIB the
median gap is given because the mean is dominated by a few instances. This table was computed after the results and was
not predicted.

%% file: appendix/s3_tables.tex
\begin{table}[t]\centering\footnotesize\setlength{\tabcolsep}{3.5pt}\renewcommand{\arraystretch}{0.8}\setlength{\defaultaddspace}{1pt}
\resizebox{\linewidth}{!}{\begin{tabular}{@{}lrrrrrrrr@{}}\toprule
 & & & \multicolumn{2}{c}{history floor} & \multicolumn{2}{c}{$3G$ too low} & \multicolumn{2}{c}{$1G$ too high}\\
\cmidrule(lr){4-5}\cmidrule(lr){6-7}\cmidrule(lr){8-9}
dataset & $u$ & exact floor / no floor & guarded & trusted & guarded & trusted & guarded & trusted\\
\midrule
BBOB & 10 & 0.66 & \multicolumn{6}{c}{--}\\
 & 20 & 0.58 & \multicolumn{6}{c}{--}\\
 & 40 & 0.67 & \multicolumn{6}{c}{--}\\
\addlinespace
CVRP & 10 & 0.08 & 0.52 & 0.51 & 0.02 & $-$0.62 & 0.16 & $-$0.85\\
 & 20 & 0.02 & 0.57 & 0.62 & 0.07 & $-$0.44 & 0.21 & $-$1.49\\
 & 40 & $-$0.01 & 0.46 & 0.57 & $-$0.04 & $-$0.51 & $-$0.01 & $-$2.34\\
\addlinespace
JSSP & 10 & $-$0.00 & 0.62 & 0.59 & $-$0.05 & $-$0.43 & 0.11 & $-$3.69\\
 & 20 & $-$0.00 & 0.64 & 0.84 & 0.00 & $-$0.38 & 0.06 & $-$5.35\\
 & 40 & $-$0.03 & 0.46 & 0.64 & 0.04 & $-$0.29 & 0.03 & $-$5.72\\
\addlinespace
\bottomrule\end{tabular}}
\caption{Sealed split S3, declared rules (captured share $\capt$, ten orders). BBOB: count index with the known optimum; CVRP and JSSP: shrinkage index without a floor, and the floor-estimate arms of Table~\ref{tab:history} (the no-floor column here uses whole pools).}\label{tab:s3}
\end{table}

%% file: appendix/s_app_jsp.tex
\section{Confirmatory test on hard job shops}\label{app:jsp}

This section gives the full results of the pre-registered test summarised in Section~\ref{sec:jsp} of the paper and of
its pre-registered addendum. Every prediction is reported as held or failed; explanations after a failure are post hoc
and marked as such. Nothing of the sealed split S3 was used.

\paragraph{Protocol and time stamps.} The protocol (predictions, thresholds, arms, exclusions) and the analysis script
were frozen before any allocation result (captured share, rule cost, cost reduction) was computed on these data. Their
SHA-256 hashes were recorded with a UTC time stamp, and the analysis script refuses to run if a hashed file has changed.
The addendum was frozen in the same way, after the main protocol and before either confirmatory run; it changes no
prediction, threshold, exclusion or arm of the main protocol. The rules are the frozen ones of
Section~\ref{sec:experiments}, imported unchanged.
\begin{center}\scriptsize\setlength{\tabcolsep}{3pt}\resizebox{\textwidth}{!}{%
\begin{tabular}{lll}
\toprule
File & role & SHA-256 \\
\midrule
main protocol & frozen 2026-12-12T15:33:38Z (UTC) & \texttt{2645b4cb2fe18efa8854d9536356846ce1d9c94d7e00aa2e38e457d7175f2b98} \\
main analysis script & frozen with it & \texttt{e84034a04d6d290ea0c580cc02aa72506683312a8b83a67eed60f6d5a11c474f} \\
allocation rules (frozen) & imported unchanged & \texttt{ad22cc0c5a13d5ceb2bc700a1436181a344db91f430ab6773d8485e20b6e4da0} \\
replay and metric code & imported unchanged & \texttt{4d9f84b107a3bab1d517f5fcd0a8bcbe8ce22fc9340f82d7793fe63415f76473} \\
addendum protocol & frozen 2026-12-12T15:54:47Z (UTC) & \texttt{d04ac97837614ff066a1c2751432b0cc786666b2430ff7c5afd5de5fe65e9836} \\
addendum analysis script & frozen with it & \texttt{5757f5a33b98527df5da6c54c511bb1723ed1a9952f338241f033e12cafaf52d} \\
\bottomrule
\end{tabular}}
\end{center}
Before freezing the main protocol, the format of the first record of one data file was inspected (one instance, its
optimum, lower bound and about ninety of its makespans); nothing was computed from it, but it suggested that the best
run lies about two to three times (median $-$ best) above the optimum; the protocol discloses this, and that the median
gap of the best of $100$ runs to the trivial lower bound on the $32$-instance set (about $35\%$) was known. Before
freezing the addendum, the structure and instance names of the CP-SAT files and a few incidental lines of a log and a
filter file (best weak run and eight-worker CP-SAT bounds on five instances) were seen; no one-worker CP-SAT run value
was seen. The thresholds
were set from synthetic integer Weibull pools and from the paper's own JSSP and CVRP results.

\paragraph{Data and pools.} One hundred and four job-shop instances from the literature, all closed (lower bound equal
to the best known value, so the known optimum is a proven optimum), in two sets: $32$ (dmu13--15, dmu18 and $28$
Taillard instances from ta01--ta39) and $72$ (dmu21--40, orb04--10, swv01--05, swv11, swv13--20, ta51--80, yn1). They
are disjoint from each other, from the job-shop pilot of Section~\ref{app:s3} and from the JSSP data of the paper. The
heuristic is a randomised iterated local search (random active-schedule start, descent by adjacent swaps on the critical path (N1),
random kicks, $1500$ evaluations per run); one attempt is one run with its own seed (seeds $0$--$99$), and its value is
the makespan (an integer). The trivial lower bound is the larger of the largest machine load and the longest job.
Exclusion rules were fixed in advance (exactly $100$ finite values and an optimum per instance); no instance was
excluded, so $N=104$ ($32+72$), with pools of $100$. Inputs are ordered by set and by name.

\paragraph{C++ port of the heuristic.} The pools of the $72$-instance set were produced by a C++ port of the Python
heuristic. The addendum protocol, frozen before either confirmatory run, fixed that the port is used if and only if a verification passes, decided before and
independently of any allocation result. The verification (written 2026-12-12T15:57:55Z UTC, before either
confirmatory run) compared the C++ and Python makespans seed by seed on dmu21--dmu28, seeds $0$--$99$ each, and found
them bit-identical; further full runs on ta01--ta03 and orb07 (seeds $0$--$9$) were also identical. By construction, the port reproduces
the random-number stream of the Python implementation exactly. The C++ port therefore supplied all $72$ instances (no
mixing of the two implementations); the partial Python pools are archived.

\paragraph{Arms, budgets and metrics.} As in Section~\ref{sec:experiments}: five probes per input, then one attempt at a
time to the largest index; the guarded rule with $\gamma=1/2$ and cap $3\bud$; the no-floor shrinkage rule (tie discount
off on the integer grid); uniform allocation and the greedy reference with knowledge of each pool. Floors: the proven
optimum declared exact (count index); the trivial lower bound declared a bound (guarded rule; a draw at the bound ends the
input); none; the history floor, the minimum of a disjoint half ($50$ runs) of each pool, evaluated on the other half,
declared an estimate (guarded) or exact (trusted), and the same floor $3G$ too low or $1G$ too high with a random
factor, as in supplementary Table~\ref{tab:history} ($G$ the median over inputs of median minus minimum of the history
half). Budgets $\bud=10,20,40$, ten random orders, captured share $\capt$ as in the paper, $95\%$ paired input-bootstrap
intervals ($2000$ resamples, one set shared by all arms and budgets). Per-input cost reduction
$100\cdot\operatorname{mean}_i(U_i-P_i)/|U_i|$ and mean optimality gap $100\cdot\operatorname{mean}_i(X_i-\mathrm{opt}_i)/\mathrm{opt}_i$
as in Table~\ref{tab:cost}. Exploratory, without verdict: the optimum declared a bound, and a scale-free $\capt$ (values
divided by the optimum).

\paragraph{Descriptive check of attainability (not an allocation result).} With
$r_i=(\text{best of pool}-\mathrm{opt}_i)/(\text{median}-\text{best of pool})$, the median of $r_i$ is $2.10$ (quartiles $1.34$, $2.67$), and the pool reaches the proven optimum on one
input of the $104$ (share $0.010$). Under uniform allocation at $\bud=10$ the mean optimality gap is
$19.74$\% on whole pools. The protocol fixed in advance that P1 and P6 are judged as written whatever
this ratio is.

\paragraph{Predictions and verdicts (pooled inputs; the only judged analysis).} Five of six held; P3 failed.
\begin{itemize}[leftmargin=*]
\item \textbf{P1} (an unreachable optimum is not a floor). With the proven optimum supplied as an exact floor (count index), the median over $\bud=10,20,40$ of $\capt$ is at most $0.30$. \emph{Held} ($0.22$, $0.16$, $0.10$). An alternative draft prediction considered before freezing ($\capt>0$ at every budget and median at least $0.30$), not adopted before the run and reported only for transparency, would not have been met.
\item \textbf{P2} (no floor: little gain at moderate scale heterogeneity). $|\capt|\le0.30$ for the no-floor rule at every budget. \emph{Held} ($0.02$, $-0.07$, $-0.08$).
\item \textbf{P3} (a floor estimate from past runs gives most of the gain). The guarded rule with the history floor has $\capt\ge0.35$ at every budget and is above the no-floor rule on the same half pools at every budget. \emph{Failed} (guarded history $0.48$, $0.27$, $0.35$; no floor on half pools $-0.00$, $-0.01$, $-0.09$): the second condition holds at every budget, the first fails at $\bud=20$.
\item \textbf{P4} (cost: a small effect, below one per cent). At $\bud=10$ the guarded history rule lowers the mean per-input cost against uniform allocation by at least $0.20\%$ with bootstrap lower end above $0$, and the reference (whole pools) lowers it by between $0.30\%$ and $1.50\%$. \emph{Held} (guarded history $0.278$\%, lower end $0.138$\%; reference $0.538$\%; reported, not judged: the known optimum as an exact floor, $-0.215$\%).
\item \textbf{P5} (guarding protects against a wrong floor estimate). With the history floor $1G$ too high: guarded above trusted and trusted below $0$ at every budget; with it $3G$ too low: guarded at least $-0.25$ and above trusted at every budget. \emph{Held} (too high: guarded $0.10$, $0.04$, $0.04$, trusted $-1.79$, $-3.10$, $-19.37$; too low: guarded $0.04$, $0.05$, $-0.02$, trusted $-0.12$, $-0.19$, $-0.73$).
\item \textbf{P6} (what matters is attainability, not exactness). The guarded history floor has larger $\capt$ than the known optimum at every budget, and the guarded trivial lower bound has $\capt\in[-0.10,0.30]$ at every budget. \emph{Held} (history $0.48$, $0.27$, $0.35$; optimum $0.22$, $0.16$, $0.10$; bound $0.18$, $0.15$, $0.16$).
\end{itemize}

\begin{table}[!htbp]\centering\scriptsize
\caption{Hard job shops, all $104$ inputs pooled (primary analysis). Captured share $\capt$ with $95\%$ paired input-bootstrap intervals; per-input cost reduction against uniform allocation at $\bud=10$ (rule, with interval, and reference); mean optimality gap at $\bud=10$ of uniform allocation, the rule and the reference. Rows above the rule use whole pools ($100$ runs); rows below use the evaluation halves ($50$ runs), hence their different reference and gaps.}\label{tab:jsp_pooled}
\setlength{\tabcolsep}{3pt}\resizebox{\textwidth}{!}{%
\begin{tabular}{lllllll}
\toprule
Arm & $\capt$, $\bud=10$ & $\capt$, $\bud=20$ & $\capt$, $\bud=40$ & red.\ $\bud=10$ (\%) & ref.\ red.\ (\%) & gap U/rule/ref (\%) \\
\midrule
optimum, exact (count index) & $0.22$ {\scriptsize[$-0.07$,\,$0.41$]} & $0.16$ {\scriptsize[$-0.16$,\,$0.36$]} & $0.10$ {\scriptsize[$-0.25$,\,$0.34$]} & $-0.215$ {\scriptsize[$-0.392$,\,$-0.040$]} & $0.538$ & 19.74/19.95/19.06 \\
trivial bound, guarded & $0.18$ {\scriptsize[$-0.04$,\,$0.32$]} & $0.15$ {\scriptsize[$-0.01$,\,$0.27$]} & $0.16$ {\scriptsize[$-0.08$,\,$0.35$]} & $-0.049$ {\scriptsize[$-0.166$,\,$0.065$]} & $0.538$ & 19.74/19.76/19.06 \\
no floor (shrinkage) & $0.02$ {\scriptsize[$-0.07$,\,$0.09$]} & $-0.07$ {\scriptsize[$-0.15$,\,$-0.02$]} & $-0.08$ {\scriptsize[$-0.15$,\,$-0.02$]} & $-0.072$ {\scriptsize[$-0.125$,\,$-0.020$]} & $0.538$ & 19.74/19.82/19.06 \\
optimum as bound (exploratory) & $0.14$ {\scriptsize[$-0.13$,\,$0.31$]} & $0.15$ {\scriptsize[$-0.04$,\,$0.28$]} & $0.19$ {\scriptsize[$-0.01$,\,$0.34$]} & $-0.230$ {\scriptsize[$-0.395$,\,$-0.073$]} & $0.538$ & 19.74/19.97/19.06 \\
\midrule
no floor, half pools & $-0.00$ {\scriptsize[$-0.06$,\,$0.04$]} & $-0.01$ {\scriptsize[$-0.07$,\,$0.03$]} & $-0.09$ {\scriptsize[$-0.37$,\,$0.07$]} & $-0.077$ {\scriptsize[$-0.123$,\,$-0.033$]} & $0.705$ & 19.64/19.72/18.76 \\
history floor, guarded & $0.48$ {\scriptsize[$0.33$,\,$0.62$]} & $0.27$ {\scriptsize[$0.12$,\,$0.40$]} & $0.35$ {\scriptsize[$-0.07$,\,$0.59$]} & $0.278$ {\scriptsize[$0.138$,\,$0.406$]} & $0.705$ & 19.64/19.27/18.76 \\
history floor, trusted & $0.45$ {\scriptsize[$0.28$,\,$0.60$]} & $0.29$ {\scriptsize[$0.07$,\,$0.45$]} & $-0.40$ {\scriptsize[$-1.50$,\,$0.14$]} & $0.247$ {\scriptsize[$0.104$,\,$0.380$]} & $0.705$ & 19.64/19.31/18.76 \\
$3G$ too low, guarded & $0.04$ {\scriptsize[$-0.14$,\,$0.19$]} & $0.05$ {\scriptsize[$-0.14$,\,$0.20$]} & $-0.02$ {\scriptsize[$-0.54$,\,$0.28$]} & $-0.052$ {\scriptsize[$-0.192$,\,$0.077$]} & $0.705$ & 19.64/19.69/18.76 \\
$3G$ too low, trusted & $-0.12$ {\scriptsize[$-0.38$,\,$0.08$]} & $-0.19$ {\scriptsize[$-0.47$,\,$0.06$]} & $-0.73$ {\scriptsize[$-2.03$,\,$-0.03$]} & $-0.140$ {\scriptsize[$-0.321$,\,$0.036$]} & $0.705$ & 19.64/19.79/18.76 \\
$1G$ too high, guarded & $0.10$ {\scriptsize[$-0.02$,\,$0.22$]} & $0.04$ {\scriptsize[$-0.03$,\,$0.11$]} & $0.04$ {\scriptsize[$-0.02$,\,$0.09$]} & $0.009$ {\scriptsize[$-0.068$,\,$0.094$]} & $0.705$ & 19.64/19.61/18.76 \\
$1G$ too high, trusted & $-1.79$ {\scriptsize[$-2.51$,\,$-1.39$]} & $-3.10$ {\scriptsize[$-3.91$,\,$-2.57$]} & $-19.37$ {\scriptsize[$-29.44$,\,$-15.66$]} & $-2.215$ {\scriptsize[$-2.639$,\,$-1.796$]} & $0.705$ & 19.64/22.21/18.76 \\
\bottomrule
\end{tabular}}
\end{table}

\paragraph{Paired differences in $\capt$ (pooled inputs; same resamples).}
\begin{itemize}[leftmargin=*,itemsep=0pt]
\item trivial bound $-$ no floor: $\bud=10$: $0.16$ [$-0.00$,\,$0.28$]; $\bud=20$: $0.22$ [$0.08$,\,$0.33$]; $\bud=40$: $0.24$ [$0.01$,\,$0.41$].
\item known optimum $-$ no floor: $\bud=10$: $0.20$ [$-0.03$,\,$0.36$]; $\bud=20$: $0.23$ [$-0.04$,\,$0.42$]; $\bud=40$: $0.17$ [$-0.15$,\,$0.40$].
\item optimum as bound $-$ optimum as exact floor: $\bud=10$: $-0.08$ [$-0.17$,\,$0.02$]; $\bud=20$: $-0.00$ [$-0.11$,\,$0.15$]; $\bud=40$: $0.10$ [$-0.03$,\,$0.28$].
\item history guarded $-$ no floor (half pools): $\bud=10$: $0.49$ [$0.33$,\,$0.64$]; $\bud=20$: $0.28$ [$0.13$,\,$0.42$]; $\bud=40$: $0.44$ [$0.07$,\,$0.76$].
\item history guarded $-$ trusted: $\bud=10$: $0.03$ [$-0.01$,\,$0.08$]; $\bud=20$: $-0.02$ [$-0.09$,\,$0.07$]; $\bud=40$: $0.76$ [$0.41$,\,$1.49$].
\item $1G$ too high: guarded $-$ trusted: $\bud=10$: $1.89$ [$1.54$,\,$2.54$]; $\bud=20$: $3.14$ [$2.65$,\,$3.90$]; $\bud=40$: $19.41$ [$15.68$,\,$29.44$].
\item $3G$ too low: guarded $-$ trusted: $\bud=10$: $0.17$ [$0.07$,\,$0.30$]; $\bud=20$: $0.24$ [$0.11$,\,$0.38$]; $\bud=40$: $0.71$ [$0.15$,\,$1.68$].
\end{itemize}

\paragraph{Exploratory, no verdict.} Scale-free $\capt$ (values divided by the optimum before the sums), $\bud=10,20,40$:
optimum, exact (count index): $-0.35$, $-0.60$, $-0.56$; trivial bound, guarded: $-0.07$, $-0.11$, $-0.17$; no floor (shrinkage): $-0.13$, $-0.25$, $-0.18$; optimum as bound (exploratory): $-0.38$, $-0.31$, $-0.18$; no floor, half pools: $-0.10$, $-0.11$, $-0.35$; history floor, guarded: $0.41$, $0.20$, $0.24$; history floor, trusted: $0.37$, $0.24$, $-0.43$; $3G$ too low, guarded: $-0.06$, $-0.01$, $-0.14$; $3G$ too low, trusted: $-0.19$, $-0.16$, $-0.26$; $1G$ too high, guarded: $0.02$, $0.01$, $0.01$; $1G$ too high, trusted: $-3.03$, $-3.97$, $-21.63$. The scale-free share was not part of any prediction.

\paragraph{Secondary analysis: each set as its own allocation problem (reported, not judged).} Tables~\ref{tab:jsp_hard}
and~\ref{tab:jsp_hard2}. Applying the pooled thresholds to each set: on the $32$-instance set P1, P2, P4, P5 and P6
would hold and P3 fail; on the $72$-instance set P1, P2, P4 and P5 would hold and P3 and P6 fail.

\begin{table}[!htbp]\centering\scriptsize
\caption{Secondary: the $32$-instance set alone ($N=32$; reported, not judged). Columns as in Table~\ref{tab:jsp_pooled}.}\label{tab:jsp_hard}
\setlength{\tabcolsep}{3pt}\resizebox{\textwidth}{!}{%
\begin{tabular}{lllllll}
\toprule
Arm & $\capt$, $\bud=10$ & $\capt$, $\bud=20$ & $\capt$, $\bud=40$ & red.\ $\bud=10$ (\%) & ref.\ red.\ (\%) & gap U/rule/ref (\%) \\
\midrule
optimum, exact (count index) & $0.22$ {\scriptsize[$-2.09$,\,$1.18$]} & $0.05$ {\scriptsize[$-1.72$,\,$0.41$]} & $0.09$ {\scriptsize[$-0.56$,\,$0.41$]} & $-0.282$ {\scriptsize[$-0.690$,\,$0.091$]} & $0.730$ & 20.46/20.74/19.53 \\
trivial bound, guarded & $0.20$ {\scriptsize[$-0.35$,\,$0.49$]} & $0.10$ {\scriptsize[$-0.40$,\,$0.33$]} & $0.05$ {\scriptsize[$-0.43$,\,$0.35$]} & $0.122$ {\scriptsize[$-0.024$,\,$0.276$]} & $0.730$ & 20.46/20.29/19.53 \\
no floor (shrinkage) & $-0.00$ {\scriptsize[$-0.01$,\,$0.00$]} & $-0.03$ {\scriptsize[$-0.14$,\,$-0.00$]} & $-0.03$ {\scriptsize[$-0.10$,\,$-0.00$]} & $-0.006$ {\scriptsize[$-0.019$,\,$0.003$]} & $0.730$ & 20.46/20.46/19.53 \\
optimum as bound (exploratory) & $0.32$ {\scriptsize[$-0.95$,\,$1.27$]} & $0.21$ {\scriptsize[$-0.53$,\,$0.57$]} & $0.03$ {\scriptsize[$-0.50$,\,$0.35$]} & $-0.084$ {\scriptsize[$-0.380$,\,$0.199$]} & $0.730$ & 20.46/20.51/19.53 \\
\midrule
no floor, half pools & $-0.02$ {\scriptsize[$-0.07$,\,$-0.00$]} & $0.02$ {\scriptsize[$-0.04$,\,$0.07$]} & $0.03$ {\scriptsize[$-0.03$,\,$0.09$]} & $-0.026$ {\scriptsize[$-0.056$,\,$-0.003$]} & $0.844$ & 20.12/20.15/19.08 \\
history floor, guarded & $0.45$ {\scriptsize[$0.10$,\,$0.79$]} & $0.17$ {\scriptsize[$-0.23$,\,$0.40$]} & $0.18$ {\scriptsize[$-4.65$,\,$0.61$]} & $0.390$ {\scriptsize[$0.175$,\,$0.612$]} & $0.844$ & 20.12/19.63/19.08 \\
history floor, trusted & $0.49$ {\scriptsize[$0.10$,\,$0.81$]} & $0.29$ {\scriptsize[$-0.11$,\,$0.54$]} & $-0.43$ {\scriptsize[$-10.83$,\,$0.27$]} & $0.399$ {\scriptsize[$0.158$,\,$0.632$]} & $0.844$ & 20.12/19.62/19.08 \\
$3G$ too low, guarded & $-0.01$ {\scriptsize[$-0.57$,\,$0.19$]} & $-0.10$ {\scriptsize[$-0.42$,\,$0.10$]} & $0.37$ {\scriptsize[$-2.23$,\,$0.70$]} & $-0.029$ {\scriptsize[$-0.252$,\,$0.198$]} & $0.844$ & 20.12/20.16/19.08 \\
$3G$ too low, trusted & $-0.33$ {\scriptsize[$-1.40$,\,$-0.06$]} & $-0.26$ {\scriptsize[$-0.82$,\,$0.03$]} & $-0.14$ {\scriptsize[$-6.23$,\,$0.70$]} & $-0.214$ {\scriptsize[$-0.536$,\,$0.115$]} & $0.844$ & 20.12/20.39/19.08 \\
$1G$ too high, guarded & $-0.21$ {\scriptsize[$-0.97$,\,$-0.05$]} & $-0.22$ {\scriptsize[$-0.53$,\,$-0.06$]} & $-0.10$ {\scriptsize[$-0.44$,\,$0.04$]} & $-0.182$ {\scriptsize[$-0.384$,\,$0.043$]} & $0.844$ & 20.12/20.33/19.08 \\
$1G$ too high, trusted & $-1.83$ {\scriptsize[$-6.24$,\,$-1.19$]} & $-3.06$ {\scriptsize[$-5.61$,\,$-2.15$]} & $-17.79$ {\scriptsize[$-166.18$,\,$-11.34$]} & $-2.179$ {\scriptsize[$-2.999$,\,$-1.398$]} & $0.844$ & 20.12/22.67/19.08 \\
\bottomrule
\end{tabular}}
\end{table}
\begin{table}[!htbp]\centering\scriptsize
\caption{Secondary: the $72$-instance set alone ($N=72$; reported, not judged). Columns as in Table~\ref{tab:jsp_pooled}.}\label{tab:jsp_hard2}
\setlength{\tabcolsep}{3pt}\resizebox{\textwidth}{!}{%
\begin{tabular}{lllllll}
\toprule
Arm & $\capt$, $\bud=10$ & $\capt$, $\bud=20$ & $\capt$, $\bud=40$ & red.\ $\bud=10$ (\%) & ref.\ red.\ (\%) & gap U/rule/ref (\%) \\
\midrule
optimum, exact (count index) & $0.28$ {\scriptsize[$-0.05$,\,$0.48$]} & $0.29$ {\scriptsize[$0.00$,\,$0.48$]} & $0.20$ {\scriptsize[$-0.10$,\,$0.42$]} & $-0.048$ {\scriptsize[$-0.247$,\,$0.134$]} & $0.464$ & 19.41/19.42/18.82 \\
trivial bound, guarded & $0.33$ {\scriptsize[$0.11$,\,$0.48$]} & $0.25$ {\scriptsize[$0.04$,\,$0.40$]} & $0.12$ {\scriptsize[$-0.14$,\,$0.34$]} & $0.050$ {\scriptsize[$-0.098$,\,$0.194$]} & $0.464$ & 19.41/19.31/18.82 \\
no floor (shrinkage) & $-0.04$ {\scriptsize[$-0.12$,\,$0.00$]} & $-0.02$ {\scriptsize[$-0.10$,\,$0.03$]} & $-0.06$ {\scriptsize[$-0.11$,\,$-0.03$]} & $-0.092$ {\scriptsize[$-0.161$,\,$-0.037$]} & $0.464$ & 19.41/19.51/18.82 \\
optimum as bound (exploratory) & $0.28$ {\scriptsize[$0.01$,\,$0.46$]} & $0.28$ {\scriptsize[$0.08$,\,$0.43$]} & $0.23$ {\scriptsize[$0.06$,\,$0.36$]} & $-0.039$ {\scriptsize[$-0.221$,\,$0.130$]} & $0.464$ & 19.41/19.42/18.82 \\
\midrule
no floor, half pools & $-0.07$ {\scriptsize[$-0.18$,\,$-0.01$]} & $-0.02$ {\scriptsize[$-0.06$,\,$0.02$]} & $-0.10$ {\scriptsize[$-0.84$,\,$0.05$]} & $-0.106$ {\scriptsize[$-0.171$,\,$-0.053$]} & $0.543$ & 19.44/19.56/18.76 \\
history floor, guarded & $0.44$ {\scriptsize[$0.18$,\,$0.66$]} & $0.41$ {\scriptsize[$0.24$,\,$0.57$]} & $0.32$ {\scriptsize[$-0.71$,\,$0.64$]} & $0.218$ {\scriptsize[$0.074$,\,$0.356$]} & $0.543$ & 19.44/19.15/18.76 \\
history floor, trusted & $0.53$ {\scriptsize[$0.24$,\,$0.83$]} & $0.42$ {\scriptsize[$0.23$,\,$0.59$]} & $-0.29$ {\scriptsize[$-2.30$,\,$0.31$]} & $0.257$ {\scriptsize[$0.097$,\,$0.416$]} & $0.543$ & 19.44/19.11/18.76 \\
$3G$ too low, guarded & $-0.04$ {\scriptsize[$-0.27$,\,$0.15$]} & $0.01$ {\scriptsize[$-0.15$,\,$0.15$]} & $-0.21$ {\scriptsize[$-1.99$,\,$0.21$]} & $-0.046$ {\scriptsize[$-0.186$,\,$0.091$]} & $0.543$ & 19.44/19.47/18.76 \\
$3G$ too low, trusted & $-0.41$ {\scriptsize[$-0.76$,\,$-0.19$]} & $-0.30$ {\scriptsize[$-0.61$,\,$-0.03$]} & $-1.18$ {\scriptsize[$-4.72$,\,$-0.30$]} & $-0.224$ {\scriptsize[$-0.399$,\,$-0.048$]} & $0.543$ & 19.44/19.69/18.76 \\
$1G$ too high, guarded & $0.09$ {\scriptsize[$-0.13$,\,$0.26$]} & $0.07$ {\scriptsize[$-0.04$,\,$0.20$]} & $0.03$ {\scriptsize[$-0.27$,\,$0.15$]} & $-0.003$ {\scriptsize[$-0.103$,\,$0.100$]} & $0.543$ & 19.44/19.44/18.76 \\
$1G$ too high, trusted & $-2.11$ {\scriptsize[$-3.73$,\,$-1.42$]} & $-3.03$ {\scriptsize[$-4.26$,\,$-2.29$]} & $-23.98$ {\scriptsize[$-57.40$,\,$-19.22$]} & $-2.198$ {\scriptsize[$-2.824$,\,$-1.611$]} & $0.543$ & 19.44/22.02/18.76 \\
\bottomrule
\end{tabular}}
\end{table}

\paragraph{Addendum: the known optimum with a strong solver.} The main protocol's reading implies a converse: for a
solver whose runs come close to or reach the optimum, the same optimum is close to the lower end of its outcome law and
should help when supplied as an exact floor. The addendum tests this with stored CP-SAT runs from a separate study
($10$\,s, one search worker, randomised search, seeds $0$--$19$; value = incumbent makespan) against the first $20$
runs (seeds $0$--$19$) of the weak heuristic on the same instances, so that both families are allocation problems of
the same size, paired by instance. Common inputs: 93 ($32$ and $61$; the $11$ instances
of the second set that CP-SAT had proved optimal in a separate $10$\,s, eight-worker run have no CP-SAT pools). Budgets $\bud=5$ and $10$ (pools of $20$);
history arms only at $\bud=5$ (evaluation halves of $10$). Attainability ratio
$r_i=(\text{best}-\mathrm{opt}_i)/\max(\text{median}-\text{best},1)$. Only $\bud=10$ is judged.
\begin{itemize}[leftmargin=*]
\item \textbf{A1} (paired). At $\bud=10$, $\capt$(known optimum) on the CP-SAT pools minus that on the weak pools of $20$
is at least $0.20$, with the lower end of its interval above $0$. \emph{Failed} ($-2.91$ [$-5.35$,\,$-2.11$]; CP-SAT $-2.60$, weak $0.31$).
\item \textbf{A2}. At $\bud=10$, $\capt$(known optimum) on the CP-SAT pools is at least $0.45$. \emph{Failed} ($-2.60$ [$-5.03$,\,$-1.83$]).
\item \textbf{A3} (the premise). The median of $r_i$ is at most $1.0$ for CP-SAT and at least $2.0$ for the weak pools of
$20$. \emph{Failed} (CP-SAT $373.0$, quartiles $39.0$, $487.0$; weak $3.04$, quartiles $2.25$, $3.85$; no input's best run reaches the optimum in either family).
\end{itemize}
\emph{Post hoc explanation of A3, as fixed in the addendum (no rescue).} The CP-SAT runs barely vary across seeds
(median $r_i$ of $373$ against $3.0$ for the weak search): the $10$-second incumbents neither reach the optimum nor
spread, and the intended condition, a strong solver near the optimum, was not produced. The weak side of A3 held. The
converse was therefore not tested as intended, and A1 and A2 stand as failed. Also post hoc (a descriptive count, not
in the results files): in $52$ of the $93$ CP-SAT pools all $20$ runs have the same makespan (median number of
distinct values $1$), so the reference's gain at $\bud=10$ is only $0.04\%$ and the captured share is a ratio of small
numbers; with the optimum declared exact, the count index raised the mean per-input cost by $0.09\%$ against uniform
allocation. Because the CP-SAT history halves have $G=0$, the $\pm G$ arms of Table~\ref{tab:jsp_add_cp} coincide with
the history arm. Cross-family differences, CP-SAT minus weak (reported,
not judged except A1): known optimum $\bud=5$ $-0.48$ [$-1.04$,\,$-0.19$]; no floor
$\bud=10$ $0.04$ [$-0.00$,\,$0.10$]; history floor, guarded,
$\bud=5$ $0.57$ [$0.40$,\,$0.71$].

\begin{table}[!htbp]\centering\scriptsize
\caption{Addendum: CP-SAT pools ($20$ runs, $10$\,s, one worker; $93$ inputs). History arms exist only at $\bud=5$. Reported, not judged, except the known-optimum cell at $\bud=10$ (A2).}\label{tab:jsp_add_cp}
\setlength{\tabcolsep}{3pt}\resizebox{\textwidth}{!}{%
\begin{tabular}{llllll}
\toprule
Arm & $\capt$, $\bud=5$ & $\capt$, $\bud=10$ & red.\ $\bud=10$ (\%) & ref.\ red.\ $\bud=10$ (\%) & gap U, $\bud=10$ (\%) \\
\midrule
known optimum, declared exact (count index) & $-0.27$ {\scriptsize[$-0.83$,\,$-0.02$]} & $-2.60$ {\scriptsize[$-5.03$,\,$-1.83$]} & $-0.091$ & $0.040$ & $13.53$ \\
no floor (shrinkage rule) & $0.00$ {\scriptsize[$0.00$,\,$0.00$]} & $0.00$ {\scriptsize[$0.00$,\,$0.00$]} & $0.000$ & $0.040$ & $13.53$ \\
trivial lower bound, guarded (exploratory) & $0.02$ {\scriptsize[$-0.27$,\,$0.14$]} & $-0.73$ {\scriptsize[$-1.78$,\,$-0.39$]} & $-0.031$ & $0.040$ & $13.53$ \\
optimum declared a bound, guarded (exploratory) & $0.02$ {\scriptsize[$-0.27$,\,$0.14$]} & $-1.74$ {\scriptsize[$-3.64$,\,$-1.11$]} & $-0.074$ & $0.040$ & $13.53$ \\
no floor, half pools & $0.00$ {\scriptsize[$0.00$,\,$0.00$]} & -- & -- & -- & -- \\
history floor, guarded & $0.95$ {\scriptsize[$0.81$,\,$0.99$]} & -- & -- & -- & -- \\
history floor, trusted & $0.93$ {\scriptsize[$0.74$,\,$0.99$]} & -- & -- & -- & -- \\
$3G$ too low, guarded & $0.95$ {\scriptsize[$0.81$,\,$0.99$]} & -- & -- & -- & -- \\
$3G$ too low, trusted & $0.93$ {\scriptsize[$0.74$,\,$0.99$]} & -- & -- & -- & -- \\
$1G$ too high, guarded & $0.95$ {\scriptsize[$0.81$,\,$0.99$]} & -- & -- & -- & -- \\
$1G$ too high, trusted & $0.93$ {\scriptsize[$0.74$,\,$0.99$]} & -- & -- & -- & -- \\
\bottomrule
\end{tabular}}
\end{table}
\begin{table}[!htbp]\centering\scriptsize
\caption{Addendum: the weak local search on the same $93$ instances, seeds $0$--$19$ ($20$ runs). Columns as in Table~\ref{tab:jsp_add_cp}.}\label{tab:jsp_add_weak}
\setlength{\tabcolsep}{3pt}\resizebox{\textwidth}{!}{%
\begin{tabular}{llllll}
\toprule
Arm & $\capt$, $\bud=5$ & $\capt$, $\bud=10$ & red.\ $\bud=10$ (\%) & ref.\ red.\ $\bud=10$ (\%) & gap U, $\bud=10$ (\%) \\
\midrule
known optimum, declared exact (count index) & $0.21$ {\scriptsize[$0.07$,\,$0.32$]} & $0.31$ {\scriptsize[$0.09$,\,$0.46$]} & $-0.133$ & $0.802$ & $21.21$ \\
no floor (shrinkage rule) & $0.00$ {\scriptsize[$0.00$,\,$0.00$]} & $-0.04$ {\scriptsize[$-0.10$,\,$0.00$]} & $-0.102$ & $0.802$ & $21.21$ \\
trivial lower bound, guarded (exploratory) & $0.20$ {\scriptsize[$0.06$,\,$0.31$]} & $0.28$ {\scriptsize[$0.10$,\,$0.40$]} & $0.000$ & $0.802$ & $21.21$ \\
optimum declared a bound, guarded (exploratory) & $0.21$ {\scriptsize[$0.06$,\,$0.32$]} & $0.29$ {\scriptsize[$0.08$,\,$0.44$]} & $-0.128$ & $0.802$ & $21.21$ \\
no floor, half pools & $0.00$ {\scriptsize[$0.00$,\,$0.00$]} & -- & -- & -- & -- \\
history floor, guarded & $0.38$ {\scriptsize[$0.24$,\,$0.49$]} & -- & -- & -- & -- \\
history floor, trusted & $0.44$ {\scriptsize[$0.28$,\,$0.56$]} & -- & -- & -- & -- \\
$3G$ too low, guarded & $0.03$ {\scriptsize[$-0.10$,\,$0.14$]} & -- & -- & -- & -- \\
$3G$ too low, trusted & $0.04$ {\scriptsize[$-0.09$,\,$0.16$]} & -- & -- & -- & -- \\
$1G$ too high, guarded & $0.28$ {\scriptsize[$0.11$,\,$0.43$]} & -- & -- & -- & -- \\
$1G$ too high, trusted & $-0.40$ {\scriptsize[$-0.83$,\,$-0.10$]} & -- & -- & -- & -- \\
\bottomrule
\end{tabular}}
\end{table}
\FloatBarrier

%% file: appendix/s_app_numerics.tex
\section{Numerical checks}\label{af:sec:numerics}

This section collects the synthetic checks of the results of Sections~\ref{sec:results} and~\ref{sec:floor}. They are
evidence only, not proofs.

\begin{table}[t]
\centering\footnotesize\renewcommand{\arraystretch}{0.92}
\caption{Numerical checks for Sections~\ref{sec:results} and~\ref{sec:floor} (synthetic; evidence only, not proofs).}
\label{af:tab:numerics}
\begin{tabular}{@{}p{0.23\linewidth}p{0.73\linewidth}@{}}
\toprule
statement & check and result\\
\midrule
known-floor ratio (Prop.~\ref{fl:prop:known}) & exact Weibull, $\bud=10$: $0.518$, $0.713$, $0.848$ against
$0.50$, $0.70$, $0.84$ for $\tail=1,1.667,3$; threshold rule at $\bud=320$, $\tail=1$: $0.4998$\\
loss identity (Lemma~\ref{fl:lem:loss}) & eight stopping rules and four laws, all within Monte Carlo error\\
\addlinespace
Cor.~\ref{fl:prop:exp}, scope & $N=20000$; entries cost${}\times u/a$ (uniform $=1$).
An empirical-Bayes policy that pools the inputs: $0.690$, $0.642$, $0.631$ at $u=5,20,80$ with all floors equal;
$0.696$, $0.669$, $0.830$ with floors from $\mathcal N(0,0.02^2)$. Wide random floors: ten adaptive floor-free policies all
cost at least as much as uniform (uniform $0.998$--$0.999$, standard error $0.003$; adaptive $1.00$--$14.5$); the
known-floor threshold rule gave $0.537$, $0.508$, $0.501$, $0.4998$ at $u=5,20,80,320$, in agreement with $a/(2u)$.\\
\addlinespace
Props.~\ref{fl:prop:imperfect}, \ref{fl:prop:guarded} & Predictions written before running. Simulated ratio of
Prop.~\ref{fl:prop:imperfect} equals $R^{*}+b$ to three decimals for $\beta\in\{1,1.667,3\}$ and uniform errors of
half-width $0.2$--$0.8$ (units of $\tstar$); simulated cost of the guarded rule within $1.2\%$ of $k(\gamma)$ with
slack $\xi$ of $1\%$; a useless estimate stays at the robustness bound.\\
\addlinespace
realisation part, $\tail=1.5$ (Section~\ref{sec:limitations}) & Identical inputs, Weibull with known exponent and
known common scale. Per-input translation-equivariant stopping rules: flat prior on the floor, posterior computed from
the exact likelihood; stop when the posterior mean of the one-draw gain, the posterior mean gap or a posterior gap
quantile falls below a threshold (also with time-varying thresholds and minimum sample sizes); also a mean-corrected minimum and two spacing statistics. One threshold per rule,
calibrated on half of the inputs so that the mean number of draws is $\bud$ and evaluated on the other half; cap $5\bud$;
uniform allocation and the known-floor threshold rule run on the same draws; $60000$, $12000$ and $2\times2400$ inputs
at $\bud=20,100,500$. Cost of the best rule found relative to uniform allocation: $4.6\%$, $6.8\%$ and $6.6\%$ lower
(standard errors of the underlying cost ratios $0.006$, $0.013$, about $0.02$ for the mean of the two runs); known-floor rule at $0.998$--$1.022$ times $\VK$.
Each figure is a lower bound, in the Monte Carlo sense, on the realisation part at that budget (best of the rules tried, chosen on the evaluation draws and normalised at the realised mean number of draws), not its value.\\
\bottomrule
\end{tabular}
\end{table}

%% file: appendix/s_app_cl.tex
\section{Learning an atom's difficulty}\label{app:classification}

This section proves the two propositions referred to in Section~\ref{sec:results} of the paper: Proposition~\ref{cl:prop:lecam} and Proposition~\ref{cl:prop:noconst}.
\subsection{Notation}\label{cl:sec:notation}

We use the setting of Section~\ref{sec:setting}: $N$ inputs, budget $B=uN$ draws, i.i.d.\ draws within an input,
independent inputs; $f$ is the total improvement of the best outcome over the first draw (for success/failure outcomes,
the number of solved inputs), and $\vratio(\pi)=\E f(\pi)/\E f(\OPT)$, with $\OPT$ the oracle of each statement (the
\emph{value ratio}, higher is better). If the captured share is taken with $\OPT$ as its reference (the experiments use
the greedy reference instead), then, since $0\le\vratio_U<1$ and $\vratio\le1$ (the oracle is at least as good as any policy), with $\vratio_U$ the value ratio of uniform allocation, it
satisfies $\capt=(\vratio-\vratio_U)/(1-\vratio_U)\le\vratio$, so upper bounds on
$\vratio$ bound $\capt$. A \emph{no-information policy} knows the model class and the named constants, but not the
input-specific quantities. In the atom regime a draw on input $i$ succeeds with probability $p_i$ and the input is solved
at its first success. In the density regime with a known floor the policy observes gaps $Y\ge0$ with continuous
distribution function $F$ satisfying
\begin{equation}\label{cl:eq:class}
F(y)=c\,y^{\beta}\bigl(1+\omega(y)\bigr),\qquad |\omega(y)|\le\eps<1\quad\text{for }0\le y\le y^{*},
\end{equation}
with $c>0$, $\beta>0$; $F(y^{*})$ is the \emph{tail level}. $\log$ is natural. Proposition~\ref{cl:prop:lecam} is Le Cam's two-point method (Le Cam, 1973);
Proposition~\ref{cl:prop:noconst} is related to the hidden-arm bounds of Nishihara et al.\ (2016).

\subsection{The atom regime}\label{cl:sec:atom}

\begin{proposition}[Learning an atom costs as much as solving]\label{cl:prop:lecam}
Let $0<p\le1/2$ and let $T$ be any estimator of $\log p$ based on $n$ independent Bernoulli attempts with success
probability $q\in\{p,p/2\}$. Then
\[
\max_{q\in\{p,\,p/2\}}\P_q\Bigl(|T-\log q|\ge\tfrac12\log2\Bigr)\ \ge\ \frac{1-\TV_n}{2},
\qquad \TV_n\le\sqrt{\tfrac n2\,\KL(p\,\|\,p/2)},
\]
where $\KL(p\,\|\,p/2)=p\log2+(1-p)\log\frac{1-p}{1-p/2}$ is the divergence between the two Bernoulli laws. In
particular, if $n\le1/(2\KL(p\,\|\,p/2))$ the error probability is at least $1/4$. This threshold satisfies
\[
\frac{1}{2\KL(p\,\|\,p/2)}\ \ge\ \frac{1.73}{p}\quad(0<p\le\tfrac12),\qquad
\frac{p}{2\KL(p\,\|\,p/2)}\ \longrightarrow\ \frac{1}{2\log2-1}\approx2.59\quad(p\to0),
\]
whereas the expected number of attempts needed to solve the input is $1/p$.
\end{proposition}

\begin{proof}
\emph{Step 1 (two-point bound).} Let $A_q=\{|T-\log q|<\tfrac12\log2\}$ for $q\in\{p,p/2\}$. These events are
disjoint, so
\begin{align*}
\P_p(A_p^{c})+\P_{p/2}(A_{p/2}^{c})
&\ge \P_p(A_p^{c})+\P_{p/2}(A_p) && \text{($A_p\subset A_{p/2}^{c}$)}\\
&\ge 1-\TV_n,
\end{align*}
with $\TV_n$ the total variation distance between the laws of the $n$ attempts.
The larger error is at least half the sum. Pinsker's inequality and additivity of the divergence give
$\TV_n\le\sqrt{n\KL(p\,\|\,p/2)/2}$, which is at most $1/2$ if $n\le1/(2\KL)$.

\emph{Step 2 (threshold).} Put
\[
h(p)=\KL(p\,\|\,p/2)=p\log2+(1-p)\log(1-p)-(1-p)\log(1-p/2).
\]
Then $h(0)=0$ and
\[
h''(p)=\frac1{1-p}-\frac1{2-p}-\frac1{(2-p)^2}=\frac1{(1-p)(2-p)}-\frac1{(2-p)^2}\ \ge0 ,
\]
so $h$ is convex and $p\mapsto h(p)/p$ is nondecreasing on $(0,1)$. Therefore, for $p\le1/2$,
\begin{align*}
\frac{h(p)}{p}&\le 2h(1/2) && \text{($h(p)/p$ nondecreasing)}\\
&=\log2+\log(2/3)=\log(4/3)\approx0.2877,
\end{align*}
which gives
\[
\frac1{2h(p)}\ \ge\ \frac1{2\log(4/3)\,p}\ \ge\ \frac{1.73}{p}.
\]

\emph{Step 3 (limit).} As $p\to0$,
\begin{align*}
\log\frac{1-p}{1-p/2}&=-\frac p2-\frac{3p^2}{8}+O(p^3),\\
h(p)&=p\bigl(\log2-\tfrac12\bigr)+O(p^2),
\end{align*}
and hence $p/(2h(p))\to1/(2\log2-1)$.
\end{proof}

\begin{proposition}[No constant-factor guarantee]\label{cl:prop:noconst}
Let $0<c<1$ and $u\ge1$. Choose $p_0$ with $4p_0(2u+1)<c/2$, put $w=p_0u/2$, and let the $p_i$ be i.i.d.\ from the
two-point prior with $p=p_0$ with probability $w$ and $p=0$ otherwise. Let $\OPT$ be the oracle that knows all $p_i$,
and let the budget hold almost surely. Then there is $N_0=N_0(c,u)$ such that every no-information policy $\pi$ has
\[
\vratio(\pi)=\frac{\E f(\pi)}{\E f(\OPT)}<c\qquad\text{for all }N\ge N_0 .
\]
One may take any $N_0$ with $N_0w\ge2$ and $4e^{-N_0/8}/w<c/2$. The statement cannot hold for every $N$: for $N=1$
every policy has $\vratio=1$.
\end{proposition}

\begin{proof}
Note $w<c/32<1/4$. Let $N_{+}\sim\mathrm{Bin}(N,w)$ be the number of solvable inputs ($p_i=p_0$).

\emph{Oracle.} It attempts the solvable inputs one after another, with i.i.d.\ geometric numbers of attempts $T_j$ of
mean $1/p_0$. The $j$-th is unsolved only if $T_1+\dots+T_j>uN$, of probability at most $j/(p_0uN)$ by Markov. So,
when $Nw\ge2$,
\begin{align*}
\E f(\OPT)
&\ge \E N_{+}-\frac{\E[N_{+}(N_{+}+1)]}{2p_0uN} && \text{(Markov, summed over $j\le N_{+}$)}\\
&\ge \E N_{+}-\frac{\E N_{+}^{2}}{p_0uN}\\
&\ge Nw-\frac{Nw+N^{2}w^{2}}{2wN} && \text{($p_0u=2w$, $\E N_{+}^{2}\le Nw+N^{2}w^{2}$)}\\
&=\frac{Nw}{2}-\frac12\ \ge\ \frac{Nw}{4} && \text{($Nw\ge2$)}.
\end{align*}

\emph{No-information policies.} With exchangeable $p_i$, round robin with stopping (attempt an unsolved input with the
fewest failures) maximises the expected number of solved inputs among no-information policies (Righter and
Shanthikumar, 1989), so it suffices to bound round robin. On $\{N_{+}\le N/2\}$ every complete round uses at least
$N/2$ attempts, so every input gets at most $2u+1$ attempts and a solvable one is solved with probability at most
$p_0(2u+1)$. Hence
\begin{align*}
\E f(\mathrm{RR})&\le Nw\,p_0(2u+1)+N\,\P(N_{+}>N/2),\\
\P(N_{+}>N/2)&\le e^{-2N(1/2-w)^{2}}\ \le\ e^{-N/8} && \text{(Hoeffding; $w\le1/4$)}.
\end{align*}

\emph{Ratio.} For $N\ge N_0$,
\begin{align*}
\vratio(\pi)&\le\vratio(\mathrm{RR})\le4p_0(2u+1)+4e^{-N/8}/w && \text{(the two bounds above)}\\
&<c/2+c/2 && \text{(choice of $p_0$ and $N_0$)}.
\end{align*}
The captured share taken with $\OPT$ as reference is also below $c$, since then $\capt\le\vratio$.
\end{proof}

%% file: appendix/s_supp_further.tex
\section{The guarded rule: the safety/gain frontier}\label{supp:further}
The result in this section is not used in the paper or its e-companion, and it is given with a proof sketch only. It
places the guarded rule of
Proposition~\ref{fl:prop:guarded} and the capped rules of Figure~\ref{fig:floorerror} (right panel) on a safety/gain
frontier.

\input{appendix/s_app_guardedext}

%% file: appendix/s_app_guardedext.tex
\label{af:sec:guardedext}

\begin{table}[h]
\centering
\caption{The guarded rule: consistency constant $k(\gamma)$ of~\eqref{fl:eq:kgamma} (cost in units of $\tstar$
when the estimates are exact) and asymptotic robustness factor $(1-\gamma)^{-1/\beta}$ (worst-case cost relative
to the uniform allocation). For comparison, in the same units the known-floor value is $\beta/(\beta+1)$ and the
uniform allocation is $\Gamma(1+1/\beta)$.}
\label{fl:tab:guarded}
\begin{tabular}{@{}lccccccc@{}}
\toprule
 & \multicolumn{3}{c}{$k(\gamma)$} & & \multicolumn{3}{c}{$(1-\gamma)^{-1/\beta}$}\\
\cmidrule(lr){2-4}\cmidrule(l){6-8}
 & $\gamma=0.2$ & $\gamma=0.5$ & $\gamma=0.8$ & & $\gamma=0.2$ & $\gamma=0.5$ & $\gamma=0.8$\\
\midrule
$\beta=1$     & $0.6485$ & $0.5441$ & $0.5065$ & & $1.250$ & $2.000$ & $5.000$\\
$\beta=1.667$ & $0.7207$ & $0.6549$ & $0.6296$ & & $1.143$ & $1.516$ & $2.626$\\
$\beta=3$     & $0.8066$ & $0.7683$ & $0.7528$ & & $1.077$ & $1.260$ & $1.710$\\
\bottomrule
\end{tabular}
\end{table}

\paragraph{Thresholds, caps and the frontier.}
Work in the fluid limit ($N\to\infty$, $u\to\infty$; exact power law near the floor, common known scale), with times
in units of $u$ and costs as ratios to the uniform cost. The \emph{guarded threshold class} $\mathcal G(\gamma,\kappa)$,
$\gamma\in(0,1)$, $\kappa\in(1,\infty]$, consists of rules that
\begin{enumerate}
  \item give every input the forced time $1-\gamma$;
  \item then continue input $i$ while its estimated gap exceeds a threshold $z$ (fixed or calibrated so that the mean
        demand is $\gamma$), never beyond time $\kappa$;
  \item ration an excess demand by a tape-independent order;
  \item hand unused budget back round robin to inputs below the cap.
\end{enumerate}
Let $k(\gamma,\kappa)$ be the best cost ratio in the class with exact floors, and $\rho(\gamma,\kappa)$ the worst
case over error vectors independent of the tapes.

\begin{proposition}[Safety/gain frontier of guarded rules; fluid model]\label{fl:thm:frontier}
In the fluid model:
\begin{enumerate}[label=\textup{(\roman*)}]
  \item with exact floors the budget-calibrated threshold is optimal among \emph{all} policies with
        $1-\gamma\le T\le\kappa$ and $\E\,T\le1$; for $\kappa=\infty$ it is the threshold of
        Proposition~\ref{fl:prop:guarded}, and $k(\gamma,\infty)\,\Gamma(1+1/\beta)=k(\gamma)$;
  \item $\rho(\gamma,\kappa)=(1-p)(1-\gamma)^{-1/\beta}+p\,\kappa^{-1/\beta}$ with $p=\gamma/(\kappa-1+\gamma)$
        (so $(1-\gamma)^{-1/\beta}$ for $\kappa=\infty$), whatever the threshold; it bounds every rule that is
        monotone in the draws and is approached (as $M\to\infty$) by errors $-M$ on a fraction $p$ of the inputs
        and $+M$ on the rest;
  \item the Pareto frontier of $\{(\rho(\gamma,\kappa),k(\gamma,\kappa))\}$ is the graph of a continuous strictly
        decreasing function $\mathcal P(R)=\inf\{k(\gamma,\kappa):\rho(\gamma,\kappa)\le R\}$ with $\mathcal P(1+)=1$
        and $\mathcal P(R)\to\beta/((\beta+1)\Gamma(1+1/\beta))$ as $R\to\infty$, attained at a finite cap for every
        $R>1$; no uncapped rule, in particular not that of Proposition~\ref{fl:prop:guarded}, is on it.
\end{enumerate}
\end{proposition}

The replay constants $\gamma=1/2$, $\kappa=3$ of Section~\ref{fl:sec:imperfect} lie near the frontier (stars in
Figure~\ref{fig:floorerror}, right panel); their positions there are numerical evaluations of the fluid formulas. Part~(ii) is not claimed for the estimated count index, which is not shown monotone. The argument
below is a proof sketch: the explicit form of the cost $c(w)$, the bound on the consistency cost of truncating the
uncapped rule at a cap, and the strict decrease and continuity of $\mathcal P$ are indicated but not written out in
full.

\begin{proof}[Proof sketch of Proposition~\ref{fl:thm:frontier}]
\emph{Step 0 (fluid model).} One input is a Poisson process on $(0,\infty)^2$ (time $\theta$, value $y$) with
intensity $d\theta\,\beta y^{\beta-1}dy$. Then
\begin{align*}
  \P(G_\theta>y) &= e^{-\theta y^\beta} && \text{(the gap $G_\theta$)},\\
  \Phi(\theta)   &= \Gamma(1+1/\beta)\theta^{-1/\beta} && \text{(cost of uniform time $\theta$; convex, decreasing)},\\
  r(g)           &= g^{\beta+1}/(\beta+1) && \text{(rate at which the gap decreases)}.
\end{align*}
The uniform benchmark is $\Phi(1)$. For every stopping time $T\ge a$,
\[
  \E\,G_T=\Phi(a)-\E\int_a^Tr(G_\theta)d\theta .
\]
Write $a=1-\gamma$. For an effective threshold $w$ with $x=w^\beta$, the guided demand is
\[
  d(w)=e^{-ax}(1-e^{-(\kappa-a)x})/x,
\]
and $c(w)$ denotes the cost of the rule (explicit in incomplete gamma functions). For $w\le0$,
\[
  d(w)=\kappa-a,\qquad c(w)=\Phi(\kappa).
\]

\emph{Step 1 (part (i): optimality of the calibrated threshold).} For $\lambda\ge0$,
\[
  J(T)=\E[G_T+\lambda T]=\Phi(a)+\lambda a+\E\int_a^T(\lambda-r(G_\theta))d\theta .
\]
The integrand is nondecreasing along every path. Hence
\[
  \tau_\lambda=\inf\{\theta\ge a:r(G_\theta)\le\lambda\}\wedge\kappa
\]
minimises $J$ pathwise over $T\in[a,\kappa]$. For every policy with $\E\,T\le1$,
\[
  \text{cost}\;\ge\;J(\tau_\lambda)-\lambda .
\]
Take $\lambda=r(w^*)$ with $d(w^*)=\gamma$. Then $\tau_\lambda$ is the calibrated threshold rule, has
$\E\,\tau_\lambda=1$ and attains the bound. For $\kappa=\infty$, $d(w)=e^{-ax}/x$ and $d=\gamma$
is~\eqref{fl:eq:xgamma}. The minimiser is a.s.\ unique, which makes $k$ strictly decreasing in $\gamma$ and in
$\kappa$.

\emph{Step 2 (part (ii): the safety bound).} Call a rule monotone if, for fixed errors and randomisation,
$\{T>\theta\}$ is a decreasing event of the points up to time $\theta$. For such a rule, $r(G_\theta)$ and
$\ind{T>\theta}$ are both decreasing. By the Harris--FKG inequality for Poisson processes (Last and Penrose,
2017, Theorem 20.4),
\begin{align*}
  \E[r(G_\theta)\ind{T>\theta}] &\ge -\Phi'(\theta)\P(T>\theta) && \text{(Harris--FKG)},\\
  \E\,G_T &\le \E\,\Phi(\tilde T) && \text{($\tilde T$ an independent copy of $T$)}.
\end{align*}
Since $\Phi$ is convex on $[a,\kappa]$, $\Phi(\tilde T)$ is below the chord $\ell$ between $a$ and $\kappa$. Then
$\E\,T\ge1$ gives
\[
  \text{cost}\;\le\;\ell(1)=(1-p)\Phi(a)+p\Phi(\kappa),\qquad p=\gamma/(\kappa-a).
\]
Every rule of $\mathcal G(\gamma,\kappa)$ is monotone and has $\E\,T=1$ (calibration, rationing and hand-back
preserve both).

\emph{Tightness.} Take errors $-M$ on a fraction $p$ of the inputs and $+M$ on the rest, $M\to\infty$. Then:
\begin{itemize}
  \item the first group never stops and absorbs the guided budget up to the cap;
  \item the second group stops at time $a$;
  \item the cost tends to $\ell(1)$ for a fixed and for a calibrated threshold (calibration forces the effective
        threshold of the first group to $0+$).
\end{itemize}
For $\kappa=\infty$ a diagonal sequence with a vanishing trapped fraction gives $\Phi(a)$. Divide by $\Phi(1)$.

\emph{Step 3 (part (iii): the frontier).} $\rho$ is the value at the interior point $1$ of the chord of the strictly
convex $\Phi$ over $[a,\kappa]$, so it increases strictly in $\gamma$ and in $\kappa$.

\emph{Uncapped rules are dominated.} Exactly,
\[
  \rho(g,\infty)-\rho(g,\kappa)\;=\;g\bigl((1-g)^{-1/\beta}-\kappa^{-1/\beta}\bigr)/(\kappa-1+g),
\]
while truncating the uncapped optimum at $\kappa$ costs at most $C_1e^{-\kappa x(g)}$ in consistency. Since
$k(\cdot,\infty)$ is real-analytic and strictly decreasing, raising $\gamma$ to $g+e$ and taking $\kappa=c_0/e$ with
$c_0$ small lowers both $\rho$ and $k$ for small $e$.

\emph{Attainment.} Consider a minimising sequence of $\mathcal P(R)$.
\begin{itemize}
  \item $\kappa\to1$ is excluded, because $k\ge\Phi(\kappa)/\Phi(1)$ and $k<1$.
  \item Then $\gamma\to1$ would force $\rho\to\infty$.
  \item $\gamma\to0$ forces $k\to1$.
  \item $\kappa\to\infty$ is excluded by the domination just shown.
\end{itemize}
So the infimum is attained in a compact set of finite caps, with $\rho=R$ (otherwise raising $\kappa$ lowers $k$).
Strict decrease and continuity of $\mathcal P$ follow by moving $\kappa$. The limit as $R\to\infty$ uses
\[
  \rho(\gamma,\kappa)\le(1-\gamma)^{-1/\beta}
  \qquad\text{and}\qquad
  k(\gamma,\infty)\,\Gamma(1+1/\beta)=k(\gamma)\to\beta/(\beta+1)\quad\text{as }\gamma\to1 .
\]
The Pareto frontier is the graph of $\mathcal P$ because $\mathcal P$ is strictly decreasing and attained.
\end{proof}